\documentclass[11pt]{article}
\usepackage{geometry}

\usepackage{amsmath}
\usepackage{amsthm}
\newtheorem{theorem}{Theorem}[section]
\newtheorem{corollary}[theorem]{Corollary}
\newtheorem{lemma}{Lemma}[subsection]
\theoremstyle{definition}

\theoremstyle{plain}

\newtheorem{proposition}[theorem]{Proposition}
\theoremstyle{remark}
\newtheorem{remark}{Remark}

\usepackage{bm}
\usepackage{amssymb}
\newcommand{\jump}[1]{[\![#1]\!]}

\usepackage[ruled,linesnumbered]{algorithm2e}

\usepackage{graphicx}
\graphicspath{{../pof_psnsg_single/figures/}{./figures/}}
\usepackage{subcaption}
\usepackage[numbers,sort&compress]{natbib}

\usepackage{booktabs}

\usepackage{xcolor}

\usepackage[shortlabels]{enumitem}

\usepackage{caption}
\usepackage{float}
\usepackage{placeins}
\usepackage{flafter}

\usepackage{authblk}
\usepackage{indentfirst}

\usepackage{hyperref}
\usepackage{cleveref}

\hypersetup{hidelinks,pdfpagelayout=OneColumn,pdfstartview=Fit}
\date{}

\title{PS-NDG: A physics-structured neural discontinuous Galerkin method for compressible flows}

\author[1,3]{Yan Shen}
\author[1,3,4]{Jingrun Chen}
\author[2,3,4]{Keke Wu\thanks{Corresponding author: wukekever@ustc.edu.cn}}

\affil[1]{\small School of Mathematical Sciences, University of Science and Technology of China, Hefei 230026, China}
\affil[2]{\small School of Artificial Intelligence and Data Science, University of Science and Technology of China, Hefei 230026, China }
\affil[3]{\small Suzhou Institute for Advanced Research, University of Science and Technology of China, Suzhou 215123, China}
\affil[4]{\small Suzhou Big Data \& AI Research and Engineering Center, Suzhou 215123, China}

\begin{document}
\maketitle

\begin{abstract}
We develop a physics-structured neural discontinuous Galerkin (PS-NDG) method for the compressible Euler equations to improve local resolution while preserving discrete physical structures.
Using local traces and modal coefficients, we couple signed characteristic-wise flux corrections with nonnegative, degree-dependent modal damping to regulate intercell transport and intracell polynomial evolution while retaining the physical volume flux.
Modal orthogonality motivates a training objective combining cell-average and full-polynomial errors, while progressive learning inherits numerical states across successive time windows.
Under the stated assumptions, we establish discrete conservation, modal dissipativity, and physical admissibility of accepted stage states, and derive a fully discrete error estimate with sufficient conditions for retaining the underlying convergence order.
Numerical experiments exhibit second- to fourth-order convergence for smooth solutions and a 63.3\% mean reduction in the local root-mean-square pressure error near the Lax contact discontinuity during temporal extrapolation relative to matched Runge-Kutta DG.
Fixed-parameter experiments demonstrate transferability across meshes and flow problems, although accuracy gains for double Mach reflection remain limited.
\end{abstract}

\section{Introduction}
\label{sec:introduction}

High-order approximation of hyperbolic conservation laws with discontinuities requires accuracy in smooth regions, resolution of discontinuities and wave structures, and physical admissibility of the numerical solution.
Discontinuous Galerkin (DG) methods represent the numerical solution by piecewise polynomials and couple adjacent cells through conservative numerical fluxes, providing a common framework for high-order discretization of hyperbolic conservation laws \cite{CockburnShu1998,cockburn2001,CockburnKarniadakisShu2000}.
For compressible flows involving shocks and contact discontinuities, controlling intercell transport and the evolution of the cellwise polynomial is important for improving numerical accuracy on a given mesh.

Existing high-order numerical methods address oscillation control and accuracy near discontinuities in different ways.
The WENO-Z method improves numerical reconstruction through nonlinear weights that depend on local solution smoothness \cite{borges2008}.
Oscillation-free DG (OFDG) and oscillation-eliminating DG (OEDG) methods introduce numerical damping of nonconstant modes to suppress spurious oscillations within cells \cite{LuLiuShu2021,LiuLuShu2022,oedg}.
The convex oscillation-suppressing framework COS(DG) uses entropy-guided scaling toward the cell average and preserves the smooth-solution convergence order of the underlying DG scheme, with a nonexpansiveness property in the $L^2$ norm \cite{CaoHuangLiWu2026}.
Positivity-preserving DG methods rescale the polynomial toward its admissible cell average to preserve positive density and pressure \cite{ZhangShu2010}, while entropy-stable subcell methods use flux blending \cite{hennemann2021} or constrained optimization of subcell flux corrections \cite{ZhaoEtAl2026} to enforce semidiscrete entropy inequalities.
These developments provide a basis for controlling numerical dissipation and preserving discrete structures in high-order methods.

Machine learning provides additional ways to determine numerical corrections from local solution structure.
Previous studies have used neural networks to construct troubled-cell indicators and artificial viscosity models for adaptive numerical stabilization \cite{ray2018,beck2020,Discacciati2020,Caldana2025}.
Deep learning has also been incorporated into DG approximations of hyperbolic equations with discontinuous solutions and random uncertainties \cite{ChenJinLyu2023}, and the model-constrained discontinuous Galerkin network (DGNet) learns interface numerical fluxes and corrections to nodal volume fluxes to improve the DG approximation \cite{dgnet}.
Equation-weighted physics-informed neural networks improve shock capturing through physics-dependent equation weighting and conservation constraints \cite{LiuEtAl2024PINNWE}, while related learning-based methods incorporate conservative numerical fluxes and entropy structure \cite{magiera2020,ChenGelbLee2024,KimKang2025,LiuLiGelbLee2026,LiuZhangGelb2026}.
While the Fourier neural operator (FNO) learns mappings between function spaces \cite{fno}, the present work focuses on learning the DG evolution operator by parametrizing numerical corrections within the underlying spatial and temporal discretizations.

For the Euler equations, characteristic decomposition of interface jumps distinguishes different wave families, while DG modal coefficients describe the solution structure at different polynomial degrees within a cell.
Characteristic flux corrections adjust the numerical transport of individual wave families, whereas damping with degree-dependent rates regulates the nonconstant modes separately by polynomial degree.
The flux correction is constrained by the pointwise interface entropy residual relative to the baseline flux, as specified in Eq. \eqref{eq:method-entropy}.
This motivates a coupled construction that retains the standard DG volume term while allowing learned corrections to act on both the interface fluxes and the nonconstant modes.
The resulting formulation provides a basis for analyzing discrete structure preservation and the propagation of approximation errors in the learned coefficients.

We propose a physics-structured neural discontinuous Galerkin method (PS-NDG) with three main contributions.
First, we construct a DG evolution operator that couples signed characteristic-wise flux corrections with nonnegative, degree-dependent modal damping, allowing joint control of intercell transport and nonconstant modes while retaining the physical-flux volume term and conservative face assembly.
Second, we develop a progressive learning method that uses modal orthogonality to balance cell-average and full-polynomial errors and advances successive training windows from the preceding numerical state to account for error accumulation.
A residual flux correction is then learned with the base flux correction and modal damping parameters fixed.
Third, under the stated stage assumptions, we establish discrete conservation, modal dissipativity, physical admissibility of accepted stage states, and a bound on the interface entropy residual.
We derive a fully discrete error estimate accounting for learned-coefficient errors and numerical constraints, and provide sufficient conditions for retaining the convergence order of the comparison scheme under the stated stability and consistency assumptions.

Section \ref{sec:prelim} introduces the Euler equations and their DG discretization.
Section \ref{sec:method} presents the construction and learning method of PS-NDG.
Section \ref{sec:analysis} establishes the discrete structural properties, approximation estimates, and fully discrete error estimates.
Section \ref{sec:experiments} examines numerical accuracy, structure preservation, the effects of the learned corrections, and computational cost through one- and two-dimensional problems.
Section \ref{sec:conclusion} concludes the paper.
Supplementary analysis and numerical results are provided in the appendices.

\section{Governing equations and DG discretization}
\label{sec:prelim}

We use a modal discontinuous Galerkin (DG) method to discretize the compressible Euler equations in space.
The constant modal coefficient equals the cell average, and the two cells sharing an interior face use the same numerical flux with opposite signs in their cell-average balances.

\subsection{Governing equations}
\label{subsec:governing-equations}

Let $\Omega\subset\mathbb R^d$ be the spatial domain, where $d=1$ or $2$.
We write $\boldsymbol x=(x_1,\ldots,x_d)^{\mathsf T}$ for position and $t\geq0$ for time.
Let $\boldsymbol U$ be the conservative state and $\boldsymbol U_0$ its initial value.
For $j=1,\ldots,d$, $\boldsymbol F_j$ is the physical flux in the $x_j$ direction.
The Euler equations and initial condition take the following form \cite{Toro2009}
\begin{equation}
 \partial_t \boldsymbol{U}+\sum_{j=1}^d\partial_{x_j}\boldsymbol{F}_j(\boldsymbol{U})=\boldsymbol{0},
 \qquad \boldsymbol{U}(\boldsymbol x,0)=\boldsymbol{U}_0(\boldsymbol x).
 \label{eq:conservation-law}
\end{equation}
We denote the mass density by $\rho$ and the velocity by $\boldsymbol u$.
The momentum density is $\boldsymbol m=\rho\boldsymbol u$.
We write $E$ for total energy per unit volume and $p$ for pressure.

The conservative state and directional fluxes are given by
\begin{equation}
 \boldsymbol{U}=\begin{pmatrix}\rho\\\boldsymbol m\\E\end{pmatrix},\qquad
 \boldsymbol{F}_j(\boldsymbol{U})=\begin{pmatrix}m_j\\m_j\boldsymbol m/\rho+p\boldsymbol e_j\\(E+p)m_j/\rho\end{pmatrix},
 \label{eq:euler}
\end{equation}
where $m_j$ is the $j$-th component of $\boldsymbol m$ and $\boldsymbol e_j$ is the unit vector in the $x_j$ direction.

For an ideal gas, the pressure and sound speed are given by
\begin{equation}
 p(\boldsymbol{U})=(\gamma-1)\left(E-\frac{|\boldsymbol m|^2}{2\rho}\right),\qquad
 c(\boldsymbol{U})=\sqrt{\frac{\gamma p(\boldsymbol{U})}{\rho}},
 \label{eq:euler-closure}
\end{equation}
where $\gamma>1$ is the ratio of specific heats and $|\cdot|$ denotes the Euclidean norm.
We use $\gamma=1.4$ in the numerical experiments.
A state is physically admissible when both density and pressure are positive.
The admissible set is therefore
\begin{equation}
 \mathcal G=\{\boldsymbol{U}:\rho>0,\ p(\boldsymbol{U})>0\}.
 \label{eq:admissible-set}
\end{equation}
For a unit normal $\boldsymbol n=(n_1,\ldots,n_d)^{\mathsf T}$, the normal physical flux is $\boldsymbol{F}_n(\boldsymbol{U})=\sum\limits_{j=1}^d n_j\boldsymbol{F}_j(\boldsymbol{U})$.

\subsection{Polynomial representation}
\label{subsec:dg-discretization}

In this subsection, we represent the conservative state by a polynomial in each cell and use this representation to define cell averages and face traces.

Let $\mathcal T_h$ be a Cartesian partition of $\Omega$ in which neighboring cells meet at a common vertex or along a common face.
For each cell $K\in\mathcal T_h$, denote the cell center by $\boldsymbol x_K$ and the cell volume by $|K|$.
The side length of $K$ in the $x_j$ direction is $h_{K,j}$.
We set $h_K=\operatorname{diam}(K)$ and take $h=\max\limits_{K\in\mathcal T_h}h_K$ as the mesh size.
On a uniform mesh with equal side lengths, $\Delta x$ denotes the common cell width.

On each cell, we approximate each component of the conservative state by a polynomial of total degree at most $k$, where $k\geq1$ is an integer.
The space of these scalar polynomials on $K$ is $\mathbb P^k(K)$, which has dimension $M_k=\binom{k+d}{d}$.
We write $n_{\rm var}$ for the number of components of the conservative state.
These components are density, the $d$ momentum components, and total energy per unit volume.
The DG approximation space is
\begin{equation}
 V_h^k=\{\boldsymbol V\in[L^2(\Omega)]^{n_{\rm var}}:\boldsymbol V|_K\in[\mathbb P^k(K)]^{n_{\rm var}},\ K\in\mathcal T_h\},
 \qquad n_{\rm var}=d+2,
 \label{eq:prelim-space}
\end{equation}

In cell $K$, we use reference coordinates $\xi_j=2(x_j-x_{K,j})/h_{K,j}$, where $x_{K,j}$ is the $j$-th coordinate of the cell center.
Let $P_a$ denote the Legendre polynomial of degree $a$ with the standard normalization $P_a(1)=1$ \cite{NISTDLMF}.
Each multi-index $\boldsymbol\alpha=(\alpha_1,\ldots,\alpha_d)$ has nonnegative integer entries and total degree $|\boldsymbol\alpha|=\sum\limits_{j=1}^d\alpha_j\leq k$.
The index $\ell$ labels these multi-indices, with $\ell=0$ for $\boldsymbol\alpha=\boldsymbol 0$.
The basis function for mode $\ell$ is $\phi_{K,\ell}(\boldsymbol x)=\prod\limits_{j=1}^d P_{\alpha_j}(\xi_j)$.

The modal expansion of the discrete state $\boldsymbol U_h$ and the orthogonality relation for the basis functions are
\begin{equation}
 \boldsymbol{U}_h|_K=\sum_{\ell=0}^{M_k-1}\boldsymbol{U}_{K,\ell}\phi_{K,\ell},\qquad
 \int_K\phi_{K,\ell}\phi_{K,r}\,\mathrm d\boldsymbol x
 =|K|\mu_\ell\delta_{\ell r},\qquad \phi_{K,0}=1,
 \label{eq:modal-expansion}
\end{equation}
where $\boldsymbol U_{K,\ell}$ is the coefficient vector for mode $\ell$ and $\mu_\ell=\prod\limits_{j=1}^d(2\alpha_j+1)^{-1}$.
The Kronecker delta $\delta_{\ell r}$ is one when $\ell=r$ and zero otherwise.
The diagonal entry of the mass matrix for mode $\ell$ is $m_{K,\ell}=|K|\mu_\ell$.

Each nonconstant basis function is orthogonal to the constant function, so its integral over $K$ is zero.
The constant coefficient therefore equals the cell average
\begin{equation}
 \boldsymbol{U}_{K,0}=\overline{\boldsymbol{U}}_K=|K|^{-1}\int_K \boldsymbol{U}_h\,\mathrm d\boldsymbol x.
 \label{eq:mean-mode}
\end{equation}
The nonconstant modal coefficients determine the deviation of the cell polynomial from its average.
Orthogonality gives the squared $L^2$ norm per unit cell volume as
\begin{equation}
 \frac1{|K|}\int_K|\boldsymbol{U}_h|^2\,\mathrm d\boldsymbol x
 =|\overline{\boldsymbol{U}}_K|^2+\sum_{\ell=1}^{M_k-1}\mu_\ell|\boldsymbol{U}_{K,\ell}|^2.
\end{equation}

Let $K^-$ and $K^+$ be the two cells adjacent to an interior face $f$.
At the $q$-th face quadrature point $\boldsymbol x_{f,q}$, we evaluate the polynomial from each side to obtain the two traces.
For each side, we denote the trace by $\boldsymbol U_{f,q}^\pm$ and collect the nonconstant modal coefficients in $\boldsymbol M^\pm$.
\begin{equation}
 \boldsymbol{U}_{f,q}^\pm=\boldsymbol{U}_h|_{K^\pm}(\boldsymbol x_{f,q}),\qquad
 \boldsymbol M^\pm=\{\boldsymbol{U}_{K^\pm,\ell}\}_{\ell=1}^{M_k-1}.
 \label{eq:interface-traces}
\end{equation}

Each trace is obtained by evaluating the cell polynomial, which includes the cell average and the nonconstant modal terms.
The baseline numerical flux takes these two traces as its state inputs.
Different cell polynomials can give the same trace at a face point.
For example, let $\delta$ be a nonzero scalar and consider the polynomials on the reference interval $[-1,1]$
\begin{equation}
 u_h^{(1)}(\xi)=1,\qquad
 u_h^{(2)}(\xi)=1+\delta[P_2(\xi)-P_1(\xi)],\qquad \delta\ne0,
 \label{eq:same-trace-example}
\end{equation}
which have the same cell average and the same trace at the right endpoint.
Their nonconstant modal coefficients differ.
This raises the question of whether information from the nonconstant modes of neighboring cells can improve the numerical flux.

\subsection{DG discretization}
\label{subsec:interface-flux}

To assemble the semidiscrete modal DG equations, we specify the face orientations, shared numerical fluxes, and quadrature rules.
We then derive the cell-average balance from the constant-mode equation and obtain global conservation by summing over all cells.

For each interior face $f$, fix a unit normal $\boldsymbol n_f$ pointing from $K^-$ to $K^+$.
For a scalar or vector trace $g$, define the jump at a face quadrature point as $\jump{g}=g^+-g^-$ \cite{oedg}.
We pair the periodic boundary faces and treat each pair as an interior face.
On a physical boundary, $\boldsymbol n_f$ is the outward unit normal.
The minus state is the interior trace, and the boundary condition gives the exterior plus state.

When both sides of a face have the same state, the numerical flux $\mathcal F$ equals the normal physical flux.
It changes sign when we exchange the two states and reverse the normal.
These conditions take the form
\begin{equation}
 \mathcal F(\boldsymbol{U},\boldsymbol{U};\boldsymbol n)=\boldsymbol{F}_{\boldsymbol{n}}(\boldsymbol{U}),\qquad
 \mathcal F(\boldsymbol{U}^-,\boldsymbol{U}^+;\boldsymbol n)=-\mathcal F(\boldsymbol{U}^+,\boldsymbol{U}^-;-\boldsymbol n).
 \label{eq:prelim-flux-properties}
\end{equation}
Let $\boldsymbol n_K$ be the outward unit normal of cell $K$ on $f$.
At the quadrature point $\boldsymbol x_{f,q}$, the shared numerical flux and the outward flux for cell $K$ are
\begin{equation}
 \widehat{\boldsymbol{F}}_{f,q}=\mathcal F(\boldsymbol{U}_{f,q}^-,\boldsymbol{U}_{f,q}^+;\boldsymbol n_f),\qquad
 \widehat{\boldsymbol{F}}_{n,K}(\boldsymbol x_{f,q})=\sigma_{Kf}\widehat{\boldsymbol{F}}_{f,q},
 \label{eq:two-state-flux}
\end{equation}
where $\sigma_{Kf}=\boldsymbol n_K\cdot\boldsymbol n_f\in\{-1,1\}$ is the orientation sign.
On an interior face, this sign is $+1$ for $K^-$ and $-1$ for $K^+$.

Let $\boldsymbol x_{K,r}$ and $\omega_{K,r}$ denote the volume quadrature points and weights.
The face quadrature points and weights are $\boldsymbol x_{f,q}$ and $\omega_{f,q}$.
The weights are positive and satisfy $\sum_r\omega_{K,r}=1$ and $\sum_q\omega_{f,q}=1$.
The two cells sharing a face use the same quadrature points and weights on that face.
Let $|f|$ denote the measure of face $f$.
In one dimension, each face is an endpoint, where we use $|f|=1$ and a single quadrature point with unit weight.

\begin{figure*}[!htbp]
 \centering
 \includegraphics[width=\textwidth]{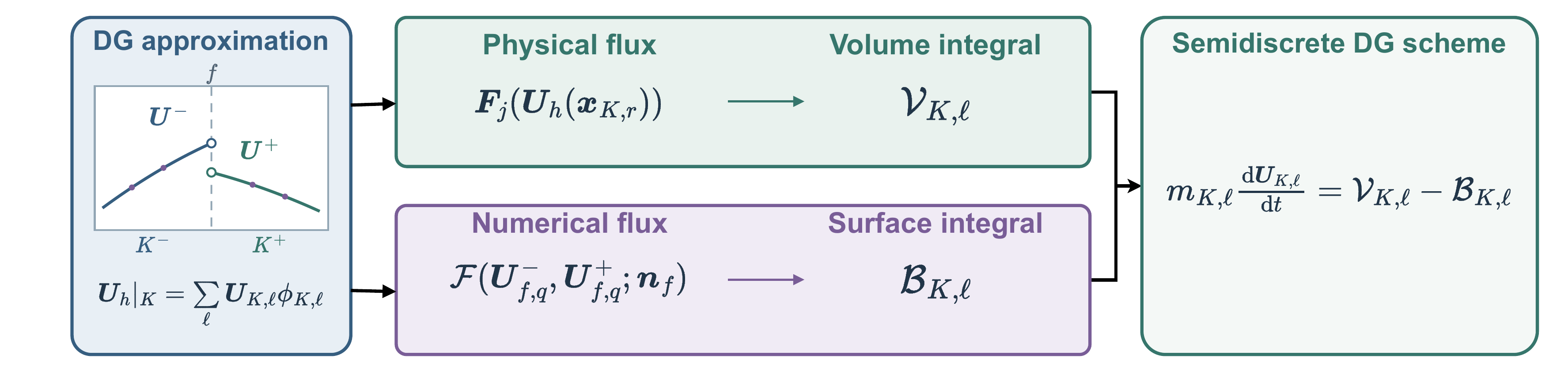}
 \caption{Assembly of the semidiscrete modal DG equations.
The volume integral uses the physical flux evaluated at the reconstructed solution within each cell.
The surface integral uses a numerical flux computed from the two traces at each face.
The difference between these terms gives the right-hand side of the modal equations.}
 \label{fig:dg-discrete-structure}
\end{figure*}

We multiply Eq. \eqref{eq:conservation-law} by $\phi_{K,\ell}$ and integrate over $K$.
We integrate the flux divergence by parts and use the numerical flux from Eq. \eqref{eq:two-state-flux} in the boundary term.
This gives the semidiscrete modal DG equations \cite{CockburnShu1998,cockburn2001}
\begin{equation}
 m_{K,\ell}\frac{\mathrm d\boldsymbol{U}_{K,\ell}}{\mathrm dt}
 =\mathcal V_{K,\ell}-\mathcal B_{K,\ell},\qquad \ell=0,\ldots,M_k-1.
 \label{eq:dg-modal}
\end{equation}
Quadrature gives the volume contribution $\mathcal V_{K,\ell}$ and the surface contribution $\mathcal B_{K,\ell}$ as
\begin{subequations}\label{eq:prelim-dg-contributions}
\begin{equation}
 \mathcal V_{K,\ell}
 =|K|\sum_r\omega_{K,r}\sum_{j=1}^d
 \boldsymbol{F}_j\bigl(\boldsymbol{U}_h(\boldsymbol x_{K,r})\bigr)
 \partial_{x_j}\phi_{K,\ell}(\boldsymbol x_{K,r}),
\end{equation}
\begin{equation}
 \mathcal B_{K,\ell}
 =\sum_{f\subset\partial K}\sigma_{Kf}|f|\sum_q\omega_{f,q}
 \widehat{\boldsymbol{F}}_{f,q}\phi_{K,\ell}(\boldsymbol x_{f,q}).
\end{equation}
\end{subequations}
As shown in Figure \ref{fig:dg-discrete-structure}, Eq. \eqref{eq:dg-modal} combines the volume term within each cell with the surface term that couples neighboring cells through the shared numerical flux.

For $\ell=0$, the test function $\phi_{K,0}=1$ has zero gradient, so the volume term vanishes.
Using $m_{K,0}=|K|$ and $\boldsymbol U_{K,0}=\overline{\boldsymbol U}_K$ in Eq. \eqref{eq:dg-modal}, we obtain the cell-average balance
\begin{equation}
 \frac{\mathrm d\overline{\boldsymbol{U}}_K}{\mathrm dt}
 =-\frac1{|K|}\sum_{f\subset\partial K}\sigma_{Kf}|f|\sum_q\omega_{f,q}\widehat{\boldsymbol{F}}_{f,q}.
 \label{eq:cell-average}
\end{equation}

We multiply Eq. \eqref{eq:cell-average} by $|K|$ and sum over all cells.
The two contributions from each interior face or periodic pair cancel because the same flux is used with opposite signs.
The remaining fluxes give the global conservation relation
\begin{equation}
 \frac{\mathrm d}{\mathrm dt}\sum_K|K|\overline{\boldsymbol{U}}_K
 =-\sum_{f\subset\partial\Omega}|f|\sum_q\omega_{f,q}\widehat{\boldsymbol{F}}_{f,q}.
 \label{eq:global-conservation}
\end{equation}
The sum on the right is over physical boundary faces, with outward fluxes.

Building on this conservative assembly, Section \ref{sec:method} uses a characteristic correction to the shared face flux to adjust transport between cells and damps the nonconstant modes to control variation within each cell.

\FloatBarrier

\section{PS-NDG discretization}
\label{sec:method}

Different cell polynomials can give the same face trace, as Eq. \eqref{eq:same-trace-example} illustrates, so we use the nonconstant modal coefficients from both cells to construct the flux correction.
We construct the characteristic flux correction and cellwise modal damping, then describe how they enter the Runge-Kutta stages and how their parameters are fitted along predicted trajectories.

\subsection{Characteristic flux correction}
\label{subsec:local-corrections}
\label{subsec:characteristic-flux}

We use the two traces to compute the jump and the nonconstant modal coefficients to help determine the correction weight for each characteristic field.

The numerical flux in Eq. \eqref{eq:two-state-flux} takes the two reconstructed traces as its state inputs.
At a quadrature point on face $f$, let $\boldsymbol U_f^\pm$ denote those traces of the current stage polynomial.
We omit the quadrature index $q$ from local quantities except in the flux increment.
The correction starts from the jump in conservative variables,
\begin{equation}
 \jump{\boldsymbol U}_f=\boldsymbol U_f^+-\boldsymbol U_f^-.
 \label{eq:method-conservative-jump}
\end{equation}

We obtain a reference state by taking the mean of the density, velocity, and pressure from the two traces.
Let $\mathbf R_f$ be the matrix of right eigenvectors of the normal Euler flux Jacobian at the corresponding conservative state \cite{Toro2009}.
The components of the jump in this basis are
\begin{equation}
 \alpha_f=\mathbf R_f^{-1}\jump{\boldsymbol U}_f.
 \label{eq:method-characteristic-jump}
\end{equation}
The components correspond to the two acoustic fields and the contact field, with an additional shear field in two dimensions.

We form the face input
\begin{equation}
 z_f=\chi_f\bigl(\boldsymbol U_f^-,\boldsymbol U_f^+,
                  \boldsymbol M^-,\boldsymbol M^+;
                  \boldsymbol n_f,\Delta x,\Delta t\bigr),
 \label{eq:method-face-input}
\end{equation}
where $\chi_f$ is the feature map and $\Delta t$ is the time step.
For the two-dimensional $P^2$ implementation, Appendix \ref{app:features} specifies the characteristic basis and feature maps.
The face map uses neural networks to compute $a_f$ from $z_f$, with one bounded, dimensionless weight to adjust dissipation in each characteristic field.
For a fixed nonzero jump, the weights can vary with the nonconstant modal coefficients of the two adjacent cells.

We bound the magnitudes of the normal wave speeds at the two traces by
\begin{equation}
 s_f
 =
 \max_{\pm}
 \bigl(
   |\boldsymbol{u}^{\pm}\cdot\boldsymbol{n}_f|
   +c^{\pm}
 \bigr),
 \qquad
 c^{\pm}=\sqrt{\frac{\gamma p^{\pm}}{\rho^{\pm}}},
 \label{eq:method-face-wave-speed}
\end{equation}
where $c^\pm$ are the sound speeds of the two trace states.
We weight the components of $\alpha_f$ by $a_f$ and transform back to conservative variables to obtain the candidate flux increment
\begin{equation}
 \delta\widehat{\boldsymbol F}_{f,q}
 =-\frac{r_ws_f}{2}\mathbf R_f\operatorname{diag}(a_f)\alpha_f,
 \qquad r_w>0,
 \label{eq:method-wave-proposal}
\end{equation}
where $r_w$ is a prescribed dimensionless scale.
A positive weight adds a jump-proportional dissipative term in its characteristic field, and a negative weight subtracts such a term.
When the two traces are equal, the jump and the candidate increment are both zero.

\begin{remark}
DGNet uses learned models for the Riemann solver and volume correction \cite{dgnet}.
PS-NDG uses the physical Euler volume flux and learns characteristic weights to adjust face dissipation.
The accepted face flux enters both cell balances with opposite signs.
\end{remark}

On interior and paired periodic faces, the accepted increment enters the shared flux defined in Section \ref{subsec:admissibility-certification}.
The increment is zero on physical boundaries.

\subsection{Modal damping}
\label{subsec:modal-damping}

The shared face flux correction adjusts transport between cells, and modal damping acts directly on the nonconstant coefficients that describe variation within each cell.
We use the local solution to set a damping rate for each total polynomial degree, so that components of different degrees can decay at different rates while preserving the cell average.

The feature map $\chi_K$ uses the cell average $\overline{\boldsymbol U}_K$, the nonconstant modal coefficients $\boldsymbol M_K=\{\boldsymbol U_{K,\ell}\}_{\ell=1}^{M_k-1}$, the cell width $\Delta x$, and the current time step $\Delta t$.
The cell map $\mathcal K_\psi$ uses a separate neural network with parameters $\psi$ to assign a damping amplitude $\kappa_{K,p}$ to each total degree $p=1,\ldots,k$.
\begin{equation}
 z_K=\chi_K\bigl(\overline{\boldsymbol U}_K,\boldsymbol M_K;\Delta x,\Delta t\bigr),
 \qquad
 \boldsymbol\kappa_K=\mathcal K_\psi(z_K)\in[0,\kappa_{\max}]^k,
 \label{eq:method-cell-amplitude-map}
\end{equation}
where $\kappa_{\max}>0$ is the prescribed upper bound on the dimensionless amplitudes.
Modes of the same total degree within a cell share one amplitude.
These modes span the part of $\mathbb P^p(K)$ that is orthogonal to $\mathbb P^{p-1}(K)$, so one amplitude scales the entire degree-$p$ component uniformly.

At each face quadrature point, we compute an activation value by comparing the squared normalized trace jump with the variation represented by the nonconstant modes on both sides of the face.
The cell activation factor $g_K\in[0,1]$ is the maximum of these values over all quadrature points on the cell boundary.
This factor reduces damping when the trace jumps are small relative to the modal variation.

For a nonconstant mode $\ell$ of total degree $p_\ell$, the damping rate is
\begin{equation}
 \nu_{K,\ell}=\frac{s_K}{\Delta x}\,g_K\,\kappa_{K,p_\ell}
 \quad(\ell\geq 1),
 \qquad
 \nu_{K,0}=0.
 \label{eq:method-cell-damping}
\end{equation}
Here $s_K=|\overline{\boldsymbol m}_K/\overline{\rho}_K|+c(\overline{\boldsymbol U}_K)$ is the local wave-speed scale evaluated at the cell average.
The factor $s_K/\Delta x$ gives the rate units of inverse time.
The same scalar rate applies to all conservative components of a given mode.

Damping contributes $-\nu_{K,\ell}\boldsymbol U_{K,\ell}$ to the time derivative of the modal coefficient.
The modal equation weights this derivative by the diagonal mass entry $m_{K,\ell}=|K|\mu_\ell$.
In the subsequent stage assembly, the resulting term $-m_{K,\ell}\nu_{K,\ell}\boldsymbol U_{K,\ell}$ enters directly as a cell contribution.

\subsection{Flux limiting and positivity preservation}
\label{subsec:admissibility-certification}

The candidate flux increment affects the interface entropy residual and the stage means of the adjacent cells, so we limit it relative to a baseline flux that gives admissible stage means.
We use the accepted shared flux in the modal update and then apply a mean-preserving limiter to enforce the density and pressure floors at prescribed evaluation points.

\paragraph{Constructing the baseline flux.}
At quadrature point $q$ on face $f$, we use limited traces for the high-order flux $\widehat{\boldsymbol F}_{f,q}^{H}$ and adjacent cell averages for the low-order flux $\widehat{\boldsymbol F}_{f}^{L}$.
Their convex combination defines the baseline flux \cite{HuAdamsShu2013},
\begin{equation}
 \widehat{\boldsymbol{F}}_{f,q}^A
 =\widehat{\boldsymbol{F}}_f^L
 +\lambda_f^A\bigl(\widehat{\boldsymbol{F}}_{f,q}^H
                  -\widehat{\boldsymbol{F}}_f^L\bigr),
 \qquad 0\leq\lambda_f^A\leq1.
 \label{eq:method-anchor}
\end{equation}
Both adjacent cells and all quadrature points on the face use the same factor $\lambda_f^A$.
Starting from $\lambda_f^A=1$, we reduce the relevant factors until every baseline stage mean is finite and its density and pressure exceed the prescribed floors.
We reject the time step if the low-order update produces an inadmissible stage mean.
The admissible baseline means provide a fallback for the increment search.

\paragraph{Limiting the entropy residual.}
For the Euler entropy $\eta=-\rho\log(p/\rho^\gamma)/(\gamma-1)$, let $\boldsymbol v=\nabla_{\boldsymbol U}\eta$ be the entropy variables and $\psi_n=\boldsymbol m\cdot\boldsymbol n_f$ the normal entropy potential \cite{Tadmor2003}.
At point $q$ on face $f$, we set $r_A=\jump{\boldsymbol v}\cdot\widehat{\boldsymbol F}_{f,q}^{A}-\jump{\psi_n}$ and choose the largest $\beta_{f,q}\in[0,1]$ that satisfies
\begin{equation}
 \jump{\boldsymbol v}\cdot
 \bigl(\widehat{\boldsymbol F}_{f,q}^A+\beta_{f,q}\delta\widehat{\boldsymbol F}_{f,q}\bigr)
 -\jump{\psi_n}
 \leq\max(r_A,0).
 \label{eq:method-entropy}
\end{equation}
The corrected residual remains nonpositive when the baseline residual is nonpositive and cannot exceed the baseline value when that value is positive.

\paragraph{Accepting the flux increment.}
The stage mean of a cell depends on the increments on all its faces, so we test the mean after assembling these contributions.
At Runge-Kutta stage $s$, let $\overline{\boldsymbol U}_K^{A,s}$ be the baseline mean and $\tau_s=b_s\Delta t$ the coefficient of the spatial increment, where $b_s$ is the stage weight.
We collect the trial factors $\lambda_f\in[0,1]$ in $\boldsymbol\lambda$, with one factor shared by both cells and all quadrature points on each face.
The updated stage mean is
\begin{equation}
 \overline{\boldsymbol{U}}_K^s(\boldsymbol\lambda)
 =\overline{\boldsymbol{U}}_K^{A,s}
 -\frac{\tau_s}{|K|}\sum_{f\subset\partial K}
 \sigma_{Kf}|f|\lambda_f
 \sum_q\omega_{f,q}\beta_{f,q}\delta\widehat{\boldsymbol{F}}_{f,q}.
 \label{eq:method-certified-mean}
\end{equation}
Starting from $\lambda_f=1$, we reduce the factors on the faces of any cell whose stage mean fails the test and then recheck the affected means.
After a prescribed number of reductions, we permanently set the incident face factors to zero for any cell that still fails.
Setting all face factors of a cell to zero recovers its admissible baseline mean.
For finite candidate increments and admissible baseline means, this fallback ensures that the search terminates (Proposition \ref{thm:psndg-structure}).
With the accepted factors $\lambda_f^{\rm adm}$, the shared flux is
\begin{equation}
 \widehat{\boldsymbol{F}}_{f,q}^{\rm PS}
 =\widehat{\boldsymbol{F}}_{f,q}^A
 +\lambda_f^{\rm adm}\beta_{f,q}\delta\widehat{\boldsymbol{F}}_{f,q}.
 \label{eq:psndg-flux}
\end{equation}
The entropy residual is affine in the increment factor, so further reducing the increment preserves the bound at each quadrature point.
The shared flux enters the two cells' modal surface terms with opposite signs, so interior face contributions cancel in the global mean balance.

\paragraph{Limiting the stage polynomial.}
Once the stage mean passes the check, we test density and pressure at the prescribed points of the updated polynomial.
We contract the polynomial $\boldsymbol U_h$ toward its cell average $\overline{\boldsymbol U}_K$ \cite{ZhangShu2010},
\begin{equation}
 \mathcal P_K(\boldsymbol{U}_h)
 =\overline{\boldsymbol{U}}_K
 +\theta_K\bigl(\boldsymbol{U}_h-\overline{\boldsymbol{U}}_K\bigr),
 \qquad 0\leq\theta_K\leq1.
 \label{eq:method-positivity}
\end{equation}
We choose $\theta_K$ to enforce both floors at the evaluation points.
Scaling all nonconstant modes by $\theta_K$ preserves the accepted stage mean.
The same limiter supplies admissible traces before flux evaluation.
The factor searches are specified in Appendix \ref{app:constraint-gradients}.

\begin{remark}
In the Bernstein configuration for two-dimensional $P^2$, we use the tensor-product representation in Eq. \eqref{eq:bernstein-controls}.
The basis functions are nonnegative and sum to one at each point, so the state there is a convex combination of the control states.
By convexity of the admissible set, if all control states satisfy the density and pressure floors, the same bounds hold throughout the cell.
\end{remark}

\subsection{Time integration and training}
\label{subsec:rk-stage-evolution}
\label{subsec:method-training}

In this subsection, we describe time integration and the full training procedure for PS-NDG.
The shared face flux correction and modal damping enter the same DG update at each Runge-Kutta stage, and we fit the parameters along trajectories generated by this scheme.

\paragraph{Stage assembly and time integration.}
Let $\mathcal P$ denote the cellwise positivity limiter of Section \ref{subsec:admissibility-certification}.
The input to stage $s$ is the limited polynomial $Q_h^{(s-1)}=\mathcal P(\boldsymbol U_h^{(s-1)})$.
We reconstruct the two face traces from this input and evaluate the physical Euler flux at the volume quadrature points.
The candidate face increment and damping rate are computed from the same input, using Eqs. \eqref{eq:method-wave-proposal} and \eqref{eq:method-cell-damping}, respectively.
The accepted increment enters the surface term through the shared flux of Eq. \eqref{eq:psndg-flux}, while damping enters the operator directly as a cell term.
For a modal coefficient $\boldsymbol U_{K,\ell}$ of the limited input, its rate $\mathcal L_{K,\ell}^{\rm PS}$ satisfies
\begin{equation}
 m_{K,\ell}\mathcal L_{K,\ell}^{\rm PS}
 =\mathcal V_{K,\ell}-\mathcal B_{K,\ell}^{\rm PS}
 -m_{K,\ell}\nu_{K,\ell}\boldsymbol{U}_{K,\ell},
 \qquad \nu_{K,0}=0.
 \label{eq:method-dg-rate}
\end{equation}
The volume term $\mathcal V_{K,\ell}$ uses the quadrature in Eq. \eqref{eq:prelim-dg-contributions}.
The surface term $\mathcal B_{K,\ell}^{\rm PS}$ uses the face sum in that equation with the accepted shared flux.
For the constant mode, the volume and damping terms vanish, so the updated mean agrees with the stage mean tested in Eq. \eqref{eq:method-certified-mean}.

We advance the solution with the second-order strong stability preserving Runge-Kutta method (SSPRK2) \cite{GottliebShuTadmor2001}.
Set the step origin to $\boldsymbol U_h^{(0)}=\mathcal P(\boldsymbol U_h^n)$ and let $\mathcal L_h^{{\rm PS},s}$ be the assembled operator at stage $s$.
The stage update of all modes followed by polynomial limiting is
\begin{equation}
 \boldsymbol U_h^{(s)}
 =\mathcal P\!\left(
 a_s\boldsymbol U_h^{(0)}+
 b_s\left[Q_h^{(s-1)}+\Delta t\,
 \mathcal L_h^{{\rm PS},s}\bigl(Q_h^{(s-1)}\bigr)\right]
 \right),\qquad s=1,2.
 \label{eq:method-rk}
\end{equation}
The weights are $(a_1,b_1)=(0,1)$ and $(a_2,b_2)=(1/2,1/2)$, giving $\tau_1=\Delta t$ and $\tau_2=\Delta t/2$ in the stage-mean test.
We recompute the fluxes, acceptance factors, and damping rates from the new limited input at the second stage.
The time step returns $\boldsymbol U_h^{n+1}=\boldsymbol U_h^{(2)}$.
Algorithm \ref{alg:psndg-step} gives the stage sequence and the low-order mean test that can reject the step.

\begin{algorithm*}[!htbp]
\caption{One PS-NDG time step.}
\label{alg:psndg-step}
\small
\DontPrintSemicolon
\KwIn{Polynomial $\boldsymbol U_h^n$, time step $\Delta t$, and network parameters $\theta$}
\KwOut{Updated polynomial $\boldsymbol U_h^{n+1}$ or step rejection}
$\boldsymbol U_h^{(0)}\gets\mathcal P(\boldsymbol U_h^n)$\;
\For{$s=1,2$}{
 $Q_h^{(s-1)}\gets\mathcal P(\boldsymbol U_h^{(s-1)})$\;
 Reconstruct the traces and evaluate the physical volume fluxes from $Q_h^{(s-1)}$\;
 Evaluate the low-order stage means for the baseline construction in Eq. \eqref{eq:method-anchor}\;
 \If{any low-order stage mean fails the admissibility test}{
  \KwRet step rejection\;
 }
 Construct the baseline flux $\widehat{\boldsymbol F}^A$\;
 Compute the candidate increment $\delta\widehat{\boldsymbol F}$ and damping rate $\nu$ from $Q_h^{(s-1)}$\;
 Set $\delta\widehat{\boldsymbol F}$ to zero on physical boundary faces\;
 Compute $\beta$ from Eq. \eqref{eq:method-entropy}, then the shared $\lambda^{\rm adm}$ from Eq. \eqref{eq:method-certified-mean}\;
 Form the accepted shared flux and assemble $\mathcal L_h^{{\rm PS},s}$ using Eq. \eqref{eq:method-dg-rate}\;
 Update all modes and limit the resulting polynomial using Eq. \eqref{eq:method-rk}\;
}
\KwRet $\boldsymbol U_h^{(2)}$\;
\end{algorithm*}

Rejection at either stage ends the current attempt.
When retries are allowed, the time integrator replaces the rejected step by two half steps starting from the step origin.
Setting the characteristic increment and damping rate to zero recovers the baseline update.

\begin{figure*}[!htbp]
 \centering
 \includegraphics[width=\textwidth]{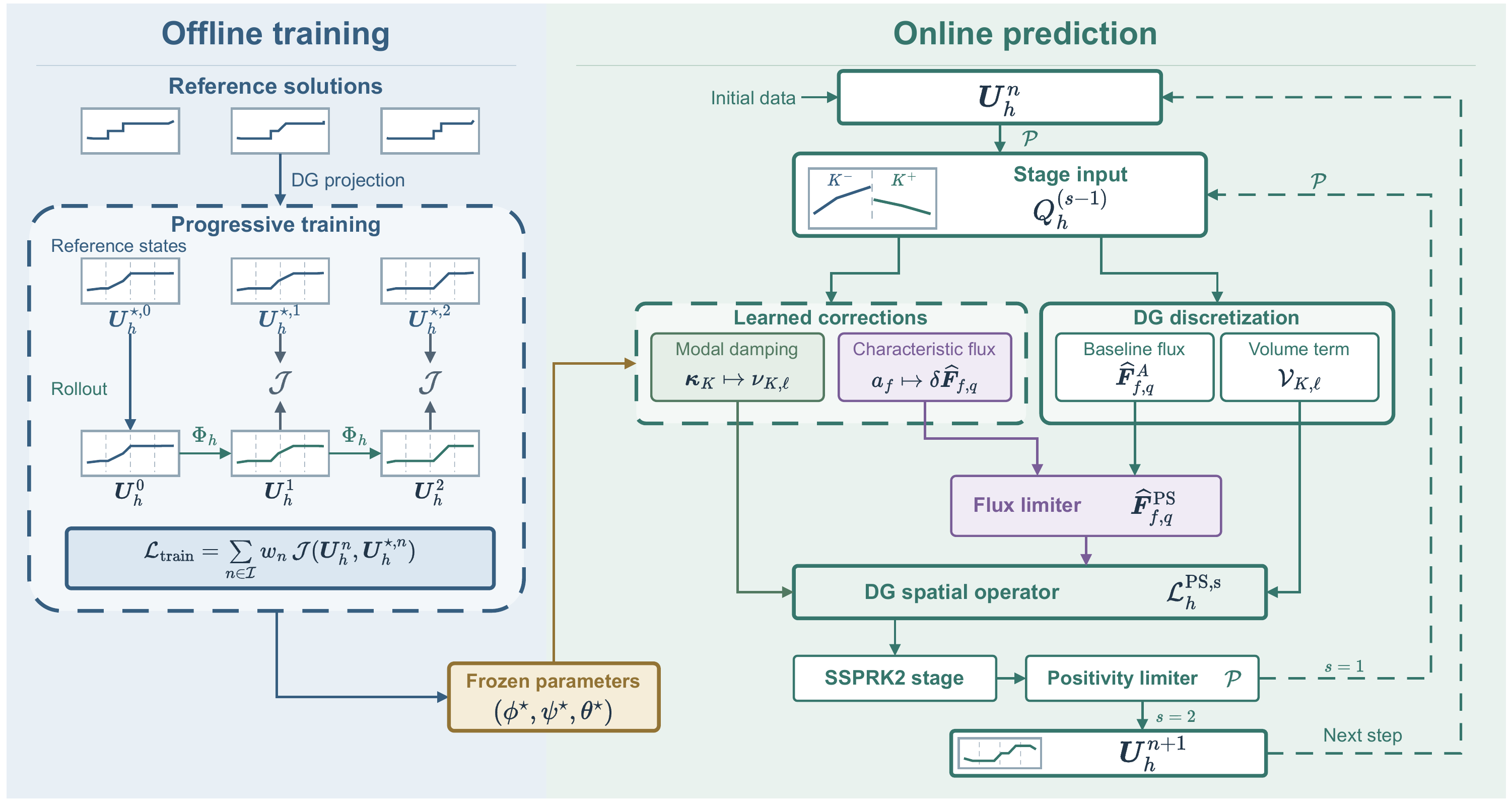}
 \caption{Offline fitting of the two-dimensional PS-NDG model uses a cell-average loss for the base maps and a mean/full-modal loss for the residual face map.
Online integration uses fixed parameters selected by validation to compute the shared face flux correction and modal damping.}
 \label{fig:psndg-workflow}
\end{figure*}

\paragraph{Training objective.}
For network parameters $\theta$, denote the completed update over $[t_n,t_{n+1}]$ by
\begin{equation}
 \Phi_{h,n}^{\theta}:\mathcal D_{h,n}^{\theta}\subset V_h^k\longrightarrow V_h^k,
 \qquad \boldsymbol U_h^{n+1}=\Phi_{h,n}^{\theta}(\boldsymbol U_h^n).
 \label{eq:method-evolution-map}
\end{equation}
Its domain $\mathcal D_{h,n}^{\theta}$ consists of inputs for which the Runge-Kutta stages and any prescribed retry substeps complete the interval.
Figure \ref{fig:psndg-workflow} shows how this update generates training trajectories and how the parameters selected by validation are used for prediction.

At each selected endpoint $t_n$, the last application of Eq. \eqref{eq:method-evolution-map} gives $\boldsymbol U_h^n(\theta)=\Phi_{h,n-1}^{\theta}(\boldsymbol U_h^{n-1}(\theta))$.
The target at the same time is $\boldsymbol U_h^{\star,n}=\Pi_h\boldsymbol U^\star(\cdot,t_n)$, where $\Pi_h$ projects onto the DG space.
For component $c$ with scale $d_c>0$, the scaled modal difference is $e_{K,\ell,c}^n=(U_{K,\ell,c}^n(\theta)-U_{K,\ell,c}^{\star,n})/d_c$.
Using the modal weights $\mu_\ell$ from Section \ref{sec:prelim}, we form
\begin{equation}
 E_c^0(n)=\sum_K\frac{|K|}{|\Omega|}|e_{K,0,c}^n|^2,
 \qquad
 E_c^F(n)=\sum_K\frac{|K|}{|\Omega|}\sum_\ell\mu_\ell|e_{K,\ell,c}^n|^2 .
 \label{eq:method-component-errors}
\end{equation}
The cell-average error $E_c^0(n)$ uses the constant mode, and the full-polynomial error $E_c^F(n)$ includes every mode.
With fixed normalizers $n_c^0,n_c^F>0$ and sums over $c=1,\ldots,n_{\rm var}$, the endpoint objective is
\begin{equation}
 \mathcal E_{\rm mean}^n=\frac{1}{n_{\rm var}}\sum_c\frac{E_c^0(n)}{n_c^0},
 \qquad
 \mathcal E_{\rm poly}^n=\frac{1}{n_{\rm var}}\sum_c\frac{E_c^F(n)}{n_c^F},
 \qquad
 \mathcal J_n=\tfrac12\bigl(\mathcal E_{\rm mean}^n+\mathcal E_{\rm poly}^n\bigr).
 \label{eq:method-loss}
\end{equation}
For any pair of DG states $(W,Z)$, we write $E_c^0(W,Z)$, $E_c^F(W,Z)$, and $\mathcal J(W,Z)$ for the same quantities formed from their modal difference.
For two-dimensional residual fitting, the RKDG normalizers are defined in Eq. \eqref{eq:implementation-loss-normalizers}.
Equation \eqref{eq:psnsg-norm-equivalence} bounds the objective in terms of the polynomial error.
For the selected endpoint indices $n\in\mathcal I$ and temporal weights $w_n>0$, the training loss is
\begin{equation}
 \mathcal L_{\rm train}(\theta)=\sum_{n\in\mathcal I}w_n\mathcal J_n.
 \label{eq:method-discrete-loss}
\end{equation}

\paragraph{Progressive fitting.}
Each window after the first starts from the predicted final state of the preceding window.
We hold this inherited state fixed during differentiation, so the fit uses states that carry errors from earlier predictions and computes gradients within the current window.

For the two-dimensional PS-NDG model, we fit the base face-weight and damping maps using a normalized cell-average loss with $g_K=1$.
We select the base parameters by validation.
We then fix these parameters and fit the zero-initialized residual face map using the mean/full-modal loss in Eq. \eqref{eq:method-discrete-loss}.
This second fitting phase and prediction use the activation factor $g_K$ computed from trace jumps and modal variation as described in Section \ref{subsec:modal-damping}.
The discretization settings and training parameters are summarized in Tables \ref{tab:b-discretization} and \ref{tab:b-training-settings}, respectively.

\FloatBarrier

\section{Theoretical analysis}
\label{sec:analysis}

This section establishes the structural properties of PS-NDG and bounds the effects of coefficient errors and input perturbations.
The single-step bounds give conditions for stability and convergence over a finite time interval.

\subsection{Conservation, dissipation, and admissibility}
\label{sec:psnsg-structure}

Consider a PS-NDG time step on a finite mesh, with a finite set of prescribed evaluation points and positive density and pressure floors in each cell.
At each stage, assume that the face traces are admissible and that the characteristic matrices used in the correction are nonsingular.
Assume also that the candidate flux increments and the polynomial values at the prescribed points are finite.
The low-order stage means pass fixed tests that depend only on the cell mean and enforce lower bounds strictly above the evaluation floors.

At each interior or paired periodic face, PS-NDG uses the same quadrature and accepted numerical flux for both cells, with opposite orientation signs.
The damping rates in Eq. \eqref{eq:method-cell-damping} are nonnegative and vanish for the constant mode.
The low-order means provide admissible fallback states for the baseline search, and the baseline means serve the same purpose in the search for the learned flux increment.
The polynomial limiter scales the nonconstant modes by a factor that passes the tests at the prescribed points.

Let $D$ be a fixed positive diagonal matrix that scales the conservative components, and set
\begin{equation}
 \langle V,W\rangle_D=\frac{1}{|\Omega|}\int_\Omega(D^{-1}V)\cdot(D^{-1}W)\,\mathrm dx,
 \qquad \|V\|_D^2=\langle V,V\rangle_D.
 \label{eq:psnsg-norm}
\end{equation}

\begin{proposition}[Structural properties of PS-NDG]
\label{thm:psndg-structure}
\leavevmode\par
\begin{enumerate}[(i)]
\item Conservation.
Each step balances the change in the domain integral of the conserved state against the outward numerical flux through the physical boundary.
The learned correction can change the flux between neighboring cells while preserving this balance.

\item Modal dissipation.
Modal damping leaves the cell mean unchanged and contributes a nonpositive term to the time derivative of $\|V\|_D^2/2$ in the semidiscrete equation.
The network selects a damping amplitude for each polynomial degree.

\item Admissibility of stage means.
The coupled search over face factors terminates with stage means that satisfy the density and pressure bounds.

\item Admissibility at prescribed points.
The limited polynomial satisfies the density and pressure floors at every prescribed point and preserves the accepted cell mean.
\end{enumerate}
\end{proposition}

\begin{proof}[Proof sketch]
Testing the stage equation with the constant basis function leaves only the face fluxes in the spatial residual.
The contributions from the two sides of each interior or paired periodic face cancel in the sum over cells.
The SSPRK2 weights give the step balance because limiting preserves the means.
For $\mathcal D_h(V)$ with modal coefficients $\nu_{K,\ell}V_{K,\ell}$, orthogonality yields
\begin{equation}
 \langle V,-\mathcal D_h(V)\rangle_D
 =-\sum_K\frac{|K|}{|\Omega|}\sum_{\ell\geq1}
      \mu_\ell\nu_{K,\ell}|D^{-1}V_{K,\ell}|^2\leq0 .
 \label{eq:psnsg-modal-dissipation}
\end{equation}
Each round of permanent zeroing restores at least one failing cell to its admissible fallback mean.
That cell remains admissible, so either search takes at most $\#\mathcal T_h$ such rounds.
As the contraction factor tends to zero, the state at each prescribed point approaches the accepted mean.
Continuity at that mean and the finite set of points give a positive factor that satisfies both floors.
See Appendix \ref{app:psnsg-conservation} for the full proof.
\end{proof}

\subsection{Stage approximation and single-step stability}
\label{sec:psnsg-modal}

Fix the limited stage input $Q_h$, the initial polynomial of the substep, stage weights, stage time, step size $\delta t>0$, and boundary data.
The learned and reference coefficients use the same local features, and both updates complete the stage with the same baseline flux and volume term.
Write $\Delta X=X^\theta-X^{\mathrm{ref}}$.
Let $\mathcal B_h$ be the signed DG face lifting and $\chi^j=\lambda^{\rm adm,j}\beta^j$ for $j\in\{\theta,\mathrm{ref}\}$.

\begin{lemma}[Coefficient perturbations at a fixed stage]
\label{lem:analysis-coefficient}
Assume finite stage data, admissible means and traces, and nonsingular characteristic matrices at the corrected face quadrature points.
If $\max_{f,q}\|\Delta a_{f,q}\|_\infty\leq\varepsilon_a$ and $\max_K\|\Delta\boldsymbol\kappa_K\|_\infty\leq\varepsilon_\kappa$, then
\begin{equation}
 \|\mathcal B_h\Delta F_{\rm acc}-(\Delta\mathcal D_h)Q_h\|_D
 \leq A_Q\varepsilon_a+B_Q\varepsilon_\kappa+R_F .
 \label{eq:analysis-operator-perturbation}
\end{equation}
The constants $A_Q,B_Q$ depend on the mesh and fixed stage data, and $R_F=\|\mathcal B_h[(\Delta\chi)\delta\widehat F^{\mathrm{ref}}]\|_D$ accounts for the change in the acceptance factor.
\end{lemma}

\begin{proof}[Proof sketch]
The fixed input gives a common characteristic basis and jump.
Subtracting the flux increments and damping terms yields
\begin{equation}
 \Delta(\delta\widehat F)=-\tfrac{r_ws_f}{2}\mathbf R_f\operatorname{diag}(\Delta a)\alpha_f,
 \qquad
 \Delta(\nu_{K,\ell}Q_{K,\ell})=(\Delta\nu_{K,\ell})Q_{K,\ell}.
 \label{eq:analysis-coefficient-transfer}
\end{equation}
Each weight difference is multiplied by its characteristic jump component.
Both candidate increments vanish when the traces coincide.
Using $F_{\rm acc}^j=\chi^j\delta\widehat F^j$ gives
\begin{equation}
 \Delta F_{\rm acc}=\chi^\theta\Delta(\delta\widehat F)
                         +(\Delta\chi)\delta\widehat F^{\mathrm{ref}} .
 \label{eq:analysis-accepted-transfer}
\end{equation}
Appendix \ref{app:analysis-learned} derives $A_Q$ and $B_Q$ from the lifting estimate and modal orthogonality.
\end{proof}

\begin{lemma}[Forward Euler perturbation bound]
\label{lem:analysis-euler}
Fix the network parameters and a step size $\delta t>0$.
At stage $s$, let $e$ be the difference of two limited stage inputs and $\delta L_s$ the difference of their assembled spatial residuals, including flux acceptance for the respective initial polynomials.
Suppose the residuals satisfy
\begin{equation}
 \langle e,\delta L_s\rangle_D\leq\mu_s\|e\|_D^2,
 \qquad \|\delta L_s\|_D\leq K_s\|e\|_D,\qquad \mu_s,K_s\geq0 .
 \label{eq:analysis-stage-stability-hypotheses}
\end{equation}
Then $\|e+\delta t\,\delta L_s\|_D\leq g_s\|e\|_D$, where $g_s=(1+2\mu_s\delta t+K_s^2\delta t^2)^{1/2}$.
\end{lemma}

\begin{proof}
Expanding the squared norm and using Eq. \eqref{eq:analysis-stage-stability-hypotheses} gives the bound $g_s^2\|e\|_D^2$.
\end{proof}

\begin{theorem}[Stage approximation and SSPRK2 stability]
\label{thm:analysis-learned}
Let $Y^j$ and $W^j=\mathcal P_{\vartheta^j}Y^j$ be the stage polynomials before and after contraction.
Under the hypotheses of Lemma \ref{lem:analysis-coefficient}, with $\tau=b_s\delta t$,
\begin{equation}
 \|W^\theta-W^{\mathrm{ref}}\|_D
 \leq\tau(A_Q\varepsilon_a+B_Q\varepsilon_\kappa+R_F)+R_P ,
 \label{eq:analysis-stage-perturbation}
\end{equation}
where $R_P=\|(\mathcal P_{\vartheta^\theta}-\mathcal P_{\vartheta^{\mathrm{ref}}})Y^{\mathrm{ref}}\|_D$.
If the two updates select the same acceptance and contraction factors and $\varepsilon_a,\varepsilon_\kappa\leq\varepsilon$, then $\|W^\theta-W^{\mathrm{ref}}\|_D\leq\tau(A_Q+B_Q)\varepsilon$.

Suppose the SSPRK2 steps from $U_h$ and $V_h$ complete with common network parameters, step size, and boundary data.
Assume common scaling factors in each pair of initial, stage-input, and stage-output limitings, and that both stage comparisons satisfy Eq. \eqref{eq:analysis-stage-stability-hypotheses}.
The step map $\Phi^\theta$ satisfies
\begin{equation}
 \|\Phi^\theta(U_h)-\Phi^\theta(V_h)\|_D
 \leq\tfrac12(1+g_1g_2)\|U_h-V_h\|_D .
 \label{eq:analysis-ssprk-stability}
\end{equation}
\end{theorem}

\begin{proof}[Proof sketch]
Polynomial scaling with fixed factors is non-expansive by Lemma \ref{lem:appendix-scaling}.
The baseline cancels in the difference before contraction, and inserting $\mathcal P_{\vartheta^\theta}Y^{\mathrm{ref}}$ gives
\begin{equation}
 \Delta W=\tau\mathcal P_{\vartheta^\theta}
       [\mathcal B_h\Delta F_{\rm acc}-(\Delta\mathcal D_h)Q_h]
    +(\mathcal P_{\vartheta^\theta}-\mathcal P_{\vartheta^{\mathrm{ref}}})Y^{\mathrm{ref}}.
 \label{eq:analysis-stage-family}
\end{equation}
Lemma \ref{lem:analysis-coefficient} bounds the first term.
For the step estimate, Lemma \ref{lem:analysis-euler} bounds the first-stage difference by $g_1\|U_h-V_h\|_D$.
The second stage forms a convex combination of the limited initial polynomial and the second forward Euler update, whose differences have amplification factors at most $1$ and $g_2g_1$, respectively.
The common contractions preserve these bounds.
\end{proof}

\subsection{Fully discrete stability and convergence}
\label{sec:psnsg-propagation}

Fix the network parameters and a partition $0=t_0<\cdots<t_N\leq T$.
Let $\Phi_n$ be the PS-NDG update on $[t_n,t_{n+1}]$, including accepted substeps.
Compared updates share boundary data and a substep partition.
For each accepted substep of size $\delta t$, assume the complete update $\mathcal S_{\delta t}^\theta$ satisfies
\begin{equation}
 \|\mathcal S_{\delta t}^\theta(V_h)-\mathcal S_{\delta t}^\theta(W_h)\|_D
 \leq e^{C\delta t}\|V_h-W_h\|_D,
 \label{eq:analysis-complete-substep}
\end{equation}
with $C$ uniform in the mesh and step sizes.
The hypotheses of the single-step estimate in Theorem \ref{thm:analysis-learned}, together with $\mu_s+\delta t K_s^2\leq C_*$ for a uniform $C_*$, are sufficient for this bound.

For the error estimate, let $U$ be the exact solution and set $Z_h^n=\Pi_hU(t_n)$, where $\Pi_h$ is the componentwise $L^2$ projection.
Assume $\|U(t_n)-Z_h^n\|_D=O(h^q)$ uniformly over the mesh family and time levels, with $h$ the maximum cell diameter.
The stability assumptions also apply when $\Phi_n$ is evaluated at $U_h^n$ and $Z_h^n$.
Let $\Psi_n$ use the reference coefficients in the same DG and RK scheme, and assume the local consistency bound
\begin{equation}
 \|Z_h^{n+1}-\Psi_n(Z_h^n)\|_D
 \leq C_0\Delta t_n(h^q+\Delta t_n^r),
 \qquad \Delta t_n=t_{n+1}-t_n,\quad q,r>0 .
 \label{eq:analysis-comparison-consistency}
\end{equation}
From $Z_h^n$, the reference, learned, and stage-replacement updates must complete the same substep partition.
Assume Lemma \ref{lem:analysis-coefficient} applies at each replaced stage.
Let $G_{n,s}$ bound the amplification of the replaced-stage output difference through the remaining learned stages to $t_{n+1}$ in the two successive mixed updates.

Let $\varepsilon(\theta)$ be the maximum absolute difference between the learned and reference coefficients, taken over both maps and all features evaluated in the reference stages.
For the parameter class $\Theta$ and $\theta\in\Theta$, define the best approximation error and the excess coefficient error by
\begin{equation}
 \varepsilon_{\rm app}=\inf_{\xi\in\Theta}\varepsilon(\xi),
 \qquad \varepsilon_{\rm fit}=\varepsilon(\theta)-\varepsilon_{\rm app}.
 \label{eq:analysis-network-errors}
\end{equation}
Let $M_T=\sum_{n,s}G_{n,s}\tau_{n,s}(A_{n,s}+B_{n,s})$ weight the coefficient errors.
The factor differences contribute $\mathcal R_T=\sum_{n,s}G_{n,s}(\tau_{n,s}R_{F,n,s}+R_{P,n,s})$, using the stage quantities in Eq. \eqref{eq:analysis-stage-perturbation}.

\begin{theorem}[Fully discrete stability and convergence]
\label{thm:psnsg-propagation}
Under the stated stability assumptions, the two PS-NDG trajectories satisfy
\begin{equation}
 \max_{n\leq N}\|U_h^n-V_h^n\|_D\leq e^{CT}\|U_h^0-V_h^0\|_D .
 \label{eq:analysis-stability}
\end{equation}
Under the additional approximation and consistency assumptions, let $e_0=\|U_h^0-Z_h^0\|_D$ and $\Delta t_{\max}=\max_n\Delta t_n$.
The error satisfies
\begin{equation}
 \max_{n\leq N}\|U(t_n)-U_h^n\|_D
 \leq C_T[e_0+h^q+\Delta t_{\max}^{\,r}
        +M_T(\varepsilon_{\rm app}+\varepsilon_{\rm fit})+\mathcal R_T].
 \label{eq:psnsg-convergence}
\end{equation}
The constants $C$ and $C_T$ are independent of the mesh and time partition when the stated stability, projection, and consistency bounds are uniform.
The method converges if $e_0+M_T(\varepsilon_{\rm app}+\varepsilon_{\rm fit})+\mathcal R_T$ tends to zero as $h,\Delta t_{\max}\to0$.
If this sum is $O(h^q+\Delta t_{\max}^{\,r})$, PS-NDG retains the order of the comparison scheme.
\end{theorem}

\begin{proof}[Proof sketch]
Successive application of Eq. \eqref{eq:analysis-complete-substep} over the common substep partition gives the factor $e^{C\Delta t_n}$, and iteration gives Eq. \eqref{eq:analysis-stability}.
Set $e_n=\|U_h^n-Z_h^n\|_D$.
Adding and subtracting $\Phi_n(Z_h^n)$ and $\Psi_n(Z_h^n)$ in the error at $t_{n+1}$ gives
\begin{equation*}
 e_{n+1}\leq e^{C\Delta t_n}e_n+C_0\Delta t_n(h^q+\Delta t_n^r)
              +\|\Phi_n(Z_h^n)-\Psi_n(Z_h^n)\|_D .
\end{equation*}
Appendix \ref{app:psnsg-propagation} uses Eq. \eqref{eq:analysis-stage-perturbation} to bound the last term one stage at a time.
Propagating the stage differences and summing gives $M_T(\varepsilon_{\rm app}+\varepsilon_{\rm fit})+\mathcal R_T$.
Iteration and the projection estimate yield Eq. \eqref{eq:psnsg-convergence}.
\end{proof}

\section{Numerical experiments}
\label{sec:experiments}
\label{page:experiments-start}

This section uses compressible Euler benchmarks to assess PS-NDG's spatial convergence, accuracy, conservation, and admissibility. Paired comparisons and ablations examine the learned corrections; further experiments test time extrapolation, transfer to new meshes and flows, and computational cost.

\subsection{Numerical setup and error measures}
\label{sec:configuration}
The numerical tests solve the compressible Euler equations \eqref{eq:conservation-law} with $\gamma=1.4$.
To assess the effect of the learned corrections, we compare PS-NDG with a matched Runge-Kutta discontinuous Galerkin method (RKDG).
Both methods share the same polynomial space, mesh, initial projection, baseline flux, time integrator, time steps, and positivity limiter.
Problem-dependent time steps are chosen conservatively for stable time integration of both schemes in the reported tests.
The weighted essentially nonoscillatory scheme WENO-Z and the oscillation-eliminating discontinuous Galerkin method (OEDG) are included to compare accuracy with established shock-capturing and oscillation-control schemes \cite{borges2008,oedg}.
OEDG is also used in the computational cost comparison.
The accuracy comparisons with existing learning-based methods use the model-constrained discontinuous Galerkin network (DGNet) and the Fourier neural operator (FNO) \cite{dgnet,fno}.
The discretizations of the comparison methods are listed in Table \ref{tab:b-discretization}.

The one-dimensional $P^2$ models for Sod and Lax are trained separately.
Each base and residual face network has 49 inputs and 4 outputs, and the cell damping network has 24 inputs and 2 outputs.
For the two-dimensional $P^1$, $P^2$, and $P^3$ models, each face network has 25, 49, and 81 inputs, respectively, and 4 outputs.
The corresponding cell networks have 12, 24, and 40 inputs and 1, 2, and 3 outputs, respectively.
The face and cell networks have two hidden layers of width 64 and 32, respectively, with hyperbolic tangent activation.

All calculations use double precision.
For results obtained from repeated training, we report the mean and sample standard deviation of the errors over three independent runs with different random seeds.
Deterministic methods use one trajectory.
For a conserved component at the evaluation time, let $q_h$ and $q_{\rm ref}$ denote the numerical approximation and reference solution, respectively.
The absolute $L^1$ and $L^2$ errors and the relative $L^2$ error are
\begin{equation}
 \varepsilon_r(q)=\|q_h-q_{\rm ref}\|_{L^r(\Omega)},\quad r=1,2,
 \qquad\mathcal E_2(q)=\frac{\varepsilon_2(q)}{\|q_{\rm ref}\|_{L^2(\Omega)}}.
 \label{eq:absolute-error-definition}
\end{equation}
Relative $L^2$ errors are reported as percentages.
The relative error reduction is $(1-\varepsilon_{\rm PS}/\varepsilon_{\rm base})\times100\%$, with both errors measured using the same metric and reference.
The conserved variables used for error evaluation are $(\rho,\rho u,E)$ in one dimension and $(\rho,\rho u,\rho v,E)$ in two dimensions.
Velocity and pressure profiles are used to examine wave structures and local extrema.

\subsection{Periodic entropy wave}
\label{sec:entropy}

We consider the periodic entropy-wave problem on $\Omega=(0,1)^2$ with the initial data
\begin{equation*}
 (\rho,u,v,p)(x,y,0)=\bigl(1+0.1\sin[2\pi(x+y)],\,0.5,\,0.25,\,1\bigr),
\end{equation*}
and periodic boundary conditions
\begin{equation*}
 \boldsymbol U(0,y,t)=\boldsymbol U(1,y,t),\qquad
 \boldsymbol U(x,0,t)=\boldsymbol U(x,1,t).
\end{equation*}
The exact density is
\begin{equation*}
 \rho(x,y,t)=1+0.1\sin[2\pi(x+y-0.75t)],
\end{equation*}
while the velocity and pressure retain their initial values.

\begin{figure}[!htbp]
\centering
\begin{subfigure}[t]{.49\linewidth}
\centering
\includegraphics[width=\linewidth]{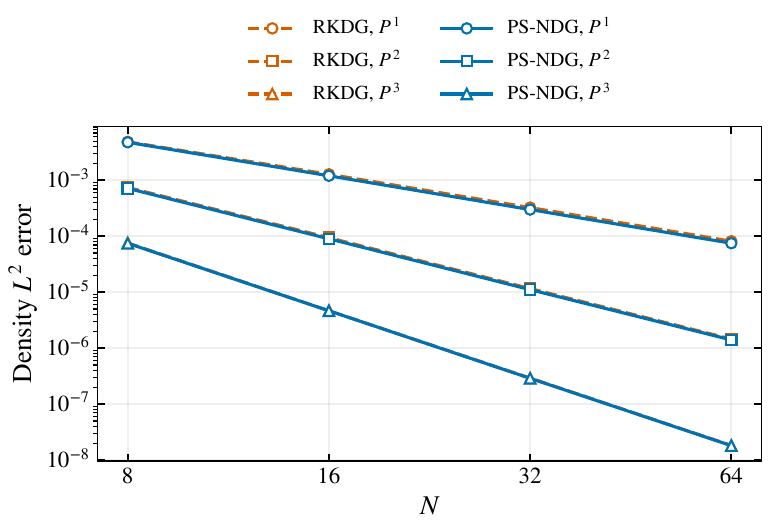}
\caption{Density $L^2$ errors}
\label{fig:entropy:a}
\end{subfigure}%
\hfill
\begin{subfigure}[t]{.49\linewidth}
\centering
\includegraphics[width=\linewidth]{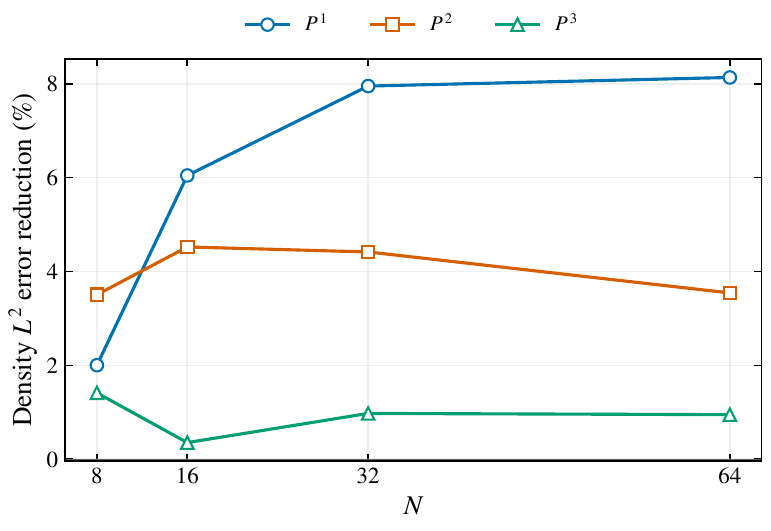}
\caption{Relative error reductions}
\label{fig:entropy:b}
\end{subfigure}%
\caption{Density $L^2$ errors and relative reductions with respect to matched RKDG.
The periodic entropy wave with $P^1$, $P^2$, and $P^3$ approximations.}
\label{fig:entropy}
\end{figure}

The $P^1$, $P^2$, and $P^3$ approximations are computed to $t=0.10$ on uniform $N\times N$ meshes, with $N=8,16,32,64$.
Both PS-NDG and RKDG use a common time step for all polynomial degrees on each mesh, with $\Delta t=O(\Delta x^2)$.
The networks for different polynomial degrees are trained separately on meshes with $N=16,24,32$, and their parameters are held fixed throughout the mesh refinement study.
This problem was examined during method development.
Figure \ref{fig:entropy} presents the density $L^2$ errors and their relative error reductions with respect to matched RKDG.
With the chosen time-step scaling, the density $L^2$ errors for the $P^1$, $P^2$, and $P^3$ converge at second, third, and fourth order, respectively, matching the expected spatial orders of the corresponding DG approximations.
PS-NDG gives lower density $L^2$ errors on all tested meshes, with relative reductions of $2.00\%$ to $8.13\%$, $3.51\%$ to $4.52\%$, and $0.36\%$ to $1.42\%$ for the three polynomial degrees, respectively.
The reductions are smaller for $P^3$, and its density $L^1$ error increases by $4.90\%$ at $N=32$ (Table \ref{tab:degree-accuracy}).

\label{sec:temporal}
On a $32\times32$ mesh, the $P^2$ numerical solution is advanced with fixed network parameters to $t=1.60$, beyond the training and validation end times of $0.40$ and $0.45$, respectively.
At this time, the ratio of the numerical to the exact amplitude of the principal Fourier mode of the density field is $0.999996$.

\FloatBarrier
\subsection{One-dimensional Riemann problems}
\label{sec:one}

We consider the Sod and Lax Riemann problems on $\Omega=(0,1)$.
Let $\boldsymbol W=(\rho,u,p)^{\mathsf T}$ be the primitive state vector, and let $\boldsymbol W_L$ and $\boldsymbol W_R$ denote the left and right initial states.
The initial data and prescribed exterior boundary states are
\begin{equation*}
 \boldsymbol W(x,0)=\begin{cases}\boldsymbol W_L,&x<0.5,\\\boldsymbol W_R,&x\geq0.5,\end{cases}
 \qquad
 \boldsymbol W_{\mathrm{ext}}(0,t)=\boldsymbol W_L,\qquad
 \boldsymbol W_{\mathrm{ext}}(1,t)=\boldsymbol W_R.
\end{equation*}
The initial states for the two problems are given by
\begin{equation*}
 \begin{aligned}
  \mathrm{Sod}:\quad &\boldsymbol W_L=(1,0,1)^{\mathsf T}, &\boldsymbol W_R=(0.125,0,0.1)^{\mathsf T},\\
  \mathrm{Lax}:\quad &\boldsymbol W_L=(0.445,0.698,3.528)^{\mathsf T}, &\boldsymbol W_R=(0.5,0,0.571)^{\mathsf T}.
 \end{aligned}
\end{equation*}

PS-NDG, matched RKDG and OEDG use the same $P^2$ space, 128-cell mesh, SSPRK2 time integration and time step $\Delta t=10^{-4}$.
All methods are compared at 1152 scalar degrees of freedom, and errors over the computational domain are computed against the exact Riemann solutions using the numerical representation of each method.
The networks for the two problems are trained separately, and the specified initial data are excluded from training and validation-based model selection.
For Sod, the training and validation end times are $0.15$ and $0.20$, and numerical results are reported at $t=0.20$ and $0.26$.
For Lax, the corresponding end times are $0.10$ and $0.13$, with results reported at $t=0.13$ and $0.17$.
The later times lie beyond both training and validation, with the network parameters held fixed.

\begin{figure}[!htbp]
\centering
\begin{subfigure}[t]{.49\linewidth}
\vspace{0pt}
\centering
\includegraphics[width=\linewidth]{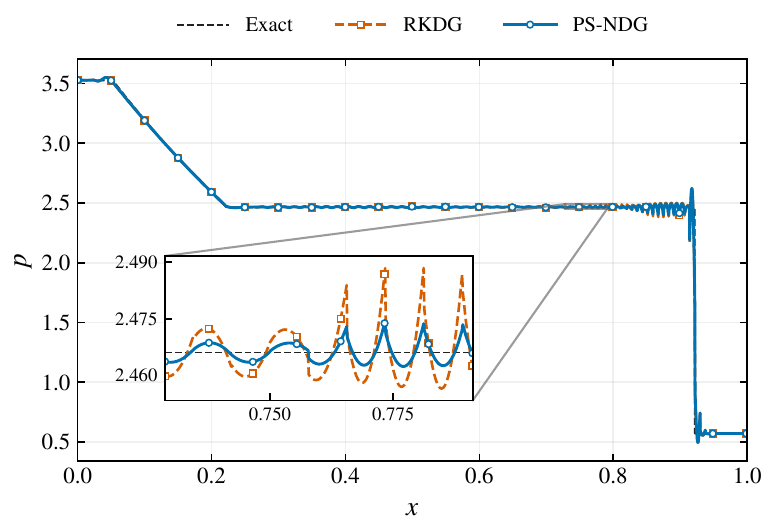}
\caption{Pressure profiles}
\label{fig:one-waves:a}
\end{subfigure}%
\hfill
\begin{subfigure}[t]{.49\linewidth}
\vspace{0pt}
\centering
\includegraphics[width=\linewidth]{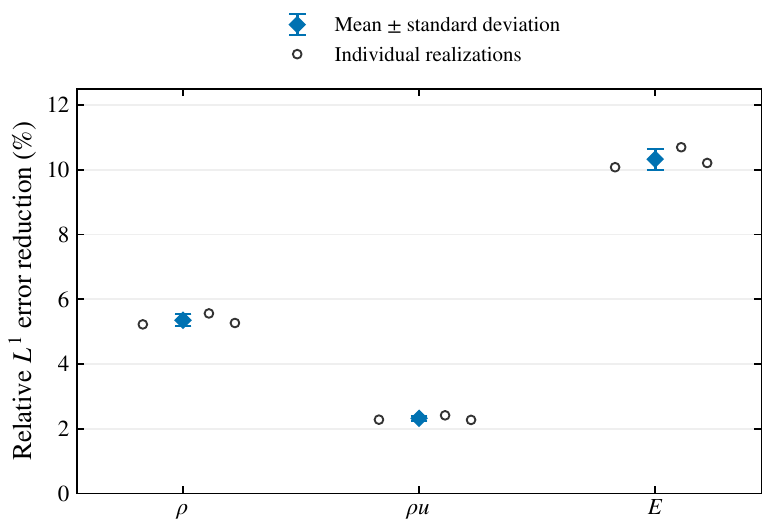}
\caption{Relative $L^1$ error reductions}
\label{fig:one-waves:b}
\end{subfigure}%
\caption{Pressure profiles and relative $L^1$ error reductions for the Lax problem at $t=0.17$.
Panel (a) shows one PS-NDG realization, and panel (b) summarizes three independent training runs.}
\label{fig:one-waves}
\end{figure}

The mean relative $L^2$ errors of PS-NDG are the smallest in all twelve comparisons in Table \ref{tab:one-standard}.
The reductions with respect to matched RKDG range from $0.25\%$ to $1.07\%$.
The corresponding reductions with respect to the two OEDG configurations range from $34.34\%$ to $45.15\%$.
For Lax at $t=0.17$, the $L^1$ errors in density, momentum, and energy decrease by $5.35\%$, $2.32\%$, and $10.33\%$, respectively, compared with $L^2$ error reductions of $0.51\%$, $0.36\%$, and $0.71\%$ (Figure \ref{fig:one-waves}(b)).
The pressure profiles in Figure \ref{fig:one-waves}(a) show smaller deviations from the exact pressure in the Lax star region.
Panel (b) gives the individual reductions with respect to matched RKDG, their means, and sample standard deviations.
Near the contact discontinuity, where the exact pressure is continuous, the root-mean-square (RMS) pressure error at $t=0.17$ decreases from $6.73\times10^{-3}$ for RKDG to a mean of $2.47\times10^{-3}$ for PS-NDG, a reduction of $63.3\%$.
The density error near the contact and the pressure errors near the rarefaction wave and the right-moving shock change less (Table \ref{tab:one-diagnostics}(\subref{tab:one-local-rms})).
For Sod at $t=0.20$, PS-NDG reduces the density RMS error near the right-moving shock by $2.38\%$.
Among the sampled times and spatial locations, the maximum observed density undershoot relative to the exact minimum decreases from $49.91\%$ for RKDG to $46.11\%$ over the three PS-NDG realizations, both at $t=0.155$.
The maximum observed pressure undershoot is approximately $89.77\%$ for both schemes at $t=0.105$ (Table \ref{tab:one-diagnostics}(\subref{tab:sod-extrema})).
The limiter enforces density and pressure admissibility at prescribed points without imposing the extrema of the exact solution as bounds.

\begin{table}[!htbp]
\centering
\caption{Relative $L^2$ errors (\%) in the conserved variables for the Sod and Lax problems.}
\label{tab:one-standard}
\begin{subtable}{\linewidth}
\centering
\caption{Sod problem}
\label{tab:one-standard-sod}
\footnotesize
\renewcommand{\arraystretch}{1.10}
\setlength{\tabcolsep}{1.8pt}
\resizebox{\linewidth}{!}{%
\begin{tabular*}{\dimexpr\linewidth+70pt\relax}{@{\extracolsep{\fill}}lrrr@{\hspace{5pt}}rrr@{}}
\toprule
 & \multicolumn{3}{c}{$t=0.20$} & \multicolumn{3}{c}{$t=0.26$} \\
\cmidrule(lr){2-4}\cmidrule(lr){5-7}
Method & $\rho$ & $\rho u$ & $E$ & $\rho$ & $\rho u$ & $E$ \\
\midrule
RKDG & $0.9479$ & $2.6850$ & $0.7886$ & $0.9507$ & $2.4437$ & $0.8661$ \\
WENO-Z & $0.9911$ & $3.1205$ & $0.9952$ & $1.0185$ & $2.6851$ & $0.9849$ \\
OEDG-H & $1.5457$ & $4.3756$ & $1.4218$ & $1.5584$ & $3.7067$ & $1.3526$ \\
OEDG-R & $1.5540$ & $4.3818$ & $1.4238$ & $1.5649$ & $3.7099$ & $1.3538$ \\
RKDG$^{*}$ & $2.2151$ & $6.2476$ & $2.0240$ & $2.2723$ & $5.5042$ & $2.0478$ \\
DGNet & \mbox{$2.180\mathord{\pm}0.053$} & \mbox{$6.29\mathord{\pm}0.29$} & \mbox{$2.10\mathord{\pm}0.15$} & \mbox{$2.262\mathord{\pm}0.076$} & \mbox{$5.66\mathord{\pm}0.35$} & \mbox{$2.20\mathord{\pm}0.21$} \\
FNO & \mbox{$25\mathord{\pm}12$} & \mbox{$30.6\mathord{\pm}7.1$} & \mbox{$22.4\mathord{\pm}8.4$} & \mbox{$33\mathord{\pm}13$} & \mbox{$43\mathord{\pm}16$} & \mbox{$28\mathord{\pm}10$} \\
PS-NDG & \mbox{$\mathbf{0.93774}\mathord{\pm}0.00014$} & \mbox{$\mathbf{2.67840}\mathord{\pm}0.00019$} & \mbox{$\mathbf{0.786514}\mathord{\pm}0.000025$} & \mbox{$\mathbf{0.94582}\mathord{\pm}0.00011$} & \mbox{$\mathbf{2.43384}\mathord{\pm}0.00018$} & \mbox{$\mathbf{0.862771}\mathord{\pm}0.000085$} \\
\bottomrule
\end{tabular*}}
\end{subtable}
\par\medskip
\begin{subtable}{\linewidth}
\centering
\caption{Lax problem}
\label{tab:one-standard-lax}
\footnotesize
\renewcommand{\arraystretch}{1.10}
\setlength{\tabcolsep}{1.8pt}
\resizebox{\linewidth}{!}{%
\begin{tabular*}{\dimexpr\linewidth+70pt\relax}{@{\extracolsep{\fill}}lrrr@{\hspace{5pt}}rrr@{}}
\toprule
 & \multicolumn{3}{c}{$t=0.13$} & \multicolumn{3}{c}{$t=0.17$} \\
\cmidrule(lr){2-4}\cmidrule(lr){5-7}
Method & $\rho$ & $\rho u$ & $E$ & $\rho$ & $\rho u$ & $E$ \\
\midrule
RKDG & $5.7672$ & $7.3120$ & $1.8575$ & $5.3096$ & $6.3151$ & $1.6428$ \\
WENO-Z & $6.3566$ & $8.4684$ & $2.2916$ & $6.1231$ & $7.5469$ & $2.2478$ \\
OEDG-H & $9.8822$ & $12.3221$ & $2.8038$ & $9.6314$ & $11.2841$ & $2.9507$ \\
OEDG-R & $9.7805$ & $12.2206$ & $2.8070$ & $9.5802$ & $11.2401$ & $2.9520$ \\
RKDG$^{*}$ & $12.4332$ & $16.0187$ & $3.9788$ & $12.1077$ & $14.4099$ & $3.9089$ \\
DGNet & \mbox{$15.26\mathord{\pm}0.82$} & \mbox{$21.3\mathord{\pm}1.6$} & \mbox{$6.33\mathord{\pm}0.65$} & \mbox{$15.7\mathord{\pm}1.0$} & \mbox{$20.7\mathord{\pm}1.8$} & \mbox{$7.03\mathord{\pm}0.84$} \\
FNO & \mbox{$27.9\mathord{\pm}2.1$} & \mbox{$36.6\mathord{\pm}4.3$} & \mbox{$14.8\mathord{\pm}4.2$} & \mbox{$47.8\mathord{\pm}7.4$} & \mbox{$60\mathord{\pm}13$} & \mbox{$44.3\mathord{\pm}3.2$} \\
PS-NDG & \mbox{$\mathbf{5.7258}\mathord{\pm}0.0016$} & \mbox{$\mathbf{7.2835}\mathord{\pm}0.0012$} & \mbox{$\mathbf{1.84064}\mathord{\pm}0.00050$} & \mbox{$\mathbf{5.2827}\mathord{\pm}0.0012$} & \mbox{$\mathbf{6.29229}\mathord{\pm}0.00097$} & \mbox{$\mathbf{1.63104}\mathord{\pm}0.00035$} \\
\bottomrule
\end{tabular*}}
\end{subtable}
\par\smallskip\begin{minipage}{\linewidth}\footnotesize\itshape\raggedright $^{*}$ denotes RKDG with $P^1$ polynomials; unmarked RKDG uses $P^2$. OEDG-H/R uses HLLC/Rusanov.\end{minipage}
\end{table}

\FloatBarrier
\subsection{Two-dimensional Euler problems}
\label{sec:interactions}

For the perturbed-shock reflection and two-dimensional Riemann problems, PS-NDG and matched RKDG use $P^2$ approximations on uniform $32\times32$ Cartesian meshes with $\Delta t=0.005/11$.
For the full-domain error comparisons, the finite-volume reference solutions on $512\times512$ cells are projected into the corresponding polynomial spaces.

\paragraph{Reflection of a perturbed shock.}
\label{sec:reflection}
We consider a sinusoidally perturbed Mach-2 shock propagating toward a reflecting wall on $\Omega=(0,1)^2$.
Let $\boldsymbol W=(\rho,u,v,p)^{\mathsf T}$ be the primitive state vector.
The initial data are
\begin{equation}
 \boldsymbol W(x,y,0)=\begin{cases}
 \boldsymbol W_L,&x<x_s(y),\\
 \boldsymbol W_R,&x\geq x_s(y),
 \end{cases}
 \label{eq:reflection-ic-2d}
\end{equation}
where
\begin{equation*}
 x_s(y)=a+b\sin(2\pi y),\qquad (a,b)=(0.50,0.025).
\end{equation*}
The left and right states are determined from the Rankine-Hugoniot conditions for a planar Mach-2 shock:
\begin{equation*}
 \boldsymbol W_L=(0.8,1.350154,0,1.125)^{\mathsf T},\qquad
 \boldsymbol W_R=(0.3,0,0,0.25)^{\mathsf T}.
\end{equation*}
The left boundary has a prescribed inflow state, the transverse direction is periodic, and the right boundary is a slip wall:
\begin{equation*}
 \begin{aligned}
 \boldsymbol W_{\rm ext}(0,y,t)&=\boldsymbol W_L,\\
 \boldsymbol W(x,0,t)&=\boldsymbol W(x,1,t),\\
 \boldsymbol W_{\rm ext}(1,y,t)&=\operatorname{diag}(1,-1,1,1)\boldsymbol W_h(1^-,y,t).
 \end{aligned}
\end{equation*}
The learned flux correction is set to zero at the physical boundaries $x=0$ and $x=1$.
This configuration is used for validation, and numerical results are reported at $t=0.38$ under common Bernstein limiting.
Compared with matched RKDG, PS-NDG reduces the mean $L^2$ errors in density, $x$-momentum, $y$-momentum, and total energy by $5.07\%$, $4.22\%$, $4.96\%$, and $2.17\%$, respectively (Table \ref{tab:two-dim-main}(a)).

The maximum residual of the global conservation balance, including the physical boundary fluxes, is $2.132\times10^{-14}$.
All 5016 recorded accepted stages of the three independently trained PS-NDG models have admissible Bernstein control states, in accordance with Proposition \ref{thm:psndg-structure}.
The maximum observed excess over the interface entropy bound in Eq. \eqref{eq:method-entropy} is $2.220\times10^{-16}$.
For the fixed PS-NDG model used in the wall-flux audit, the mass and energy fluxes through the slip wall are at roundoff level (Table \ref{tab:b-structural-diagnostics}).

\paragraph{Two-dimensional Riemann problem.}
\label{sec:riemann2d}
We consider Configuration 3 of the two-dimensional Riemann problems studied by Kurganov and Tadmor \cite{KurganovTadmor2002}.
The computational domain is $\Omega=(0,1)^2$, with initial data
\begin{equation*}
 \boldsymbol W(x,y,0)=\begin{cases}
 (0.5323,1.206,0,0.3)^{\mathsf T},&x<0.5,\ y\geq0.5,\\
 (1.5,0,0,1.5)^{\mathsf T},&x\geq0.5,\ y\geq0.5,\\
 (0.138,1.206,1.206,0.029)^{\mathsf T},&x<0.5,\ y<0.5,\\
 (0.5323,0,1.206,0.3)^{\mathsf T},&x\geq0.5,\ y<0.5.
 \end{cases}
\end{equation*}
Transmissive boundary conditions are imposed on all four sides:
\begin{equation*}
 \boldsymbol W_{\rm ext}=\boldsymbol W_h^{\rm int}\qquad\text{on }\partial\Omega.
\end{equation*}
The numerical solution is advanced to $t=0.30$ with fixed network parameters obtained from training on the shock-reflection problems.
This configuration was examined during method development.
Table \ref{tab:two-dim-main}(b) reports the $L^2$ errors in the conserved variables under sampled limiting.
PS-NDG reduces the density error from $4.508\times10^{-2}$ for matched RKDG to $3.844\times10^{-2}$, corresponding to a reduction of approximately $14.7\%$.
The errors in both momentum components and total energy also decrease.
Compared with RKDG under common Bernstein limiting, the mean density error over three independent training runs decreases by $6.12\%$, while the mean total energy error increases by $0.35\%$ (Table \ref{tab:b-limiting-errors}(\subref{tab:three-seed-errors})).

\begin{table}[!htbp]
\centering
\caption{Absolute $L^2$ errors in the conserved variables for the perturbed-shock reflection and two-dimensional Riemann problems.
Panel (a) reports means and sample standard deviations from three independent PS-NDG training runs, while panel (b) reports individual-model results.}
\label{tab:two-dim-main}
\small
\renewcommand{\arraystretch}{1.10}
\setlength{\tabcolsep}{4pt}
\begin{subtable}{\linewidth}
\centering
\caption{Perturbed shock reflection (common Bernstein limiting)}
\label{tab:two-dim-reflection}
\begin{tabular*}{.82\linewidth}{@{\extracolsep{\fill}}lrr@{}}
\toprule
Variable & RKDG & PS-NDG \\
\midrule
$\rho$ & $3.368827\times10^{-2}$ & \mbox{$3.197918\times10^{-2}\,\mathord{\pm}\,2.6\times10^{-4}$} \\
$\rho u$ & $3.203574\times10^{-2}$ & \mbox{$3.068348\times10^{-2}\,\mathord{\pm}\,1.5\times10^{-5}$} \\
$\rho v$ & $9.738167\times10^{-3}$ & \mbox{$9.255292\times10^{-3}\,\mathord{\pm}\,4.6\times10^{-5}$} \\
$E$ & $1.658170\times10^{-1}$ & \mbox{$1.622189\times10^{-1}\,\mathord{\pm}\,6.1\times10^{-5}$} \\
\bottomrule
\end{tabular*}
\end{subtable}
\par\medskip
\begin{subtable}{\linewidth}
\centering
\caption{Two-dimensional Riemann problem (sampled limiting)}
\label{tab:two-dim-riemann}
\begin{tabular*}{\textwidth}{@{\extracolsep{\fill}}lrrrr@{}}
\toprule
Method & $\rho$ & $\rho u$ & $\rho v$ & $E$ \\
\midrule
RKDG & $4.508\times10^{-2}$ & $3.897\times10^{-2}$ & $3.897\times10^{-2}$ & $9.319\times10^{-2}$ \\
OEDG (HLLC) & $7.208\times10^{-2}$ & $6.776\times10^{-2}$ & $6.776\times10^{-2}$ & $1.818\times10^{-1}$ \\
OEDG (Rusanov) & $7.606\times10^{-2}$ & $6.901\times10^{-2}$ & $6.901\times10^{-2}$ & $1.956\times10^{-1}$ \\
RKDG$^{*}$ & $1.541\times10^{-1}$ & $1.506\times10^{-1}$ & $1.506\times10^{-1}$ & $4.245\times10^{-1}$ \\
DGNet & $1.439\times10^{-1}$ & $1.550\times10^{-1}$ & $1.549\times10^{-1}$ & $4.140\times10^{-1}$ \\
FNO & $5.823\times10^{-1}$ & $8.776\times10^{-1}$ & $3.107\times10^{-1}$ & $2.164\times10^{0}$ \\
PS-NDG & $\boldsymbol{3.844\times10^{-2}}$ & $\boldsymbol{3.806\times10^{-2}}$ & $\boldsymbol{3.806\times10^{-2}}$ & $\boldsymbol{8.763\times10^{-2}}$ \\
\bottomrule
\end{tabular*}
\end{subtable}
\par\smallskip\begin{minipage}{\linewidth}\footnotesize\itshape\raggedright $^{*}$ denotes RKDG with $P^1$ polynomials; unmarked RKDG uses $P^2$ polynomials.\end{minipage}
\end{table}

\begin{figure}[!htbp]
\centering
\resizebox{\linewidth}{!}{%
  \raisebox{-\height}{\includegraphics[trim=0bp 0bp 297.07bp 63.50bp,clip]{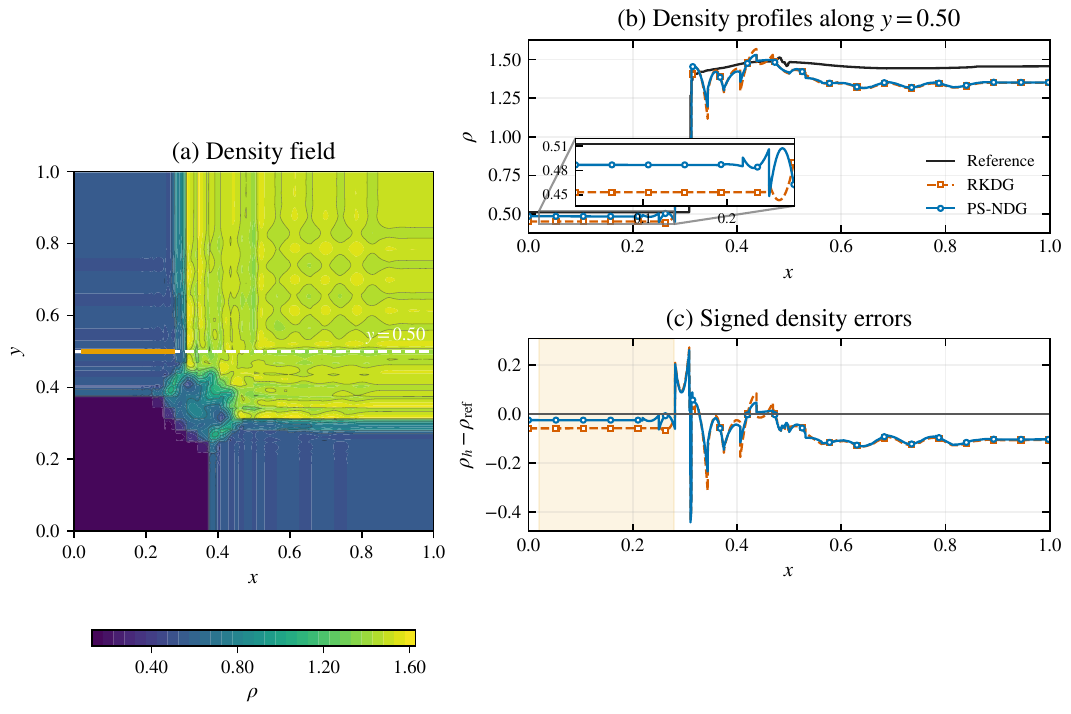}}%
  \raisebox{-\height}{\includegraphics[trim=216.76952bp 60bp 0bp 0bp,clip]{./figures/results/riemann3_field_section_errors.pdf}}%
}
\caption{Density field, profiles, and signed errors for the two-dimensional Riemann problem at $t=0.30$.
The profiles and errors are evaluated along $y=0.50$.}
\label{fig:local-resolution}
\end{figure}

Figure \ref{fig:local-resolution} presents a single PS-NDG density field and compares profiles and signed errors under common Bernstein limiting.
The signed errors $\rho_h-\rho_{\rm ref}$ use 4096 common points along $y=0.50$ against the raw FV512 reference, with arithmetic averaging of both transverse traces.
Relative to matched RKDG, the PS-NDG solution shown in Figure \ref{fig:local-resolution} has density RMS error reductions of $8.00\%$ along the entire cross-section and $56.46\%$ over $0.02\leq x\leq0.28$.
The density profiles and signed errors show reduced density underestimation in this low-density region.

\begin{figure}[!htbp]
\centering
\includegraphics[width=\linewidth]{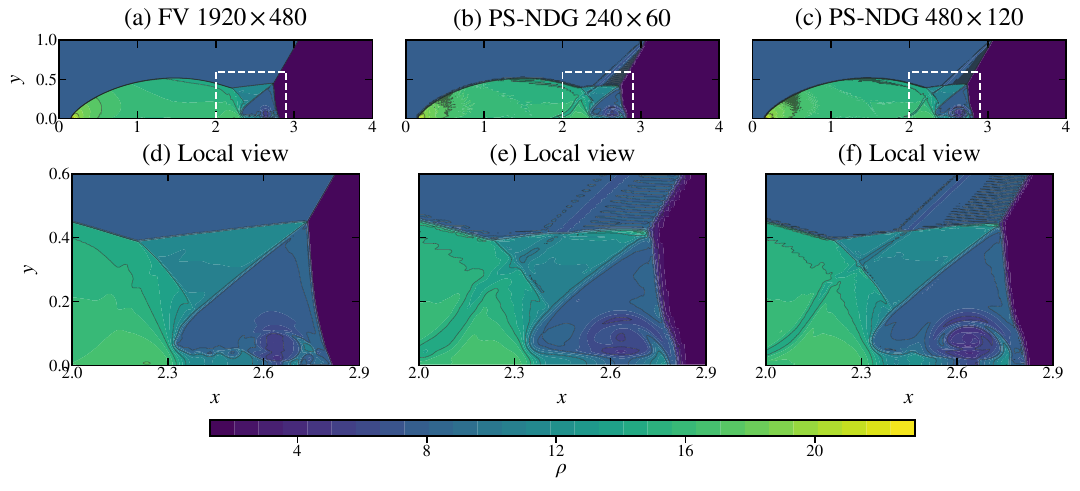}
\caption{Density contours for the double Mach reflection problem at $t=0.20$.
The rows show the full domain and enlarged views of $[2,2.9]\times[0,0.6]$, respectively.}
\label{fig:dmr-fields}
\end{figure}

\FloatBarrier
\paragraph{Double Mach reflection.}
\label{sec:double-mach}
We consider the Mach-10 double Mach reflection problem introduced by Woodward and Colella \cite{woodward1984} on $\Omega=(0,4)\times(0,1)$.
The incident shock initially makes an angle of $60^\circ$ with the $x$-axis and intersects the lower boundary at $x=1/6$.
The initial data are
\begin{equation*}
 \begin{gathered}
 \boldsymbol W(x,y,0)=\begin{cases}
 \boldsymbol W_L,&x<1/6+y/\sqrt3,\\
 \boldsymbol W_R,&x\geq1/6+y/\sqrt3,
 \end{cases}\\
 \boldsymbol W_L=(8,8.25\sqrt3/2,-4.125,116.5)^{\mathsf T},\qquad
 \boldsymbol W_R=(1.4,0,0,1)^{\mathsf T}.
 \end{gathered}
\end{equation*}
The post-shock state is prescribed at the left boundary, and a transmissive condition is imposed at the right boundary.
Let $x_s(t)=1/6+(1+20t)/\sqrt3$ denote the $x$-coordinate of the intersection of the incident shock with the upper boundary.
The exterior states at the lower and upper boundaries are
\begin{equation*}
 \begin{aligned}
 \boldsymbol W_{\rm ext}(x,0,t)&=\begin{cases}
 \boldsymbol W_L,&x<1/6,\\
 \operatorname{diag}(1,1,-1,1)\boldsymbol W_h(x,0^+,t),&x\geq1/6,
 \end{cases}\\[1pt]
 \boldsymbol W_{\rm ext}(x,1,t)&=\begin{cases}
 \boldsymbol W_L,&x<x_s(t),\\
 \boldsymbol W_R,&x\geq x_s(t).
 \end{cases}
 \end{aligned}
\end{equation*}
The upper-boundary states are evaluated at the Runge-Kutta stage times.
The network parameters obtained from training on the shock-reflection problems are held fixed on both $240\times60$ and $480\times120$ uniform Cartesian meshes.
Both calculations use $P^2$ approximations and Bernstein limiting, with a final time of $t=0.20$.
The nominal time step is $\Delta t=0.35/(200N)$, where $N$ is the number of cells in the $y$-direction.
Figure \ref{fig:dmr-fields} shows that PS-NDG captures the main reflected shocks, Mach stems, slip lines, and near-wall jet, with finer structures on the refined mesh.
The $1920\times480$ finite-volume reference and both PS-NDG solutions use 30 common density contour levels over $[1.3,23.1]$.
Local shock oscillations and differences in jet roll-up may reflect finite-grid dispersion and dissipation not fully compensated by the corrections learned from weaker shocks.
The full-domain relative $L^2$ errors for the conservative cell means $(\rho,\rho u,\rho v,E)$ against the block-averaged reference are $(3.43,4.64,7.24,4.44)\%$ and $(2.72,4.27,5.68,4.07)\%$ on the coarse and fine meshes, respectively (Table \ref{tab:dmr-errors}).
Local error reductions are limited and reference-sensitive (Appendix \ref{app:dmr-local-details}).

\FloatBarrier
\subsection{Effects of the learned corrections}
\label{sec:mechanism}
Flux correction and modal damping are examined for the two-dimensional Riemann problem on a $32\times32$ mesh at $t=0.30$ under common Bernstein limiting.
The two corrections are examined separately by disabling one correction at a time while keeping the network parameters fixed.
The coupled corrections reduce the density $L^2$ error by $6.77\%$ relative to matched RKDG, and by $1.79\%$ and $5.25\%$ relative to flux correction alone and modal damping alone, respectively (Table \ref{tab:ablations}).
The errors in both momentum components are also lower than those obtained with either correction alone, while the total energy error is $0.98\%$ higher than that obtained with modal damping alone.

\begin{table}[!htbp]
\centering
\caption{Effects of flux correction and modal damping on absolute $L^2$ errors.
The two-dimensional Riemann problem.}
\label{tab:ablations}
\small
\renewcommand{\arraystretch}{1.0}
\setlength{\tabcolsep}{4pt}
\begin{tabular*}{.90\linewidth}{@{\extracolsep{\fill}}lrrrr@{}}
\toprule
Configuration & $\rho$ & $\rho u$ & $\rho v$ & $E$ \\
\midrule
RKDG & $6.711\times10^{-2}$ & $4.891\times10^{-2}$ & $4.891\times10^{-2}$ & $1.472\times10^{-1}$ \\
Flux only & $6.371\times10^{-2}$ & $4.824\times10^{-2}$ & $4.824\times10^{-2}$ & $1.487\times10^{-1}$ \\
Damping only & $6.603\times10^{-2}$ & $4.821\times10^{-2}$ & $4.821\times10^{-2}$ & $\boldsymbol{1.465\times10^{-1}}$ \\
Coupled & $\boldsymbol{6.256\times10^{-2}}$ & $\boldsymbol{4.763\times10^{-2}}$ & $\boldsymbol{4.763\times10^{-2}}$ & $1.479\times10^{-1}$ \\
\bottomrule
\end{tabular*}
\end{table}

Two separately trained face-network configurations use reconstructed DG traces, with one additionally using the nonconstant modal coefficients.
With the same modal damper, flux acceptance procedure, and limiter, explicit modal inputs reduce the total energy error by $0.29\%$ to $0.34\%$ and increase the density and momentum errors by $1.24\%$ to $1.35\%$ and $0.31\%$ to $0.41\%$, respectively, across the two reference resolutions (Table \ref{tab:b-face-inputs}(\subref{tab:face-input-ablation})).

\begin{figure}[H]
\centering
\includegraphics[width=.73\linewidth]{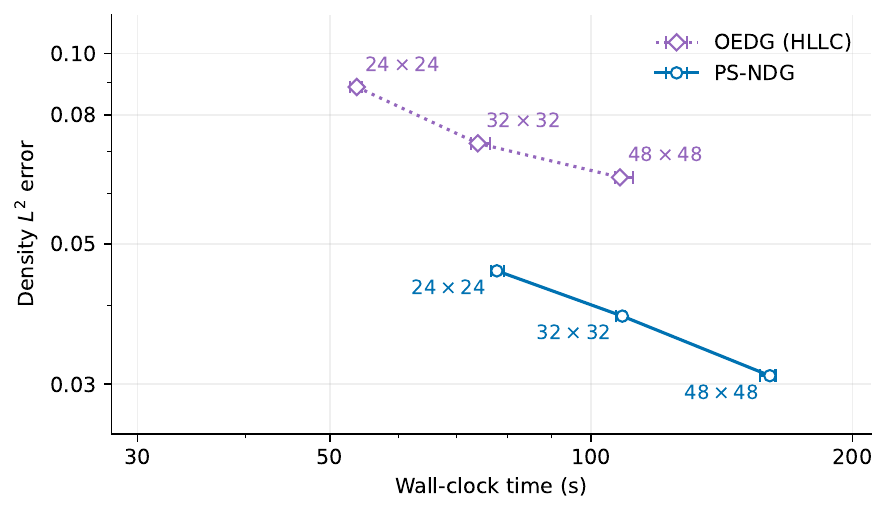}
\caption{Density $L^2$ errors versus wall-clock integration time.
The two-dimensional Riemann problem at $t=0.30$.}
\label{fig:accuracy-runtime}
\end{figure}

\label{sec:cost}
Figure \ref{fig:accuracy-runtime} compares the density $L^2$ errors and wall-clock times for the two-dimensional Riemann problem.
At comparable computational cost, PS-NDG on a $32\times32$ mesh ($108.58$ s) gives a $39.65\%$ lower density error than OEDG (HLLC) on a $48\times48$ mesh ($107.91$ s).
The timing protocol and complete measurements are given in Appendix \ref{app:configuration} and Table \ref{tab:runtime-measurements}, respectively.

\FloatBarrier
\label{page:experiments-end}

\section{Conclusion}
\label{sec:conclusion}

This paper presents a physics-structured neural discontinuous Galerkin method for high-order approximation of the compressible Euler equations.
Signed characteristic-wise flux corrections and modal damping with nonnegative, degree-dependent rates jointly regulate intercell transport and the evolution of the cellwise polynomial, while retaining the DG volume term evaluated with the physical flux and the conservative assembly of numerical fluxes.
The normalized training objective combines cell-average and full-polynomial errors.
Together with progressive training along the numerical trajectories and residual flux correction, it provides a learning method consistent with the DG polynomial representation and fully discrete evolution.

The mathematical analysis establishes discrete conservation, modal dissipativity of the damping operator, physical admissibility of accepted stage states, and a bound on the interface entropy residual.
Stage perturbation estimates account for errors in the learned coefficients and variations in flux acceptance and polynomial limiting.
Under the stated discrete stability and consistency assumptions, the fully discrete error estimate characterizes the combined effects of discretization errors, errors in the learned coefficients, and perturbations due to numerical constraints.
It also provides sufficient conditions for retaining the convergence order of the comparison scheme.

Under the chosen time-step scaling, the density $L^2$ errors exhibit the expected second-, third-, and fourth-order convergence for the $P^1$, $P^2$, and $P^3$ approximations, respectively.
For the Sod and Lax problems, the mean relative $L^2$ errors in all conserved components are lower than those of matched RKDG at both reported times for each problem.
In the two-dimensional Riemann problem, the coupled corrections reduce the density $L^2$ error by $6.77\%$ relative to matched RKDG, and the errors in both momentum components are lower than those obtained with either correction alone.
Additional comparisons support the use of the full-polynomial training objective and residual flux correction to improve density accuracy.
For perturbed shock reflection, the global conservation residual is at roundoff level, and all recorded Bernstein control states satisfy the prescribed admissibility conditions.

With the network parameters obtained from the perturbed shock reflection problem held fixed, PS-NDG solves the two-dimensional Riemann problem and the double Mach reflection problem.
For the latter, the numerical solutions on two meshes resolve the main reflected shocks and near-wall flow structures.
At comparable wall-clock integration times of approximately $108$ s, PS-NDG on a $32\times32$ mesh gives a $39.65\%$ lower density $L^2$ error than OEDG with HLLC flux on a $48\times48$ mesh for the two-dimensional Riemann problem.
These results demonstrate that the coupled learned corrections can improve numerical accuracy on a given mesh while preserving key discrete structures of the DG method.

Future work will explore joint parametrizations of characteristic flux correction and modal damping, including shared representations and corrections adapted to different mesh sizes and polynomial degrees, to improve componentwise accuracy and computational efficiency.
Further research will extend the proposed framework to unstructured meshes and three-dimensional systems of hyperbolic conservation laws, develop the associated structure-preserving discretizations and error analysis, and investigate applications to shock interactions in complex geometries and multiscale compressible flows.

\section*{Acknowledgments}

Jingrun Chen is partially supported by the NSFC Major Research Plan (Interpretable and General-purpose Next-generation Artificial Intelligence, No. 92370205), NSFC grant 12425113, the Basic Research Program of Jiangsu (No. BK20253039), Funding of National Key Laboratory of Computational Physics 6142A05240307, and the Key Laboratory of the Ministry of Education for Mathematical Foundations and Applications of Digital Technology, University of Science and Technology of China.
Keke Wu is supported by the NSFC of China (12601837).

\section*{Declaration}
The authors have no conflicts of interest to disclose.

\section*{Data availability}
The data and code that support the findings of this study are available from the corresponding author upon reasonable request.

\newpage
\appendix
\numberwithin{equation}{section}
\renewcommand{\theequation}{\Alph{section}\arabic{equation}}
\numberwithin{table}{section}
\section{Supplementary analysis}
\label{app:psnsg-proofs}

This appendix provides the proofs of the structural properties, stage approximation, and fully discrete error estimates.
We also examine the scaling of the learned flux correction, the non-expansiveness of explicit modal damping, and the sensitivity of squared-error reductions to reference solutions.

\subsection{Auxiliary results}
Throughout this appendix, we use the weighted inner product in Eq. \eqref{eq:psnsg-norm} and the modal masses defined in Section \ref{sec:prelim}.

\begin{lemma}[Non-expansiveness of polynomial scaling]
\label{lem:appendix-scaling}
Let $\vartheta_K\in[0,1]$ be fixed for each cell $K$.
For $V_h,W_h\in V_h^k$, the operator $\mathcal P_\vartheta$ preserves the cell averages and satisfies
\begin{equation*}
 \|\mathcal P_\vartheta V_h-\mathcal P_\vartheta W_h\|_D
 \leq\|V_h-W_h\|_D.
\end{equation*}
\end{lemma}
\begin{proof}
By definition, the constant mode is unchanged and the nonconstant modes are multiplied by $\vartheta_K$.
By modal orthogonality,
\begin{equation*}
 \|\mathcal P_\vartheta V_h\|_D^2
 =\frac{1}{|\Omega|}\sum_K|K|
 \left(|D^{-1}V_{K,0}|^2+
 \vartheta_K^2\sum_{\ell\geq1}\mu_\ell|D^{-1}V_{K,\ell}|^2\right)
 \leq\|V_h\|_D^2.
\end{equation*}
Since $\mathcal P_\vartheta$ is linear for fixed $\vartheta$, applying the inequality to $V_h-W_h$ gives the result.
\end{proof}

\begin{lemma}[DG lifting estimate]
\label{lem:appendix-lifting}
On shape-regular Cartesian meshes, the DG lifting operator acting on face quadrature data $z$ satisfies
\begin{equation}
 \|\mathcal B_hz\|_D^2
 \leq\frac{C_k^2}{|\Omega|}\sum_K h_K^{-1}
 \sum_{f\subset\partial K}|f|\sum_q\omega_{f,q}|D^{-1}z_{f,q}|^2,
 \label{eq:appendix-lifting-bound}
\end{equation}
where $h_K$ is the cell diameter and $C_k$ is independent of the cell sizes for fixed polynomial degree and reference quadrature.
\end{lemma}
\begin{proof}
By definition, the modal coefficients of $\mathcal B_hz$ are
\begin{equation}
 (\mathcal B_hz)_{K,\ell}
 =-\frac{1}{m_{K,\ell}}\sum_{f\subset\partial K}\sigma_{Kf}|f|
 \sum_q\omega_{f,q}z_{f,q}\phi_{K,\ell}(x_{f,q}).
 \label{eq:analysis-lifting}
\end{equation}
The Cauchy-Schwarz inequality gives
\begin{equation*}
 \begin{aligned}
 m_{K,\ell}|D^{-1}(\mathcal B_hz)_{K,\ell}|^2
 &\leq\frac{1}{m_{K,\ell}}
 \left(\sum_{f\subset\partial K}|f|\sum_q\omega_{f,q}|D^{-1}z_{f,q}|^2\right)\\
 &\quad\times\left(\sum_{f\subset\partial K}|f|\sum_q\omega_{f,q}|\phi_{K,\ell}(x_{f,q})|^2\right).
 \end{aligned}
\end{equation*}
The reference basis functions are uniformly bounded at the quadrature points.
The stated estimate follows from $m_{K,\ell}=|K|\mu_\ell$ and $|\partial K|/|K|\leq Ch_K^{-1}$ by summing over all modes and cells.
\end{proof}

Let $\Pi_h$ denote the componentwise $L^2$ projection on each cell and $h=\max_Kh_K$.
For $U|_K\in H^s(K)$, $1\leq s\leq k+1$, the local polynomial projection estimate holds for integer $s$ by Lemma 3.4 of \cite{DiPietroDroniou2017} with $p=2$ and $m=0$.
For noninteger $s$, interpolation of the adjacent integer-order bounds on a fixed reference cell, subtraction of a polynomial of degree at most $\lfloor s\rfloor$ using the fractional Poincar\'e inequality, and scaling to each shape-regular Cartesian cell give the corresponding fractional Sobolev seminorm bound.
Applying these estimates componentwise and summing over the cells gives
\begin{equation}
 \|U-\Pi_hU\|_D
 \leq C_Ph^s\left(\sum_K|D^{-1}U|_{H^s(K)}^2\right)^{1/2}.
 \label{eq:analysis-projection}
\end{equation}
As $D$ is a fixed positive diagonal matrix, projection orthogonality also holds in the weighted inner product:
\begin{equation}
 \|U-W_h\|_D^2
 =\|U-\Pi_hU\|_D^2+\|\Pi_hU-W_h\|_D^2,
 \qquad W_h\in V_h^k.
 \label{eq:appendix-projection-orthogonality}
\end{equation}

\subsection{Structural properties}
\label{app:psnsg-conservation}
\label{app:psnsg-flux}
\label{app:psnsg-positivity}

\begin{proof}[Proof of Proposition \ref{thm:psndg-structure}]
\emph{Conservation.}
Let $B_K^{(s)}=\sum_{f\subset\partial K}\sigma_{Kf}|f|\sum_q\omega_{f,q}\widehat{\boldsymbol F}_{f,q}^{\rm PS,(s)}$ denote the outward numerical flux integrated over the boundary of cell $K$ at stage $s$.
Testing the DG equation with the constant basis function eliminates the volume and damping terms.
Since polynomial limiting preserves the cell averages, substituting the first-stage update into the second gives, for an accepted substep of size $\delta t$,
\begin{equation}
 |K|(\overline U_K^{\rm out}-\overline U_K^{\rm in})
 =-\frac{\delta t}{2}(B_K^{(1)}+B_K^{(2)}).
 \label{eq:psnsg-local-balance}
\end{equation}
Summing over the cells cancels the contributions from interior and paired periodic faces.
Writing $\partial\Omega_{\rm phys}$ for the nonperiodic physical boundary and using the substep input and output, we obtain
\begin{equation}
 \int_\Omega(\boldsymbol U_h^{\rm out}-\boldsymbol U_h^{\rm in})\,\mathrm dx
 =-\frac{\delta t}{2}\sum_{s=1}^{2}\sum_{f\subset\partial\Omega_{\rm phys}}
 |f|\sum_q\omega_{f,q}\widehat{\boldsymbol F}_{f,q}^{\rm PS,out,(s)},
 \label{eq:appendix-global-balance}
\end{equation}
where the flux is oriented outward.
For an interval completed by several accepted substeps, summing their balances gives the balance over the full interval.
For an admissible constant state compatible with the boundary data, the trace jumps and nonconstant modes vanish.
With a consistent baseline flux, quadrature rules that integrate the constant-flux identity exactly, and a limiter preserving the constant state, the spatial residual vanishes.

\emph{Modal dissipation.}
By modal orthogonality, Eq. \eqref{eq:psnsg-modal-dissipation} follows from $\nu_{K,0}=0$ and $\nu_{K,\ell}\geq0$.
The damping term preserves the constant mode and makes a nonpositive contribution to the evolution of $\frac12\|V_h\|_D^2$.

\emph{Admissibility of stage cell averages.}
In the baseline search, setting the correction factors on all faces of the cell to zero restores its admissible low-order average.
The same operation in the learned-flux search restores the accepted baseline average.
Each such iteration restores an admissible average in at least one cell that failed the admissibility test.
Its incident factors remain zero, so its average remains admissible during subsequent iterations.
After the prescribed finite reduction phase, each search therefore requires at most $\#\mathcal T_h$ iterations to set the necessary factors to zero.
The tested cell average in Eq. \eqref{eq:method-certified-mean} is the constant-mode update of the DG stage equation.

\emph{Admissibility of the stage polynomial.}
For prescribed positive lower bounds $\rho_*,p_*>0$, define
\begin{equation*}
 \mathcal G_*=\{\boldsymbol U:\rho\geq\rho_*,\ p(\boldsymbol U)\geq p_*\}.
\end{equation*}
The set $\mathcal G_*$ is convex because density is affine and pressure is concave on the positive-density set \cite{ZhangShu2010}.
For a linear evaluation operator $\mathcal E_{K,j}$ that reproduces constants,
\begin{equation*}
 \mathcal E_{K,j}(\mathcal P_\vartheta Y_h)
 =(1-\vartheta_K)\overline Y_K+\vartheta_K\mathcal E_{K,j}(Y_h).
\end{equation*}
The accepted cell average strictly satisfies the prescribed density and pressure bounds.
By continuity and the finite number of prescribed state evaluations, a sufficiently small positive $\vartheta_K$ gives admissible states at all these evaluations.
Convexity ensures that further scaling toward the same cell average preserves admissibility.
In the Bernstein representation of Eq. \eqref{eq:bernstein-controls}, the basis functions are nonnegative and form a partition of unity.
Thus, admissibility of all control states implies admissibility throughout the cell.

\emph{Bounds on the interface entropy residual and flux correction.}
In Eq. \eqref{eq:method-entropy}, let $w=\jump{\boldsymbol v}\cdot\delta\widehat{\boldsymbol F}$ and $B=\max(-r_A,0)$.
Since $\beta w\leq B$ and $0\leq\lambda^{\rm adm}\leq1$,
\begin{equation*}
 \lambda^{\rm adm}\beta w\leq\lambda^{\rm adm}B\leq B.
\end{equation*}
The entropy residual of the accepted flux therefore satisfies
\begin{equation}
 r_{\rm PS}=r_A+\lambda^{\rm adm}\beta w\leq\max(r_A,0).
 \label{eq:psnsg-entropy-bound}
\end{equation}
By the definition of the characteristic correction and the bounds on the coefficients and acceptance factors,
\begin{equation}
 |\widehat{\boldsymbol F}^{\rm PS}-\widehat{\boldsymbol F}^{A}|
 \leq\tfrac12 r_wa_{\max}s_f
 \|\mathbf R_f\|_2\|\mathbf R_f^{-1}\|_2\,|\jump{\boldsymbol U_h}|
 \leq C_G|\jump{\boldsymbol U_h}|.
 \label{eq:psnsg-jump-bound}
\end{equation}
The constant $C_G$ is uniform on compact sets of admissible traces where the characteristic matrices are continuous and nonsingular.
\end{proof}

\subsection{Approximation and error estimates}
\label{app:analysis-learned}
\label{app:psnsg-modal}
\label{app:psnsg-propagation}
\label{app:analysis-loss}

\begin{proof}[Proof of Lemma \ref{lem:analysis-coefficient}]
For fixed stage data, as specified in Section \ref{sec:psnsg-modal}, the characteristic matrices, characteristic jumps, wave speeds, baseline flux, and volume term are identical for the learned and reference updates.
The difference between the candidate flux corrections is given by Eq. \eqref{eq:analysis-coefficient-transfer}, and the accepted correction difference is given by Eq. \eqref{eq:analysis-accepted-transfer}.
Set $c^F_{f,q}=(r_ws_f/2)\|D^{-1}\mathbf R_f\|_2|\alpha_f|$, with $c^F_{f,q}=0$ where the learned flux correction is set to zero.
The coefficient error bound and $0\leq\chi^\theta\leq1$ give
\begin{equation*}
 |D^{-1}\chi^\theta\Delta(\delta\widehat F)|\leq c^F_{f,q}\varepsilon_a.
\end{equation*}
Applying Lemma \ref{lem:appendix-lifting} yields
$\|\mathcal B_h[\chi^\theta\Delta(\delta\widehat F)]\|_D\leq A_Q\varepsilon_a$.
For the modal damping, let $c_K=s_Kg_K/\Delta x$; by definition, $\Delta\nu_{K,\ell}=c_K\Delta\kappa_{K,p_\ell}$.
Modal orthogonality gives $\|(\Delta\mathcal D_h)Q_h\|_D\leq B_Q\varepsilon_\kappa$.
The constants in these two estimates may be taken as
\begin{equation}
 \begin{aligned}
 A_Q^2&=\frac{C_k^2}{|\Omega|}\sum_K h_K^{-1}
 \sum_{f\subset\partial K}|f|\sum_q\omega_{f,q}(c^F_{f,q})^2,\\
 B_Q^2&=\frac{1}{|\Omega|}\sum_K|K|c_K^2
 \sum_{\ell\geq1}\mu_\ell|D^{-1}Q_{K,\ell}|^2.
 \end{aligned}
 \label{eq:analysis-correction-errors}
\end{equation}
Combining the above estimates with Eq. \eqref{eq:analysis-accepted-transfer} yields Eq. \eqref{eq:analysis-operator-perturbation}.
\end{proof}

\begin{proof}[Proof of Theorem \ref{thm:analysis-learned}]
Under the fixed stage data, the baseline and volume terms cancel in the difference before limiting.
Equation \eqref{eq:analysis-stage-family} separates the coefficient and acceptance-factor differences from the difference in polynomial scaling factors.
Applying Lemmas \ref{lem:appendix-scaling} and \ref{lem:analysis-coefficient} gives Eq. \eqref{eq:analysis-stage-perturbation}; for common acceptance and scaling factors, $R_F=R_P=0$.

For the stability estimate, Lemma \ref{lem:analysis-euler} gives the forward Euler amplification factor $g_s$ under Eq. \eqref{eq:analysis-stage-stability-hypotheses}.

Under the common scaling-factor assumption, Lemma \ref{lem:appendix-scaling} applies to the initial, stage-input, and stage-output scalings.
The first-stage difference is therefore bounded by $g_1\|U_h-V_h\|_D$.
The second stage forms a convex combination of the limited initial polynomial and the second forward Euler update, whose differences have amplification factors at most $1$ and $g_2g_1$, respectively.
This gives Eq. \eqref{eq:analysis-ssprk-stability}.
\end{proof}

\begin{proof}[Proof of Theorem \ref{thm:psnsg-propagation}]
Under the complete-substep stability assumption in Eq. \eqref{eq:analysis-complete-substep}, successive application over the common substep partition gives
\begin{equation*}
 \|\Phi_n(V_h)-\Phi_n(W_h)\|_D\leq e^{C\Delta t_n}\|V_h-W_h\|_D.
\end{equation*}
The stagewise estimate in Eq. \eqref{eq:analysis-ssprk-stability} provides a sufficient condition for this bound, since $\mu_s+\delta t K_s^2\leq C_*$ implies $g_s\leq1+C_*\delta t$ and $(1+g_1g_2)/2\leq e^{2C_*\delta t}$.
Iteration over the time partition gives Eq. \eqref{eq:analysis-stability}.

For the error estimate, fix $Z_h^n=\Pi_hU(t_n)$ and index the stages of the common substep partition on $[t_n,t_{n+1}]$ by $s=1,\ldots,m_n$.
Let $H_{n,s}$ be the terminal state obtained using the reference coefficients in the first $s$ stages and the learned coefficients in all subsequent stages.
Then $H_{n,0}=\Phi_n(Z_h^n)$ and $H_{n,m_n}=\Psi_n(Z_h^n)$.
The two successive mixed updates $H_{n,s-1}$ and $H_{n,s}$ share their first $s-1$ stages and compare the coefficient sets at the same limited stage input and substep initial polynomial.
Let $W_{n,s}^\theta$ and $W_{n,s}^{\mathrm{ref}}$ be their outputs at the replaced stage, and let $G_{n,s}$ bound the propagation of the stage error to $t_{n+1}$ through the remaining learned stages.
By a telescoping sum and the stage approximation estimate,
\begin{equation*}
 \begin{aligned}
 \|\Phi_n(Z_h^n)-\Psi_n(Z_h^n)\|_D
 &\leq\sum_{s=1}^{m_n}G_{n,s}\|W_{n,s}^\theta-W_{n,s}^{\mathrm{ref}}\|_D\\
 &\leq\sum_{s=1}^{m_n}G_{n,s}
 \left[\tau_{n,s}(A_{Q_{n,s}}\varepsilon_a
 +B_{Q_{n,s}}\varepsilon_\kappa+R_{F,n,s})+R_{P,n,s}\right].
 \end{aligned}
\end{equation*}
Each coefficient replacement is evaluated at a reference-stage state, so both coefficient errors are bounded by $\varepsilon(\theta)=\varepsilon_{\rm app}+\varepsilon_{\rm fit}$.
Summing over the time intervals and using the definitions of $M_T$ and $\mathcal R_T$ in Section \ref{sec:psnsg-propagation} gives
\begin{equation*}
 \sum_{n=0}^{N-1}\|\Phi_n(Z_h^n)-\Psi_n(Z_h^n)\|_D
 \leq M_T(\varepsilon_{\rm app}+\varepsilon_{\rm fit})+\mathcal R_T.
\end{equation*}
Let $d_n=\|Z_h^{n+1}-\Phi_n(Z_h^n)\|_D$ be the local defect.
Combining Eq. \eqref{eq:analysis-comparison-consistency} with the preceding bound yields
\begin{equation*}
 \sum_{n=0}^{N-1}d_n\leq C_0T(h^q+\Delta t_{\max}^{\,r})
 +M_T(\varepsilon_{\rm app}+\varepsilon_{\rm fit})+\mathcal R_T.
\end{equation*}
Set $e_n=\|U_h^n-Z_h^n\|_D$.
Iterating $e_{n+1}\leq e^{C\Delta t_n}e_n+d_n$ gives $e_n\leq e^{CT}(e_0+\sum_{j<n}d_j)$.
Combining this bound with the assumed projection error $O(h^q)$ gives Eq. \eqref{eq:psnsg-convergence}.
Equation \eqref{eq:analysis-projection} supplies this rate for $0<q\leq s\leq k+1$, $h\leq1$, and a uniformly bounded weighted broken $H^s$ seminorm.
Convergence follows when the initial error and the accumulated coefficient and constraint-factor errors tend to zero with mesh and time-step refinement.
\end{proof}

\paragraph{Training objective and approximation error.}
For fixed positive normalization factors, modal orthogonality gives $\sum_c E_c^F=\|W_h-Z_h\|_D^2$ and $0\leq E_c^0\leq E_c^F$.
Substituting these relations into Eq. \eqref{eq:method-loss} yields
\begin{equation}
 c_J\|W_h-Z_h\|_D^2\leq\mathcal J(W_h,Z_h)\leq C_J\|W_h-Z_h\|_D^2,
 \label{eq:psnsg-norm-equivalence}
\end{equation}
where
\begin{equation}
 c_J=\min_c\frac{1}{2n_{\rm var}n_c^F},
 \qquad C_J=\max_c\frac{1}{2n_{\rm var}}\left(\frac{1}{n_c^0}+\frac{1}{n_c^F}\right).
 \label{eq:psnsg-loss-constants}
\end{equation}
The norm equivalence is uniform over the mesh family if $n_c^0,n_c^F$ have uniform positive lower bounds and $n_c^F$ has a uniform finite upper bound.
For a reference state $Y_h^{n+1}$ used in training and the projected exact solution $Z_h^{n+1}$, the triangle inequality gives
\begin{equation}
 \|U_h^{n+1}-Z_h^{n+1}\|_D
 \leq\|Y_h^{n+1}-Z_h^{n+1}\|_D+
 \sqrt{\mathcal J(U_h^{n+1},Y_h^{n+1})/c_{J,n}}.
 \label{eq:psnsg-rollout-loss}
\end{equation}
Evaluating the update at $Z_h^n$ yields the local defect bound
\begin{equation*}
 d_n\leq\|Y_h^{n+1}-Z_h^{n+1}\|_D+
 \sqrt{\mathcal J(\Phi_n(Z_h^n),Y_h^{n+1})/c_{J,n}}.
\end{equation*}

\subsection{Further properties}

\begin{corollary}[Scaling of the learned flux correction]
\label{cor:appendix-flux}
Let $\mathcal T_h$ be a quasi-uniform family of shape-regular Cartesian meshes.
Under Eq. \eqref{eq:psnsg-jump-bound}, suppose that $|\jump{\boldsymbol U_h}|=O(h^{k+1})$ uniformly at all face quadrature points where the learned correction is applied.
Then
\begin{equation*}
 |\widehat{\boldsymbol F}^{\rm PS}-\widehat{\boldsymbol F}^{A}|=O(h^{k+1}),
 \qquad
 \|\mathcal B_h(\widehat{\boldsymbol F}^{\rm PS}-\widehat{\boldsymbol F}^{A})\|_D=O(h^k).
\end{equation*}
\end{corollary}
\begin{proof}
The first estimate follows from Eq. \eqref{eq:psnsg-jump-bound}.
By quasi-uniformity and shape regularity, $\sum_K h_K^{-1}\sum_{f\subset\partial K}|f|=O(h^{-2})$.
Applying Lemma \ref{lem:appendix-lifting} gives
\begin{equation*}
 \|\mathcal B_h(\widehat{\boldsymbol F}^{\rm PS}-\widehat{\boldsymbol F}^{A})\|_D^2
 \leq C h^{2(k+1)}\sum_Kh_K^{-1}\sum_{f\subset\partial K}|f|=O(h^{2k}).
 \qedhere
\end{equation*}
\end{proof}

\begin{corollary}[Non-expansiveness of the explicit modal damping step]
\label{cor:appendix-damping}
Consider the explicit damping update with fixed damping rates,
\begin{equation*}
 V_{K,\ell}^+=(1-\tau\nu_{K,\ell})V_{K,\ell},
 \qquad\nu_{K,0}=0.
\end{equation*}
If $0\leq\tau\nu_{K,\ell}\leq2$ for $\ell\geq1$, the update preserves the cell averages and satisfies $\|V_h^+\|_D\leq\|V_h\|_D$.
\end{corollary}
\begin{proof}
By modal orthogonality,
\begin{equation*}
 \|V_h^+\|_D^2-\|V_h\|_D^2
 =-\frac{1}{|\Omega|}\sum_K|K|\sum_{\ell\geq1}
 \mu_\ell\tau\nu_{K,\ell}(2-\tau\nu_{K,\ell})|D^{-1}V_{K,\ell}|^2.
\end{equation*}
The right-hand side is nonpositive under the stated condition, and the constant mode remains unchanged since $\nu_{K,0}=0$.
\end{proof}
By Eq. \eqref{eq:method-cell-damping}, $0\leq g_K\leq1$ and $0\leq\kappa_{K,p_\ell}\leq\kappa_{\max}$, so $\tau\kappa_{\max}\max_K(s_K/\Delta x)\leq2$ is sufficient for non-expansiveness of the explicit damping update.

\begin{proposition}[Sensitivity of squared-error reductions to the reference solution]
\label{prop:appendix-reference}
Let $W_h^A,W_h^\theta\in V_h^k$ be the baseline and corrected DG approximations, respectively, and let $Z_h\in V_h^k$ satisfy $\|\Pi_hU-Z_h\|_D\leq\delta_{\rm ref}$.
Define
\begin{equation*}
 \begin{aligned}
 \Gamma_Z&=\|Z_h-W_h^A\|_D^2-\|Z_h-W_h^\theta\|_D^2,\\
 \Gamma_U&=\|U-W_h^A\|_D^2-\|U-W_h^\theta\|_D^2.
 \end{aligned}
\end{equation*}
Then
\begin{equation}
 |\Gamma_U-\Gamma_Z|\leq2\delta_{\rm ref}\|W_h^\theta-W_h^A\|_D.
 \label{eq:analysis-reference-gain}
\end{equation}
\end{proposition}
\begin{proof}
Expanding the squared norms and using Eq. \eqref{eq:appendix-projection-orthogonality} give
\begin{equation*}
 \Gamma_U-\Gamma_Z
 =2\langle\Pi_hU-Z_h,W_h^\theta-W_h^A\rangle_D.
\end{equation*}
The result follows from the Cauchy-Schwarz inequality.
\end{proof}
In particular, $\Gamma_Z>2\delta_{\rm ref}\|W_h^\theta-W_h^A\|_D$ implies $\Gamma_U>0$.
The same argument applies componentwise.
Differences between reference resolutions provide a sensitivity diagnostic but do not alone establish an upper bound for $\delta_{\rm ref}$.

\section{Supplementary numerical results}
\label{app:implementation}
\label{app:experiments}
This appendix provides additional numerical settings, error comparisons, and structural diagnostics.
We examine the spatial distribution of the learned corrections, mesh and reference sensitivity, and the effects of individual corrections and training objectives.

\setlength{\intextsep}{5pt plus 1pt minus 1pt}
\setlength{\textfloatsep}{7pt plus 1pt minus 1pt}
\setlength{\floatsep}{6pt plus 1pt minus 1pt}
\captionsetup{skip=4pt}
\captionsetup[subtable]{skip=2pt}
\subsection{Numerical settings}
\label{app:configuration}
\label{app:features}
\label{app:modal-activation}
\label{app:constraint-gradients}
\label{app:training}
\label{app:normalizers-controls}
\label{app:evaluation-scope}
Table \ref{tab:b-discretization} lists the discretizations at matched scalar degrees of freedom (1152 in one dimension and 24576 in two dimensions).
WENO-Z uses fifth-order finite differences, global Lax-Friedrichs splitting, SSPRK3 and piecewise-linear nodal reconstruction for error evaluation.
OEDG applies the full-step exponential modal filter \cite{oedg} after each SSPRK2 stage of the common protected RKDG discretization, with either HLLC or Rusanov flux.
DGNet uses shared-face conservative assembly, and its native RKDG scheme shares the discretization and flux.
\begin{table}[!htbp]
\centering
\caption{Discretizations used in the numerical comparisons.}
\label{tab:b-discretization}
\small
\renewcommand{\arraystretch}{1.0}
\setlength{\tabcolsep}{3pt}
\begin{tabular*}{\textwidth}{@{\extracolsep{\fill}}lll@{}}
\toprule
Method & One-dimensional discretization & Two-dimensional standard discretization \\
\midrule
RKDG / PS-NDG & $P^2$, 128 cells & $P^2$, $32\times32$ cells \\
WENO-Z & 384 grid points & - \\
DGNet / RKDG$^{*}$ & $P^1$, 192 cells & $P^1$, 2048 triangles \\
OEDG & $P^2$, 128 cells & $P^2$, $32\times32$ cells \\
FNO & 128 cells, modal representation & $32\times32$ cells, modal representation \\
\bottomrule
\end{tabular*}\par\vspace{2pt}{\footnotesize $^{*}$ denotes RKDG with $P^1$ polynomials; unmarked RKDG uses $P^2$.}
\end{table}

The one-dimensional time step is $10^{-4}$; standard two-dimensional steps satisfy $\Delta t/\Delta x=0.005$ for the entropy wave and at most $0.015$ for discontinuous problems.
Sections \ref{sec:entropy} and \ref{sec:double-mach} specify their time steps.
Errors use exact solutions in one dimension and for the entropy wave, projected FV$512\times512$ references for standard two-dimensional problems, and cell averages for double Mach reflection.

For two-dimensional $P^2$, let $(\rho_f,\boldsymbol u_f,p_f)$ be the arithmetic average of the two primitive traces, $c_f=\sqrt{\gamma p_f/\rho_f}$ and $H_f=\gamma p_f/[(\gamma-1)\rho_f]+|\boldsymbol u_f|^2/2$.
For an increment $\delta U$ in the conserved variables,
\begin{equation}
 \mathcal N_f(\delta U)=\left(\frac{\delta\rho}{\rho_f},
 \frac{\delta\boldsymbol m-\boldsymbol u_f\delta\rho}{\rho_fc_f},
 \frac{(\gamma-1)(\delta E-\boldsymbol u_f\cdot\delta\boldsymbol m+|\boldsymbol u_f|^2\delta\rho/2)}{p_f}\right).
 \label{eq:implementation-normalization}
\end{equation}
The interface input quantities use the positive Cartesian normal $\boldsymbol n_f=(n_x,n_y)^{\mathsf T}$ and tangent $\boldsymbol t=(-n_y,n_x)^{\mathsf T}$, with $u_n^\pm=\boldsymbol u^\pm\cdot\boldsymbol n_f$ and $u_t^\pm=\boldsymbol u^\pm\cdot\boldsymbol t$.
The seven trace quantities are
\begin{equation}
 T_f=\left(\frac{\rho^--\rho^+}{\rho_f},\frac{p^--p^+}{p_f},
 \frac{u_n^-}{c_f},\frac{u_n^+}{c_f},\frac{u_t^--u_t^+}{c_f},
 \log\frac{\rho^-}{\rho^+},\log\frac{p^-}{p^+}\right).
 \label{eq:implementation-traces}
\end{equation}
For the modal order $(10,01,20,11,02)$, the $y$-face rotation is $(U_{01},-U_{10},U_{02},-U_{11},U_{20})$ and the $x$-face order is unchanged.
Concatenate $T_f$ and the 40 normalized modal components (minus cell then plus cell, momentum in the normal and feature-tangent directions), apply $\operatorname{asinh}$ componentwise, and append $\log(24\Delta x)$ and $\log(1+\Delta t s_f/\Delta x)$.
The cell map $\chi_K$ uses the two components of $\operatorname{asinh}(\overline{\boldsymbol u}_K/c_K)$, 20 components of $\operatorname{asinh}(\mathcal N_K(U_{K,\ell}))$ in the original Cartesian order, and the same mesh-size and Courant-number inputs with $s_K$; $\mathcal N_K$ and $c_K$ are evaluated at the cell average.
The minus and plus acoustic fields have speeds $u_{n,f}\mp c_f$, and the contact and shear fields have speed $u_{n,f}$ \cite{Toro2009}.
The columns of $\mathbf R_f=[r_-,r_c,r_s,r_+]$ are
\begin{equation}
 \begin{aligned}
 r_\pm&=(1,\boldsymbol u_f\pm c_f\boldsymbol n_f,H_f\pm c_fu_{n,f})^{\mathsf T},\\
 r_c&=(1,\boldsymbol u_f,|\boldsymbol u_f|^2/2)^{\mathsf T},\qquad
 r_s=(0,\boldsymbol t_f,\boldsymbol u_f\cdot\boldsymbol t_f)^{\mathsf T},
 \end{aligned}
 \label{eq:method-euler-characteristic-basis}
\end{equation}
where $\boldsymbol t_f=\boldsymbol e_y$ on $x$ faces and $\boldsymbol e_x$ on $y$ faces; the latter is $-\boldsymbol t$.
This matrix is used for both projection and reconstruction.
The base face output is $a_f^0=\mathcal R(a_{\max}\tanh f_0(z_f))$, where $\mathcal R$ retains the acoustic entries and takes the nonnegative parts of contact and shear entries.
The final output is the componentwise clipping of $a_f^0+\varepsilon_r\tanh f_\theta(z_f)$ to $[-a_{\max},a_{\max}]$.

With $\epsilon_{\rm mach}=2^{-52}$ and the modal weights in the order above, define
\begin{equation}
 \begin{aligned}
 J_f&=\tfrac14|\mathcal N_f(U^+-U^-)|^2,&
 V_f&=\tfrac18\sum_\pm\sum_{\ell=1}^5\mu_\ell|\mathcal N_f(U_\ell^\pm)|^2,\\
 r_f&=J_f/[J_f+V_f+(64\epsilon_{\rm mach})^2],&
 z_f^g&=\min(1,\max(0,(r_f-0.01)/0.24)),\\
 g_K&=\max_{f\subset\partial K,q}(z_{f,q}^g)^2(3-2z_{f,q}^g).
 \end{aligned}
 \label{eq:implementation-gate}
\end{equation}
Writing $I_K=\frac1{12}\sum_{\ell\in\{20,11,02\}}|\mathcal N_K(U_{K,\ell})|^2$, the modal damping amplitudes are
\begin{equation}
 \kappa_{K,p}=0.2\,e_{\rm on}\frac{I_K}{I_K+0.02^2}
 \sigma\!\left(\tfrac14\sum_{r=0}^3 f_p(\chi_K(T^rU_K))\right),
 \qquad \sigma(x)=(1+e^{-x})^{-1}.
 \label{eq:implementation-kappa}
\end{equation}
Here $T$ maps the coefficients to $(U_{00},-U_{01},U_{10},U_{02},-U_{11},U_{20})$, then rotates each momentum to $(-m_y,m_x)$; $e_{\rm on}$ switches from zero to one when damping training begins.
Base fitting uses $g_K=1$ in the damping rate; residual fitting and evaluation use Eq. \eqref{eq:implementation-gate}.

For common Bernstein limiting, with $B_i^2(t)=\binom{2}{i}t^i(1-t)^{2-i}$ and $s=(-1,0,1)$, $r=(1,-2,1)$, the representation and control-state conversion are \cite{Farouki2012}
\begin{equation}
 \begin{aligned}
 U_h&=\sum_{i,j=0}^2 C_{ij}B_i^2(t_x)B_j^2(t_y),\\
 C_{ij}&=U_{00}+s_iU_{10}+s_jU_{01}+r_iU_{20}+s_is_jU_{11}+r_jU_{02}.
 \end{aligned}
 \label{eq:bernstein-controls}
\end{equation}
The Rusanov low-order flux uses neighboring cell averages, and HLLC at limited traces uses Davis speeds with a Rusanov fallback for nonfinite fluxes or inadmissible star states.
Learned increments vanish on physical boundaries in reflection and Riemann problems; periodic faces retain them.
Relative bounds use $0.1$ times the boundary-aware $3\times3$ stencil minima of density and pressure of conservative averages. For each quantity $f$ (density, then pressure on density-scaled states), the scaling factor is the minimum of one and $(f(\overline U)-f_*)/(f(\overline U)-f(V_j))$ over evaluations below $f_*-64\epsilon_{\rm mach}\max(1,|f(\overline U)|)$. The fixed bounds are $\max(10^{-7}R_0,mR_0)$ and $\max(10^{-7}P_0,m(\gamma-1)E_0)$, where $(R_0,P_0,E_0)$ are the maximum absolute initial mean scales and $m=32\epsilon_{\rm mach}$.
Mean tests add $mR_0$ and $m(\gamma-1)E_0$ to these bounds.
Factor searches use the prescribed halvings, zero-factor fallback and admissible lower bisection endpoint; their returned factors are fixed during differentiation, while the selected flux, entropy factor, state inputs and relative scaling retain derivatives.
Base fitting permits recursive half-step retries; residual fitting stops on retries, nonfinite states, or boundary-rate balance discrepancies exceeding $10^{-10}$.

The eight training states for each one-dimensional problem use independent $\pm20\%$ perturbations of left density, left pressure, and right density; two validation states use simultaneous $\pm10\%$ perturbations of left density and right pressure.
The canonical initial states are reserved for evaluation.
Two-dimensional training fronts in Eq. \eqref{eq:reflection-ic-2d} use $(a,b)=(0.65,0.02)$ and $(0.55,0.04)$; validation uses $(0.60,0.04)$ and $(0.50,0.025)$.
PS-NDG uses analytical trajectories projected by wave-split 16-point Gauss quadrature in one dimension and FV$512\times512$ shock-reflection trajectories in two dimensions.
DGNet uses RKDG reference trajectories; FNO uses analytical trajectories in one dimension and RKDG trajectories in two dimensions.
Table \ref{tab:b-training-settings} gives the parameters for Adam \cite{KingmaBa2015}, the corrections, and the numerical constraints.
An episode is one visit to a complete training trajectory; each update accumulates gradients over five endpoints, with successive windows inheriting predicted states.
\begin{table}[!htbp]
\centering
\caption{Parameters for training, learned corrections, and numerical constraints.}
\label{tab:b-training-settings}
\small
\renewcommand{\arraystretch}{1.0}
\setlength{\tabcolsep}{3pt}
\begin{minipage}[t]{.54\linewidth}
\footnotesize\setlength{\tabcolsep}{2pt}
\begin{tabular*}{\linewidth}{@{\extracolsep{\fill}}lrr@{}}
\toprule
Parameter & 1D & 2D \\
\midrule
Training meshes & 128 & 16,24,32 \\
Training end times & .15/.10 & .35/.40 \\
Validation end times & .20/.13 & .40/.45 \\
Base/residual episodes & 16/8 & 12/6 \\
Total updates & 144/96 & 270 \\
Base/residual windows & .005/.005 & .025/.005 \\
Base candidates & 0,8,16 & 0,6,12 \\
Residual candidates & 0,4,8 & 0,3,6 \\
\bottomrule
\end{tabular*}
\end{minipage}%
\hfill
\begin{minipage}[t]{.45\linewidth}
\footnotesize\setlength{\tabcolsep}{2pt}
\begin{tabular*}{\linewidth}{@{\extracolsep{\fill}}lr@{}}
\toprule
Shared parameters & Value \\
\midrule
Base/residual learning rate & .003/.001 \\
Gradient clip/loss weight & 5/0.5 \\
$a_{\max},\varepsilon_r,r_w,\kappa_{\max}$ & .2,.1,.5,.2 \\
Quadratic-mode scale & .02 \\
Relative/fixed bound scales & .1/$10^{-7}$ \\
Sampled/Bernstein states (2D) & 85/9 \\
Halvings/bisections & 24/24 \\
Maximum retry depth & 8 \\
\bottomrule
\end{tabular*}
\end{minipage}
\par\vspace{1pt}{\footnotesize Time endpoints and 1D total updates are in the Sod/Lax and training-front orders; 2D base and residual updates are 180 and 90.}
\end{table}

For two-dimensional residual fitting, $D=\operatorname{diag}(0.8,2.3,2.3,3.542)$ and
\begin{equation}
 n_c^a=\max\left(10^{-8},\sum_i w_i E_c^a(U_{{\rm RKDG},h}^i,U_h^{\star,i})\right),
 \qquad a\in\{0,F\}.
 \label{eq:implementation-loss-normalizers}
\end{equation}
Training endpoints at spacing $0.005$ are grouped at $t_a=(1-a)/2.1602464$ and $t_a+0.05$ with equal total weights for the three groups; validation uses separate factors and equal weights at $(0.185,0.235,0.285,0.335)$ and $(0.23,0.28,0.33,0.38)$ on $N=24,32$.
Base selection uses the normalized mean error and residual selection the combined objective; the fixed two-dimensional reference model uses episodes 12 and 6, respectively.
One-dimensional selection averages relative full-modal errors across the three conserved components, both validation states, and the saved times nearest $0.5,0.75,1$ times the validation horizon.
For the seed-17 Sod and Lax models, the initial base and episode-8 residual maps are selected; seeds 27 and 37 repeat both phases independently.
Single-model profiles use seed 17; repeated two-dimensional fits use the same budgets and their own reflection validation scores.

The timing comparisons use $P^2$ and the standard steps, with the exact entropy-wave reference and projected FV$512\times512$ reference for the Riemann problem.
Timings are medians of three synchronized serial double-precision runs on an NVIDIA GeForce RTX 4060 Ti after five warm-up steps, with matched step counts and sampled limiting.
They include flux acceptance and polynomial limiting and exclude training, initialization, reference generation, error evaluation and input/output; horizontal bars in the main-text plot of error versus time give the measured ranges.

\subsection{Additional accuracy tests}
\label{app:additional-results}
\label{app:degree}
\label{app:additional-comparisons}
\label{app:two-dimensional-results}
Table \ref{tab:degree-accuracy} reports the density errors, with approximately second-, third-, and fourth-order convergence in both norms for $P^1,P^2,P^3$.
For $P^2$, PS-NDG reduces the density $L^1$ error by $2.06\%$ to $4.80\%$ on all meshes; for $P^3$, it increases by $3.21\%$ to $4.90\%$ despite lower $L^2$ errors.
\begin{table}[H]
\centering
\caption{Density errors and observed convergence orders for the periodic entropy wave.}
\label{tab:degree-accuracy}
\footnotesize
\renewcommand{\arraystretch}{1.0}
\setlength{\tabcolsep}{3pt}
\begin{tabular*}{\textwidth}{@{\extracolsep{\fill}}llrrrrr@{}}
\toprule
Space & $N$ & RKDG $L^1$ & PS-NDG $L^1$ & RKDG $L^2$ & PS-NDG $L^2$ & $L^2$ red. (\%) \\
\midrule
$P^1$ & 8 & $3.690\times10^{-3}$ (-) & $3.769\times10^{-3}$ (-) & $4.878\times10^{-3}$ (-) & $4.780\times10^{-3}$ (-) & 2.00 \\
 & 16 & $9.209\times10^{-4}$ (2.003) & $8.811\times10^{-4}$ (2.097) & $1.282\times10^{-3}$ (1.928) & $1.204\times10^{-3}$ (1.989) & 6.05 \\
 & 32 & $2.272\times10^{-4}$ (2.019) & $2.118\times10^{-4}$ (2.056) & $3.257\times10^{-4}$ (1.976) & $2.998\times10^{-4}$ (2.006) & 7.95 \\
 & 64 & $5.597\times10^{-5}$ (2.021) & $5.213\times10^{-5}$ (2.023) & $8.161\times10^{-5}$ (1.997) & $7.497\times10^{-5}$ (1.999) & 8.13 \\
\midrule
$P^2$ & 8 & $5.225\times10^{-4}$ (-) & $5.117\times10^{-4}$ (-) & $7.444\times10^{-4}$ (-) & $7.184\times10^{-4}$ (-) & 3.51 \\
 & 16 & $6.421\times10^{-5}$ (3.025) & $6.161\times10^{-5}$ (3.054) & $9.427\times10^{-5}$ (2.981) & $9.000\times10^{-5}$ (2.997) & 4.52 \\
 & 32 & $7.824\times10^{-6}$ (3.037) & $7.448\times10^{-6}$ (3.048) & $1.163\times10^{-5}$ (3.020) & $1.111\times10^{-5}$ (3.018) & 4.42 \\
 & 64 & $9.774\times10^{-7}$ (3.001) & $9.390\times10^{-7}$ (2.988) & $1.454\times10^{-6}$ (2.999) & $1.403\times10^{-6}$ (2.986) & 3.54 \\
\midrule
$P^3$ & 8 & $5.253\times10^{-5}$ (-) & $5.422\times10^{-5}$ (-) & $7.590\times10^{-5}$ (-) & $7.482\times10^{-5}$ (-) & 1.42 \\
 & 16 & $3.078\times10^{-6}$ (4.093) & $3.214\times10^{-6}$ (4.076) & $4.670\times10^{-6}$ (4.022) & $4.654\times10^{-6}$ (4.007) & 0.36 \\
 & 32 & $1.851\times10^{-7}$ (4.056) & $1.941\times10^{-7}$ (4.049) & $2.916\times10^{-7}$ (4.001) & $2.888\times10^{-7}$ (4.010) & 0.98 \\
 & 64 & $1.169\times10^{-8}$ (3.985) & $1.222\times10^{-8}$ (3.990) & $1.824\times10^{-8}$ (3.999) & $1.807\times10^{-8}$ (3.998) & 0.95 \\
\bottomrule
\end{tabular*}\par\vspace{1pt}{\footnotesize Observed orders are in parentheses; the last column gives the relative $L^2$ error reduction.}
\end{table}

Table \ref{tab:one-diagnostics}(\subref{tab:one-full}) reports relative $L^2$ errors in velocity and pressure; Table \ref{tab:one-standard} gives the conserved-variable errors.
PS-NDG gives lower pressure errors than matched RKDG at all reported times for both problems; its velocity error for Sod at $t=0.26$ is slightly higher.
The FNO solutions contain nonphysical reconstructed states and show larger variation across training runs.

For the local wave diagnostics, the solutions are sampled at $x_j=(j+1/2)/4096$, $j=0,\ldots,4095$.
The intervals around the exact contact, shock and full rarefaction fan are extended by $4/128$ on each side and intersected with the domain.
The local root-mean-square error is $\operatorname{RMS}_I(q)=[M_I^{-1}\sum_{x_j\in I}|q_h(x_j)-q_{\rm exact}(x_j)|^2]^{1/2}$, where $M_I$ is the number of sampling points in $I$.
The table reports means and sample standard deviations of individual-run RMS errors.
Extrema are evaluated at saved times using 257 sampling points per cell, including both endpoints, with the two traces at each interface evaluated separately.

\begin{table}[H]
\centering
\caption{Relative $L^2$ errors in velocity and pressure, local errors and extrema for the Sod and Lax problems.}
\label{tab:one-diagnostics}
\footnotesize
\renewcommand{\arraystretch}{1.0}
\setlength{\tabcolsep}{3pt}

\begin{subtable}{\linewidth}
\centering
\caption{Velocity and pressure errors (\%)}
\label{tab:one-full}
\footnotesize
\begin{tabular*}{\textwidth}{@{\extracolsep{\fill}}lrrrr@{}}
\toprule
\multicolumn{5}{l}{\textit{Sod}} \\
Method & $u$, $t=0.20$ & $p$, $t=0.20$ & $u$, $t=0.26$ & $p$, $t=0.26$ \\
RKDG & $3.3088$ & $0.6891$ & $\mathbf{3.1594}$ & $0.7606$ \\
WENO-Z & $4.1633$ & $0.8788$ & $3.5482$ & $0.8763$ \\
OEDG (HLLC) & $5.1641$ & $1.3550$ & $4.2465$ & $1.2954$ \\
OEDG (Rusanov) & $5.1516$ & $1.3592$ & $4.2390$ & $1.2986$ \\
RKDG$^{*}$ & $7.4803$ & $1.9279$ & $6.5435$ & $1.9421$ \\
DGNet & \mbox{$7.94\,\mathord{\pm}\,0.98$} & \mbox{$2.01\,\mathord{\pm}\,0.14$} & \mbox{$7.3\,\mathord{\pm}\,1.1$} & \mbox{$2.10\,\mathord{\pm}\,0.21$} \\
FNO & \mbox{$22\,\mathord{\pm}\,8$} & \mbox{$22.6\,\mathord{\pm}\,8.4$} & \mbox{$52\,\mathord{\pm}\,20$} & \mbox{$28\,\mathord{\pm}\,11$} \\
PS-NDG & \mbox{$\mathbf{3.29818}\,\mathord{\pm}\,0.00043$} & \mbox{$\mathbf{0.687550}\,\mathord{\pm}\,0.000067$} & \mbox{$3.161560\,\mathord{\pm}\,0.000069$} & \mbox{$\mathbf{0.75734}\,\mathord{\pm}\,0.00015$} \\
\midrule
\multicolumn{5}{l}{\textit{Lax}} \\
Method & $u$, $t=0.13$ & $p$, $t=0.13$ & $u$, $t=0.17$ & $p$, $t=0.17$ \\
RKDG & $3.2946$ & $1.5591$ & $2.3212$ & $1.3103$ \\
WENO-Z & $3.9383$ & $1.8990$ & $3.4922$ & $1.8886$ \\
OEDG (HLLC) & $4.7127$ & $2.2994$ & $4.3552$ & $2.4447$ \\
OEDG (Rusanov) & $4.7209$ & $2.3067$ & $4.3599$ & $2.4483$ \\
RKDG$^{*}$ & $6.6559$ & $3.3140$ & $5.9230$ & $3.2881$ \\
DGNet & \mbox{$10.54\,\mathord{\pm}\,0.89$} & \mbox{$5.37\,\mathord{\pm}\,0.54$} & \mbox{$10\,\mathord{\pm}\,1$} & \mbox{$6.0\,\mathord{\pm}\,0.7$} \\
FNO & \mbox{$18.5\,\mathord{\pm}\,6.2$} & \mbox{$14.4\,\mathord{\pm}\,4.1$} & \mbox{$56\,\mathord{\pm}\,13$} & \mbox{$46.3\,\mathord{\pm}\,2.6$} \\
PS-NDG & \mbox{$\mathbf{3.28524}\,\mathord{\pm}\,0.00037$} & \mbox{$\mathbf{1.53160}\,\mathord{\pm}\,0.00084$} & \mbox{$\mathbf{2.29962}\,\mathord{\pm}\,0.00067$} & \mbox{$\mathbf{1.28890}\,\mathord{\pm}\,0.00064$} \\
\bottomrule
\end{tabular*}
\par\vspace{2pt}{\footnotesize $^{*}$ denotes RKDG with $P^1$ polynomials; unmarked RKDG uses $P^2$.}
\end{subtable}
\par\medskip
\begin{subtable}{\linewidth}
\centering
\caption{Local root-mean-square errors}
\label{tab:one-local-rms}
\scriptsize\setlength{\tabcolsep}{2pt}
\begin{tabular*}{\textwidth}{@{\extracolsep{\fill}}lrlrrrrrr@{}}
\toprule
 & & & & & \multicolumn{2}{c}{Density RMS ($10^{-3}$)} & \multicolumn{2}{c}{Pressure RMS ($10^{-3}$)} \\
\cmidrule(lr){6-7}\cmidrule(lr){8-9}
Problem & $t$ & Wave & $I$ & $M_I$ & RKDG & PS-NDG & RKDG & PS-NDG \\
\midrule
Sod & $0.20$ & Rarefaction & $[0.2321,0.5172]$ & 1167 & $2.297$ & \mbox{$2.293\pm0.00075$} & $3.046$ & \mbox{$3.043\pm0.0012$} \\
 &  & Contact & $[0.6542,0.7167]$ & 256 & $20.11$ & \mbox{$20\pm0.0033$} & $0.2146$ & \mbox{$0.1994\pm0.0095$} \\
 &  & Shock & $[0.8192,0.8817]$ & 256 & $13.78$ & \mbox{$13.45\pm0.0027$} & $16.09$ & \mbox{$16.07\pm0.0011$} \\
\addlinespace[1pt]
Sod & $0.26$ & Rarefaction & $[0.1611,0.5130]$ & 1441 & $1.84$ & \mbox{$1.837\pm0.00057$} & $2.442$ & \mbox{$2.439\pm0.001$} \\
 &  & Contact & $[0.7099,0.7724]$ & 256 & $20.35$ & \mbox{$20.24\pm0.0028$} & $0.08233$ & \mbox{$0.07738\pm0.0043$} \\
 &  & Shock & $[0.9243,0.9868]$ & 256 & $11.9$ & \mbox{$11.85\pm0.0016$} & $16.92$ & \mbox{$16.85\pm0.0026$} \\
\addlinespace[1pt]
Lax & $0.13$ & Rarefaction & $[0.1264,0.3185]$ & 786 & $0.8126$ & \mbox{$0.8105\pm0.00011$} & $8.823$ & \mbox{$8.802\pm0.0013$} \\
 &  & Contact & $[0.6675,0.7300]$ & 256 & $119.9$ & \mbox{$119.3\pm0.028$} & $8.366$ & \mbox{$4.546\pm0.09$} \\
 &  & Shock & $[0.7911,0.8536]$ & 256 & $66.39$ & \mbox{$65.85\pm0.021$} & $154.3$ & \mbox{$152.9\pm0.046$} \\
\addlinespace[1pt]
Lax & $0.17$ & Rarefaction & $[0.0210,0.2530]$ & 950 & $0.6616$ & \mbox{$0.6603\pm0.000096$} & $7.187$ & \mbox{$7.175\pm0.0011$} \\
 &  & Contact & $[0.7286,0.7911]$ & 256 & $122$ & \mbox{$121.5\pm0.027$} & $6.726$ & \mbox{$2.469\pm0.19$} \\
 &  & Shock & $[0.8902,0.9527]$ & 256 & $58.96$ & \mbox{$58.95\pm0.0031$} & $135.2$ & \mbox{$134.8\pm0.019$} \\
\bottomrule
\end{tabular*}
\end{subtable}
\end{table}

\newpage
\begin{table}[H]
\ContinuedFloat
\centering
\captionsetup{labelsep=space}
\caption[]{(continued)}
\setcounter{subtable}{2}
\footnotesize
\renewcommand{\arraystretch}{1.0}
\setlength{\tabcolsep}{3pt}
\begin{subtable}{\linewidth}
\centering
\caption{Local extrema in the Sod problem}
\label{tab:sod-extrema}
\footnotesize
\begin{tabular*}{\textwidth}{@{\extracolsep{\fill}}lrrrrrrr@{}}
\toprule
Field & Extremum & Method & Seed & Value & $x$ & $t$ & Excursion (\%) \\
\midrule
$\rho$ & Minimum & RKDG & - & 0.062607 & 0.773438 & 0.155 & 49.91 \\
$\rho$ & Minimum & PS-NDG & 17 & 0.067357 & 0.773438 & 0.155 & 46.11 \\
$\rho$ & Maximum & RKDG & - & 1.030472 & 0.484375 & 0.010 & 3.05 \\
$\rho$ & Maximum & PS-NDG & 37 & 1.029778 & 0.484375 & 0.010 & 2.98 \\
$p$ & Minimum & RKDG & - & 0.010235 & 0.687500 & 0.105 & 89.77 \\
$p$ & Minimum & PS-NDG & 27 & 0.010230 & 0.687500 & 0.105 & 89.77 \\
$p$ & Maximum & RKDG & - & 1.043458 & 0.484375 & 0.010 & 4.35 \\
$p$ & Maximum & PS-NDG & 37 & 1.043262 & 0.484375 & 0.010 & 4.33 \\
\bottomrule
\end{tabular*}
\end{subtable}
\end{table}

Under sampled limiting, the density, $x$-momentum and total energy errors for shock reflection decrease relative to matched RKDG, while the $y$-momentum error increases slightly (Table \ref{tab:b-limiting-errors}(\subref{tab:oedg-main})).
Under common Bernstein limiting, the mean density and momentum errors of three independent PS-NDG realizations are lower for the periodic entropy wave and two-dimensional Riemann problem, with a $0.35\%$ increase in the latter's total energy error (Table \ref{tab:b-limiting-errors}(\subref{tab:three-seed-errors})).
Table \ref{tab:two-dim-main} gives the complementary Riemann and reflection comparisons.
\begin{table}[!htbp]
\centering
\caption{Errors under sampled and Bernstein limiting.}
\label{tab:b-limiting-errors}
\small
\renewcommand{\arraystretch}{1.08}
\setlength{\tabcolsep}{3pt}

\begin{subtable}{\linewidth}
\centering
\caption{Sampled limiting}
\label{tab:oedg-main}

\small\setlength{\tabcolsep}{3pt}
\begin{tabular*}{\linewidth}{@{\extracolsep{\fill}}lrrrr@{}}
\toprule
\multicolumn{5}{c}{Entropy wave, $t=0.10$} \\
\midrule
Method & $\rho$ & $\rho u$ & $\rho v$ & $E$ \\
\midrule
RKDG & $1.163\times10^{-5}$ & $5.813\times10^{-6}$ & $2.906\times10^{-6}$ & $1.816\times10^{-6}$ \\
OEDG-H & $2.490\times10^{-3}$ & $1.245\times10^{-3}$ & $6.225\times10^{-4}$ & $3.890\times10^{-4}$ \\
OEDG-R & $4.845\times10^{-4}$ & $2.422\times10^{-4}$ & $1.211\times10^{-4}$ & $7.570\times10^{-5}$ \\
RKDG$^{*}$ & $3.108\times10^{-4}$ & $1.554\times10^{-4}$ & $7.770\times10^{-5}$ & $4.856\times10^{-5}$ \\
DGNet & $6.353\times10^{-4}$ & $1.005\times10^{-3}$ & $8.475\times10^{-4}$ & $2.014\times10^{-3}$ \\
FNO & $2.345\times10^{-1}$ & $4.918\times10^{-1}$ & $2.649\times10^{-1}$ & $1.639\times10^{0}$ \\
PS-NDG & $\mathbf{1.111}\times10^{-5}$ & $\mathbf{5.556}\times10^{-6}$ & $\mathbf{2.778}\times10^{-6}$ & $\mathbf{1.736}\times10^{-6}$ \\
\bottomrule
\end{tabular*}
\par\vspace{5pt}
\begin{tabular*}{\linewidth}{@{\extracolsep{\fill}}lrrrr@{}}
\toprule
\multicolumn{5}{c}{Shock reflection, $t=0.38$} \\
\midrule
Method & $\rho$ & $\rho u$ & $\rho v$ & $E$ \\
\midrule
RKDG & $1.791\times10^{-2}$ & $2.123\times10^{-2}$ & $\mathbf{5.600}\times10^{-3}$ & $1.030\times10^{-1}$ \\
OEDG-H & $4.397\times10^{-2}$ & $3.846\times10^{-2}$ & $2.082\times10^{-2}$ & $2.290\times10^{-1}$ \\
OEDG-R & $4.184\times10^{-2}$ & $3.746\times10^{-2}$ & $1.997\times10^{-2}$ & $2.193\times10^{-1}$ \\
RKDG$^{*}$ & $7.781\times10^{-2}$ & $7.338\times10^{-2}$ & $3.003\times10^{-2}$ & $4.172\times10^{-1}$ \\
DGNet & $9.185\times10^{-2}$ & $8.157\times10^{-2}$ & $2.980\times10^{-2}$ & $4.862\times10^{-1}$ \\
FNO & $3.262\times10^{-2}$ & $4.672\times10^{-2}$ & $3.274\times10^{-2}$ & $2.128\times10^{-1}$ \\
PS-NDG & $\mathbf{1.616}\times10^{-2}$ & $\mathbf{1.863}\times10^{-2}$ & $5.675\times10^{-3}$ & $\mathbf{9.107}\times10^{-2}$ \\
\bottomrule
\end{tabular*}\par\vspace{2pt}{\footnotesize $^{*}$ denotes RKDG with $P^1$ polynomials; unmarked RKDG uses $P^2$. OEDG-H/R uses HLLC/Rusanov.}
\end{subtable}
\par\vspace{6pt}
\setlength{\tabcolsep}{1pt}
\begin{subtable}{\linewidth}
\centering
\caption{Common Bernstein limiting}
\label{tab:three-seed-errors}
\footnotesize\setlength{\tabcolsep}{1pt}
\begin{minipage}[t]{.49\linewidth}
\centering
\begin{tabular*}{\linewidth}{@{\extracolsep{\fill}}lrr@{}}
\toprule
\multicolumn{3}{c}{\textit{Entropy wave}} \\
Variable & RKDG & PS-NDG \\
\midrule
$\rho$ & $1.162513\times10^{-5}$ & \mbox{$1.119926\times10^{-5}\,\mathord{\pm}\,8.1\times10^{-8}$} \\
$\rho u$ & $5.812566\times10^{-6}$ & \mbox{$5.599631\times10^{-6}\,\mathord{\pm}\,4.0\times10^{-8}$} \\
$\rho v$ & $2.906283\times10^{-6}$ & \mbox{$2.799815\times10^{-6}\,\mathord{\pm}\,2.0\times10^{-8}$} \\
$E$ & $1.816427\times10^{-6}$ & \mbox{$1.749885\times10^{-6}\,\mathord{\pm}\,1.3\times10^{-8}$} \\
\bottomrule
\end{tabular*}
\end{minipage}%
\hfill
\begin{minipage}[t]{.49\linewidth}
\centering
\begin{tabular*}{\linewidth}{@{\extracolsep{\fill}}lrr@{}}
\toprule
\multicolumn{3}{c}{\textit{Riemann problem}} \\
Variable & RKDG & PS-NDG \\
\midrule
$\rho$ & $6.711087\times10^{-2}$ & \mbox{$6.300268\times10^{-2}\,\mathord{\pm}\,4.6\times10^{-4}$} \\
$\rho u$ & $4.891182\times10^{-2}$ & \mbox{$4.775863\times10^{-2}\,\mathord{\pm}\,1.2\times10^{-4}$} \\
$\rho v$ & $4.891182\times10^{-2}$ & \mbox{$4.772827\times10^{-2}\,\mathord{\pm}\,9.6\times10^{-5}$} \\
$E$ & $1.472491\times10^{-1}$ & \mbox{$1.477694\times10^{-1}\,\mathord{\pm}\,1.9\times10^{-4}$} \\
\bottomrule
\end{tabular*}
\end{minipage}%
\end{subtable}
\end{table}

\subsection{Structural and correction diagnostics}
\label{app:structural-diagnostics}
Following Eq. \eqref{eq:appendix-global-balance}, define the accumulated conservation residual by
\begin{equation}
 B(t)=\left\|\underbrace{\int_\Omega[U_h(t)-U_h(0)]\,\mathrm dx+
 \int_0^t\int_{\partial\Omega_{\rm phys}}\widehat F_n\,\mathrm ds\,\mathrm d\tau}_{\boldsymbol R(t)}\right\|_\infty.
 \label{eq:balance-audit}
\end{equation}
The boundary-flux integral uses the Runge-Kutta weights of accepted substeps.
The unnormalized residual $B(t)$ is reported in this section at accepted-step endpoints.
Table \ref{tab:b-structural-diagnostics} summarizes the admissibility and interface flux diagnostics at the recorded accepted stages.
The time integrals of the absolute spatially integrated wall mass and energy flux rates are both below $2.5\times10^{-17}$.
\begin{table}[!htbp]
\centering
\caption{Conservation, admissibility, and interface flux diagnostics.}
\label{tab:b-structural-diagnostics}
\footnotesize
\renewcommand{\arraystretch}{1.0}
\setlength{\tabcolsep}{3pt}
\begin{tabular*}{\textwidth}{@{\extracolsep{\fill}}llr@{}}
\toprule
Diagnostic scope & Diagnostic & Value \\
\midrule
Nine trajectories & Admissible stages & 16656 / 16656 \\
Three shock-reflection trajectories & Admissible stages & 5016 / 5016 \\
 & Minimum control density & $1.57344\times10^{-1}$ \\
 & Minimum control pressure & $1.1250\times10^{-7}$ \\
 & Maximum conservation residual & $2.132\times10^{-14}$ \\
 & Maximum excess over entropy bound & $2.220\times10^{-16}$ \\
 & Maximum accepted interface entropy residual & $1.666\times10^{-15}$ \\
 & Time-step retries & 0 \\
Wall-flux diagnostics & Accepted stages & 1672 \\
 & Maximum absolute wall mass flux & $8.327\times10^{-16}$ \\
 & Maximum absolute wall energy flux & $7.105\times10^{-15}$ \\
\bottomrule
\end{tabular*}\par\vspace{2pt}{\footnotesize The nine trajectories comprise three runs each for the periodic entropy wave, shock reflection and the two-dimensional Riemann problem. Wall-flux diagnostics use a separate fixed-model run.}
\end{table}

The discrete density-gradient indicator is
\begin{equation*}
 G_K=\frac{\Delta x|\nabla_h\overline\rho_{\rm ref}|_K}
 {\max(\max_\Omega\overline\rho_{\rm ref}-\min_\Omega\overline\rho_{\rm ref},10^{-12})}.
\end{equation*}
Here $\nabla_h$ uses centered differences of reference cell-average densities in interior cells and first-order one-sided differences at the boundaries.
The high- and low-gradient regions satisfy $G_K\geq0.10$ and $G_K\leq0.01$, respectively; the remaining cells form the intermediate-gradient region.
The candidate and accepted correction amplitudes are
\begin{equation*}
 A_K^\chi=\tfrac14\sum_{f\subset\partial K}\sum_q\omega_{f,q}|\delta\widehat F_{\rho,f,q}^\chi|,
 \qquad\chi\in\{\mathrm{cand},\mathrm{acc}\},
\end{equation*}
with face quadrature weights summing to one and arithmetic means over cells in each region.
Let $\Omega_r=\bigcup_{K\in\mathcal T_r}K$, where $\mathcal T_r$ denotes the cells of gradient category $r$.
For $e_{\rm RKDG}=\rho_h^{\rm RKDG}-\rho_{\rm ref}$ and $e_{\rm PS}=\rho_h^{\rm PS\text{-}NDG}-\rho_{\rm ref}$ against the same projected reference, the regional contribution to global squared-error reduction is
\begin{equation*}
 C_r=100\frac{\|e_{\rm RKDG}\|_{L^2(\Omega_r)}^2-\|e_{\rm PS}\|_{L^2(\Omega_r)}^2}
 {\|e_{\rm RKDG}\|_{L^2(\Omega)}^2}.
\end{equation*}
The contributions in percentage points sum to the global squared-error reduction in percent.
On the $32\times32$ mesh under sampled limiting, Table \ref{tab:b-regional-corrections} gives the final-state diagnostics at $t=0.38$ for shock reflection and $t=0.30$ for the Riemann problem.
The mean accepted corrections in high-gradient regions are 45.4 and 19.2 times those in low-gradient regions, respectively.
For shock reflection, flux acceptance reduces the mean correction amplitude in the low-gradient region by $56.4\%$, while leaving that in the high-gradient region unchanged to the reported precision.
\begin{table}[!htbp]
\centering
\caption{Regional flux-correction amplitudes and squared-error reductions.}
\label{tab:b-regional-corrections}
\small
\renewcommand{\arraystretch}{1.0}
\setlength{\tabcolsep}{3pt}
\begin{tabular*}{\textwidth}{@{\extracolsep{\fill}}llrrrr@{}}
\toprule
Problem & Region & Cells & Candidate amplitude & Accepted amplitude & $C_r$ (pp) \\
\midrule
Shock reflection & High & 76 & $1.1924\times10^{-2}$ & $1.1924\times10^{-2}$ & 18.21 \\
 & Intermediate & 106 & $1.8305\times10^{-3}$ & $1.7676\times10^{-3}$ & 5.68 \\
 & Low & 842 & $6.0196\times10^{-4}$ & $2.6248\times10^{-4}$ & -5.29 \\
\midrule
Riemann problem & High & 155 & $6.6258\times10^{-3}$ & $6.6254\times10^{-3}$ & 13.35 \\
 & Intermediate & 43 & $4.6265\times10^{-3}$ & $4.6252\times10^{-3}$ & 3.91 \\
 & Low & 826 & $3.4541\times10^{-4}$ & $3.4541\times10^{-4}$ & 10.04 \\
\bottomrule
\end{tabular*}
\end{table}

High-gradient cells account for $7.42\%$ and $15.14\%$ of the cells and contribute 18.21 and 13.35 percentage points, respectively, to the global squared-error reductions of $18.60\%$ and $27.31\%$ (computed from unrounded data).
The low-gradient contribution is negative for shock reflection and amounts to 10.04 percentage points of reduction for the two-dimensional Riemann problem.

\subsection{Mesh and reference sensitivity}
\label{app:dmr-local-details}
Mesh refinement for the two-dimensional Riemann problem uses fixed network parameters and common Bernstein limiting on $N=24,32,48$ meshes to $t=0.30$.
The $N=48$ mesh lies outside the set of training meshes.
PS-NDG gives lower density and momentum errors than matched RKDG on all three meshes, with density reductions of $5.34\%$ to $6.77\%$; total energy errors increase by $0.47\%$ and $2.25\%$ at $N=32,48$.
Under both sampled and Bernstein limiting the density reductions remain positive against all three finite-volume references, and become smaller as the reference mesh is refined (Table \ref{tab:b-mesh-reference}).
\begin{table}[!htbp]
\centering
\caption{Mesh refinement and sensitivity to reference resolution.}
\label{tab:b-mesh-reference}
\small
\renewcommand{\arraystretch}{1.0}
\setlength{\tabcolsep}{3pt}

\begin{subtable}{\linewidth}
\centering
\caption{Conservative-variable errors and conservation residuals}
\label{tab:physical}

\begin{tabular*}{\textwidth}{@{\extracolsep{\fill}}rlrrrrr@{}}
\toprule
$N$ & Method & $\rho$ & $\rho u$ & $\rho v$ & $E$ & $B(t)$ \\
\midrule
24 & RKDG & $6.786\times10^{-2}$ & $5.847\times10^{-2}$ & $5.847\times10^{-2}$ & $1.381\times10^{-1}$ & $3.331\times10^{-16}$ \\
 & PS-NDG & $6.423\times10^{-2}$ & $5.701\times10^{-2}$ & $5.705\times10^{-2}$ & $1.376\times10^{-1}$ & $9.992\times10^{-16}$ \\
\cmidrule(lr){2-7}
32 & RKDG & $6.711\times10^{-2}$ & $4.891\times10^{-2}$ & $4.891\times10^{-2}$ & $1.472\times10^{-1}$ & $5.551\times10^{-16}$ \\
 & PS-NDG & $6.256\times10^{-2}$ & $4.763\times10^{-2}$ & $4.763\times10^{-2}$ & $1.479\times10^{-1}$ & $2.220\times10^{-16}$ \\
\cmidrule(lr){2-7}
48 & RKDG & $5.219\times10^{-2}$ & $3.526\times10^{-2}$ & $3.526\times10^{-2}$ & $1.049\times10^{-1}$ & $8.882\times10^{-16}$ \\
 & PS-NDG & $4.874\times10^{-2}$ & $3.435\times10^{-2}$ & $3.434\times10^{-2}$ & $1.072\times10^{-1}$ & $4.441\times10^{-16}$ \\
\bottomrule
\end{tabular*}
\end{subtable}
\par\vspace{2pt}
\begin{subtable}{\linewidth}
\centering
\caption{Relative error reductions for different reference resolutions (\%)}
\label{tab:reference}

\begin{tabular*}{\textwidth}{@{\extracolsep{\fill}}lrrrrr@{}}
\toprule
Configuration & $N$ & $\rho$: FV256 & $\rho$: FV384 & $\rho$: FV512 & $E$: FV512 \\
\midrule
Sampled & 24 & 11.46 & 9.75 & 8.68 & 1.49 \\
Sampled & 32 & 18.06 & 16.57 & 14.74 & 5.97 \\
Sampled & 48 & 21.72 & 19.75 & 16.57 & 5.36 \\
Bernstein & 24 & 6.11 & 5.67 & 5.34 & 0.37 \\
Bernstein & 32 & 7.17 & 6.97 & 6.77 & -0.47 \\
Bernstein & 48 & 8.10 & 7.33 & 6.61 & -2.25 \\
\bottomrule
\end{tabular*}
\end{subtable}

\end{table}

For double Mach reflection, the relative cell-average $L^2$ errors use the second-order FV$1920\times480$ reference averaged onto each computational mesh.
Native triangular cell averages are averaged over the two equal-area triangles of each Cartesian cell.
The normalized conservation residual is $\widehat B_{\max}=\max_{n,c}|R_c(t_n)|/\max(1,|I_c(0)|)$, where $R_c$ is the component of the accumulated boundary balance in Eq. \eqref{eq:balance-audit} and $I_c(0)$ is the initial domain integral.
PS-NDG gives lower errors than matched RKDG for all four conserved variables on the $240\times60$ mesh and for density and both momentum components on the $480\times120$ mesh; the latter total energy error increases by $0.33\%$ (Table \ref{tab:dmr-errors}).
\begin{table}[!htbp]
\centering
\caption{Conservative cell-average errors and reference sensitivity for double Mach reflection.}
\label{tab:dmr-errors}
\small
\renewcommand{\arraystretch}{1.0}
\setlength{\tabcolsep}{3pt}

\begin{subtable}{\linewidth}
\centering
\caption{Relative errors (\%) and normalized conservation residuals}
\label{tab:dmr-all}

\footnotesize\setlength{\tabcolsep}{1pt}
\begin{tabular*}{\textwidth}{@{\extracolsep{\fill}}lrrrrrrrrrr@{}}
\toprule
 & \multicolumn{5}{c}{$240\times60$ cells} & \multicolumn{5}{c}{$480\times120$ cells} \\
\cmidrule(lr){2-6}\cmidrule(lr){7-11}
Method & $\rho$ & $\rho u$ & $\rho v$ & $E$ & $\widehat B_{\max}$ & $\rho$ & $\rho u$ & $\rho v$ & $E$ & $\widehat B_{\max}$ \\
\midrule
RKDG & 3.5347 & 4.7521 & 7.3992 & 4.5412 & $2.66\times10^{-14}$ & 2.7445 & 4.2770 & 5.7360 & $\mathbf{4.0526}$ & $2.62\times10^{-14}$ \\
OEDG (HLLC) & 4.4989 & 6.5178 & 8.3603 & 6.5463 & $3.82\times10^{-14}$ & 3.0022 & 4.7133 & $\mathbf{5.4976}$ & 4.6979 & $2.73\times10^{-14}$ \\
OEDG (Rusanov) & 4.5927 & 6.9190 & 8.3245 & 7.0431 & $2.91\times10^{-14}$ & 3.3082 & 5.4349 & 5.9072 & 5.4634 & $7.02\times10^{-14}$ \\
RKDG$^{*}$ & 5.1534 & 8.3993 & 9.8483 & 8.6776 & $3.81\times10^{-12}$ & 4.1592 & 7.2216 & 8.6577 & 7.6052 & $7.52\times10^{-12}$ \\
DGNet & 10.1456 & 12.1110 & 13.2942 & 12.8451 & $2.33\times10^{-1}$ & 13.0293 & 14.9476 & 16.1247 & 15.7594 & $4.56\times10^{-1}$ \\
PS-NDG & $\mathbf{3.4277}$ & $\mathbf{4.6437}$ & $\mathbf{7.2400}$ & $\mathbf{4.4401}$ & $2.40\times10^{-14}$ & $\mathbf{2.7180}$ & $\mathbf{4.2702}$ & 5.6757 & 4.0659 & $3.68\times10^{-14}$ \\
\bottomrule
\end{tabular*}\par\vspace{2pt}{\footnotesize $^{*}$ denotes RKDG with $P^1$ polynomials; unmarked RKDG uses $P^2$.}
\end{subtable}
\par\vspace{2pt}
\begin{subtable}{\linewidth}
\centering
\caption{Density error reductions on the $480\times120$ mesh (\%)}
\label{tab:dmr-ref}

\begin{tabular*}{\textwidth}{@{\extracolsep{\fill}}lrr@{}}
\toprule
Reference mesh & Full-polynomial error reduction & Cell-average error reduction \\
\midrule
$960\times240$ & $-0.79$ & $-0.26$ \\
$1920\times480$ & $0.20$ & $0.96$ \\
\bottomrule
\end{tabular*}
\end{subtable}

\end{table}

The full-polynomial density errors in the reflection region $[2,2.9]\times[0,0.6]$ are computed against the piecewise-constant reference using tensor-product three-point Gauss quadrature on reference subcells.
The error decreases by $1.69\%$ on the $240\times60$ mesh and increases by $0.024\%$ on the $480\times120$ mesh.
On the latter mesh the errors in the bands $y\in[0,0.2]$, $[0.2,0.4]$, and $[0.4,0.6]$ change by $+0.47\%$, $-0.78\%$, and $-1.15\%$.
Table \ref{tab:dmr-errors}(\subref{tab:dmr-ref}) illustrates the reference sensitivity described in Proposition \ref{prop:appendix-reference}.

\subsection{Additional comparisons}
\label{app:cost}
With the base network parameters held fixed, adding the residual flux correction reduces the density $L^2$ errors by $0.16\%$ to $1.37\%$ for the periodic entropy wave, perturbed-shock reflection, and two-dimensional Riemann problem (Table \ref{tab:correction-studies}(\subref{tab:residual-increment})).
Allowing signed contact and shear coefficients in $[-0.2,0.2]$ instead of $[0,0.2]$, with the mean objective fixed, slightly increases the density errors for $P^2$ and $P^3$ in the entropy wave.
With the signed range fixed, the combined cell-average and full-polynomial objective reduces density errors by $0.039\%$, $0.646\%$, and $0.138\%$ for $P^1,P^2,P^3$, respectively.
For shock reflection the combined objective reduces the density errors by $1.32\%$ and $0.87\%$ at $N=24,32$, with the discretization, architecture, data, number of training updates and validation rule fixed; the $y$-momentum error increases by $0.48\%$ at $N=24$.
\begin{table}[!htbp]
\centering
\caption{Effects of residual correction, coefficient range, and training objectives.}
\label{tab:correction-studies}
\begin{subtable}{\linewidth}
\centering
\caption{Base and residual flux corrections}
\label{tab:residual-increment}
\small
\renewcommand{\arraystretch}{1.0}
\setlength{\tabcolsep}{2pt}
\begin{tabular*}{\textwidth}{@{\extracolsep{\fill}}lrrr@{}}
\toprule
Problem & Base correction & With residual correction & Reduction (\%) \\
\midrule
Entropy wave & $1.113\times10^{-5}$ & $1.111\times10^{-5}$ & 0.159 \\
Shock reflection & $1.638\times10^{-2}$ & $1.616\times10^{-2}$ & 1.374 \\
Riemann problem & $3.879\times10^{-2}$ & $3.844\times10^{-2}$ & 0.904 \\
\bottomrule
\end{tabular*}
\end{subtable}
\par\vspace{2pt}
\begin{subtable}{\linewidth}
\centering
\caption{Coefficient range and training objective}
\label{tab:target-ablation}
\small
\renewcommand{\arraystretch}{1.0}
\setlength{\tabcolsep}{2pt}
\begin{tabular*}{\textwidth}{@{\extracolsep{\fill}}lrrrrr@{}}
\toprule
Space & Restricted/mean & Signed/mean & Signed/full & $R_{\rm range}$ (\%) & $R_{\rm loss}$ (\%) \\
\midrule
$P^1$ & $3.001\times10^{-4}$ & $2.999\times10^{-4}$ & $2.998\times10^{-4}$ & +0.064 & +0.039 \\
$P^2$ & $1.114\times10^{-5}$ & $1.118\times10^{-5}$ & $1.111\times10^{-5}$ & -0.439 & +0.646 \\
$P^3$ & $2.892\times10^{-7}$ & $2.892\times10^{-7}$ & $2.888\times10^{-7}$ & -0.008 & +0.138 \\
\bottomrule
\end{tabular*}
\end{subtable}
\par\vspace{2pt}
\begin{subtable}{\linewidth}
\centering
\caption{Combined mean/full-modal versus mean-only training: error reductions (\%)}
\label{tab:reflection-target}
\small
\setlength{\tabcolsep}{4pt}
\begin{tabular*}{\textwidth}{@{\extracolsep{\fill}}lrrrrr@{}}
\toprule
Case & $N$ & $\rho$ (\%) & $\rho u$ (\%) & $\rho v$ (\%) & $E$ (\%) \\
\midrule
Shock reflection & 24 & +1.32 & +1.22 & -0.48 & +0.94 \\
 & 32 & +0.87 & +0.58 & +0.80 & +0.76 \\
\bottomrule
\end{tabular*}
\end{subtable}
\end{table}
The two input representations retain 49 input components, the same architecture and initial parameters, and identical training data and selection rules.
The networks are trained separately; the trace-based representation sets the 40 nonconstant modal inputs in both face networks to zero and retains all other inputs, damping, acceptance and limiting.
The calculations use the resulting fixed network parameters on a $32\times32$ mesh for the two-dimensional Riemann problem under common Bernstein limiting until $t=0.30$.
Each calculation completed 660 time steps and 1320 accepted stages with admissible Bernstein controls and no retries; minimum control densities were $0.07978$ (traces and modes) and $0.08067$ (traces), minimum pressure $1.50\times10^{-7}$ in both, and maximum conservation residuals $1.22\times10^{-15}$ and $8.88\times10^{-16}$.
Table \ref{tab:b-face-inputs}(\subref{tab:face-input-ablation}) reports errors against two finite-volume references.

To compare the two corrections at fixed stage data, both operators are applied to the same RKDG solutions at $t=0.10,0.20,0.25,0.30$ at the first Runge-Kutta stage.
The RMS amplitude of the interface correction for component $c$ is
\begin{equation*}
 Q_c(\delta\widehat F)=\left(\frac1{\#\mathcal F_{\rm int}}\sum_{f\in\mathcal F_{\rm int}}\sum_q\omega_{f,q}|\delta\widehat F_{f,q,c}|^2\right)^{1/2},
\end{equation*}
where $\mathcal F_{\rm int}$ denotes the interior faces.
At $t=0.30$, explicit modal inputs reduce the accepted density-flux RMS amplitude by $10.65\%$ on the common state (Table \ref{tab:b-face-inputs}(\subref{tab:face-input-rms})).
\begin{table}[!htbp]
\centering
\caption{Effects of face-network inputs.}
\label{tab:b-face-inputs}
\small
\renewcommand{\arraystretch}{1.0}
\setlength{\tabcolsep}{3pt}

\begin{subtable}{\linewidth}
\centering
\caption{Absolute conservative-variable errors}
\label{tab:face-input-ablation}

\footnotesize\setlength{\tabcolsep}{2pt}
\begin{tabular*}{\textwidth}{@{\extracolsep{\fill}}lrrrrrrrr@{}}
\toprule
 & \multicolumn{4}{c}{Traces} & \multicolumn{4}{c}{Traces + modes} \\
\cmidrule(lr){2-5}\cmidrule(lr){6-9}
FV mesh & $\rho$ & $\rho u$ & $\rho v$ & $E$ & $\rho$ & $\rho u$ & $\rho v$ & $E$ \\
\midrule
$384\times384$ & $\mathbf{0.06096}$ & $\mathbf{0.04511}$ & $\mathbf{0.04510}$ & $0.14398$ & $0.06178$ & $0.04525$ & $0.04529$ & $\mathbf{0.14355}$ \\
$512\times512$ & $\mathbf{0.06198}$ & $\mathbf{0.04757}$ & $\mathbf{0.04756}$ & $0.14852$ & $0.06275$ & $0.04771$ & $0.04773$ & $\mathbf{0.14801}$ \\
\bottomrule
\end{tabular*}
\end{subtable}
\par\vspace{2pt}
\begin{subtable}{\linewidth}
\centering
\caption{RMS amplitudes of accepted flux corrections}
\label{tab:face-input-rms}

\footnotesize\setlength{\tabcolsep}{2pt}
\begin{tabular*}{\textwidth}{@{\extracolsep{\fill}}lrrrrrrrr@{}}
\toprule
 & \multicolumn{4}{c}{Traces} & \multicolumn{4}{c}{Traces + modes} \\
\cmidrule(lr){2-5}\cmidrule(lr){6-9}
$t$ & $\rho$ & $\rho u$ & $\rho v$ & $E$ & $\rho$ & $\rho u$ & $\rho v$ & $E$ \\
\midrule
$0.10$ & $0.006014$ & $0.003733$ & $0.003733$ & $0.016043$ & $0.005976$ & $0.003645$ & $0.003644$ & $0.016154$ \\
$0.20$ & $0.005854$ & $0.003260$ & $0.003264$ & $0.012817$ & $0.005246$ & $0.002894$ & $0.002887$ & $0.012829$ \\
$0.25$ & $0.005984$ & $0.002867$ & $0.002868$ & $0.011520$ & $0.005333$ & $0.002718$ & $0.002701$ & $0.011595$ \\
$0.30$ & $0.006152$ & $0.002828$ & $0.002826$ & $0.011191$ & $0.005497$ & $0.002728$ & $0.002718$ & $0.011328$ \\
\bottomrule
\end{tabular*}
\end{subtable}
\par\vspace{1pt}{\footnotesize Modes are the explicitly supplied nonconstant modal coefficients. Candidate and accepted RMS amplitudes agree to the displayed precision.}
\end{table}

At identical spatial and temporal resolutions, the median wall-clock integration time of PS-NDG is $2.09$ to $2.42$ times that of matched RKDG (Table \ref{tab:runtime-measurements}).
The same table reports density errors, including the comparison with OEDG (HLLC) for the periodic entropy wave.
\begin{table}[!htbp]
\centering
\caption{Wall-clock integration times and density errors.}
\label{tab:runtime-measurements}
\footnotesize
\renewcommand{\arraystretch}{1.0}
\setlength{\tabcolsep}{2pt}
\begin{tabular*}{\textwidth}{@{\extracolsep{\fill}}llrrr@{}}
\toprule
Mesh & Quantity & RKDG & OEDG (HLLC) & PS-NDG \\
\midrule
\multicolumn{5}{l}{\textit{Periodic entropy wave}} \\
$8\times8$ & Time (s) & \underline{12.56}, 12.16, 13.67 & 19.92, 18.96, \underline{19.77} & 32.23, \underline{30.42}, 28.35 \\
 & Density $L^2$ & $7.444\times10^{-4}$ & $1.634\times10^{-2}$ & $7.183\times10^{-4}$ \\
$16\times16$ & Time (s) & 25.96, \underline{25.16}, 23.42 & 36.45, \underline{36.00}, 35.73 & 54.73, 52.86, \underline{53.54} \\
 & Density $L^2$ & $9.427\times10^{-5}$ & $6.968\times10^{-3}$ & $9.000\times10^{-5}$ \\
$32\times32$ & Time (s) & \underline{50.96}, 46.81, 51.48 & 72.48, \underline{72.05}, 70.97 & \underline{106.27}, 112.19, 101.72 \\
 & Density $L^2$ & $1.163\times10^{-5}$ & $2.490\times10^{-3}$ & $1.111\times10^{-5}$ \\
\midrule
\multicolumn{5}{l}{\textit{Two-dimensional Riemann problem}} \\
$24\times24$ & Time (s) & 38.01, \underline{35.83}, 34.60 & 52.75, \underline{53.68}, 54.41 & \underline{77.84}, 76.73, 79.31 \\
 & Density $L^2$ & $4.963\times10^{-2}$ & $8.850\times10^{-2}$ & $4.532\times10^{-2}$ \\
$32\times32$ & Time (s) & 48.18, \underline{48.26}, 48.73 & \underline{74.00}, 76.47, 72.73 & \underline{108.58}, 106.86, 109.49 \\
 & Density $L^2$ & $4.508\times10^{-2}$ & $7.208\times10^{-2}$ & $3.844\times10^{-2}$ \\
$48\times48$ & Time (s) & 71.71, 69.55, \underline{70.79} & 106.41, \underline{107.91}, 111.71 & \underline{160.60}, 156.63, 163.03 \\
 & Density $L^2$ & $3.708\times10^{-2}$ & $6.369\times10^{-2}$ & $3.094\times10^{-2}$ \\
\bottomrule
\end{tabular*}
\par\vspace{1pt}{\footnotesize Times are in run order; underlining marks the median, and the minimum and maximum give the measured range.}
\end{table}

\FloatBarrier

\makeatletter\immediate\write\@auxout{\string\citation{aipControl}}\makeatother
\setlength{\bibsep}{2pt plus 1pt minus 1pt}
\bibliographystyle{aipnum4-2}
\bibliography{ref.bib}

@article{CockburnShu1998,
  author = {Cockburn, Bernardo and Shu, Chi-Wang},
  title = {{The Runge--Kutta Discontinuous Galerkin Method for Conservation Laws V: Multidimensional Systems}},
  journal = {Journal of Computational Physics},
  year = {1998},
  volume = {141},
  number = {2},
  pages = {199--224},
  doi = {10.1006/jcph.1998.5892},
  url = {https://doi.org/10.1006/jcph.1998.5892},
}

@article{cockburn2001,
  author = {Cockburn, Bernardo and Shu, Chi-Wang},
  title = {{Runge--Kutta Discontinuous Galerkin Methods for Convection-Dominated Problems}},
  journal = {Journal of Scientific Computing},
  year = {2001},
  volume = {16},
  number = {3},
  pages = {173--261},
  doi = {10.1023/A:1012873910884},
  url = {https://doi.org/10.1023/A:1012873910884},
}

@book{CockburnKarniadakisShu2000,
  editor = {Cockburn, Bernardo and Karniadakis, George E. and Shu, Chi-Wang},
  title = {{Discontinuous Galerkin Methods: Theory, Computation and Applications}},
  series = {Lecture Notes in Computational Science and Engineering},
  volume = {11},
  publisher = {Springer},
  address = {Berlin, Heidelberg},
  year = {2000},
  doi = {10.1007/978-3-642-59721-3},
  url = {https://doi.org/10.1007/978-3-642-59721-3},
}

@article{borges2008,
  author = {Borges, Rafael and Carmona, Monique and Costa, Bruno and Don, Wai Sun},
  title = {{An improved weighted essentially non-oscillatory scheme for hyperbolic conservation laws}},
  journal = {Journal of Computational Physics},
  year = {2008},
  volume = {227},
  number = {6},
  pages = {3191--3211},
  doi = {10.1016/j.jcp.2007.11.038},
  url = {https://doi.org/10.1016/j.jcp.2007.11.038},
}

@article{ZhangShu2010,
  author = {Zhang, Xiangxiong and Shu, Chi-Wang},
  title = {{On positivity-preserving high order discontinuous Galerkin schemes for compressible Euler equations on rectangular meshes}},
  journal = {Journal of Computational Physics},
  year = {2010},
  volume = {229},
  number = {23},
  pages = {8918--8934},
  doi = {10.1016/j.jcp.2010.08.016},
  url = {https://doi.org/10.1016/j.jcp.2010.08.016},
}

@article{hennemann2021,
  author = {Hennemann, Sebastian and Rueda-Ram{\'i}rez, Andr{\'e}s M. and Hindenlang, Florian J. and Gassner, Gregor J.},
  title = {{A provably entropy stable subcell shock capturing approach for high order split form DG for the compressible Euler equations}},
  journal = {Journal of Computational Physics},
  year = {2021},
  volume = {426},
  pages = {109935},
  doi = {10.1016/j.jcp.2020.109935},
  url = {https://doi.org/10.1016/j.jcp.2020.109935},
}

@article{LuLiuShu2021,
  author = {Lu, Jianfang and Liu, Yong and Shu, Chi-Wang},
  title = {{An Oscillation-free Discontinuous Galerkin Method for Scalar Hyperbolic Conservation Laws}},
  journal = {SIAM Journal on Numerical Analysis},
  year = {2021},
  volume = {59},
  number = {3},
  pages = {1299--1324},
  doi = {10.1137/20M1354192},
  url = {https://doi.org/10.1137/20M1354192},
}

@article{LiuLuShu2022,
  author = {Liu, Yong and Lu, Jianfang and Shu, Chi-Wang},
  title = {{An Essentially Oscillation-Free Discontinuous Galerkin Method for Hyperbolic Systems}},
  journal = {SIAM Journal on Scientific Computing},
  year = {2022},
  volume = {44},
  number = {1},
  pages = {A230--A259},
  doi = {10.1137/21M140835X},
  url = {https://doi.org/10.1137/21M140835X},
}

@article{oedg,
  author = {Peng, Manting and Sun, Zheng and Wu, Kailiang},
  title = {{OEDG: Oscillation-eliminating discontinuous Galerkin method for hyperbolic conservation laws}},
  journal = {Mathematics of Computation},
  year = {2025},
  volume = {94},
  number = {353},
  pages = {1147--1198},
  doi = {10.1090/mcom/3998},
  url = {https://doi.org/10.1090/mcom/3998},
}

@article{ray2018,
  author = {Ray, Deep and Hesthaven, Jan S.},
  title = {{An artificial neural network as a troubled-cell indicator}},
  journal = {Journal of Computational Physics},
  year = {2018},
  volume = {367},
  pages = {166--191},
  doi = {10.1016/j.jcp.2018.04.029},
  url = {https://doi.org/10.1016/j.jcp.2018.04.029},
}

@article{Discacciati2020,
  author = {Discacciati, Niccol{\`o} and Hesthaven, Jan S. and Ray, Deep},
  title = {{Controlling oscillations in high-order Discontinuous Galerkin schemes using artificial viscosity tuned by neural networks}},
  journal = {Journal of Computational Physics},
  year = {2020},
  volume = {409},
  pages = {109304},
  doi = {10.1016/j.jcp.2020.109304},
  url = {https://doi.org/10.1016/j.jcp.2020.109304},
}

@article{beck2020,
  author = {Beck, Andrea D. and Zeifang, Jonas and Schwarz, Anna and Flad, David G.},
  title = {{A neural network based shock detection and localization approach for discontinuous Galerkin methods}},
  journal = {Journal of Computational Physics},
  year = {2020},
  volume = {423},
  pages = {109824},
  doi = {10.1016/j.jcp.2020.109824},
  url = {https://doi.org/10.1016/j.jcp.2020.109824},
}

@article{magiera2020,
  author = {Magiera, Jim and Ray, Deep and Hesthaven, Jan S. and Rohde, Christian},
  title = {{Constraint-aware neural networks for Riemann problems}},
  journal = {Journal of Computational Physics},
  year = {2020},
  volume = {409},
  pages = {109345},
  doi = {10.1016/j.jcp.2020.109345},
  url = {https://doi.org/10.1016/j.jcp.2020.109345},
}

@article{ChenGelbLee2024,
  author = {Chen, Zhen and Gelb, Anne and Lee, Yoonsang},
  title = {{Learning the Dynamics for Unknown Hyperbolic Conservation Laws Using Deep Neural Networks}},
  journal = {SIAM Journal on Scientific Computing},
  year = {2024},
  volume = {46},
  number = {2},
  pages = {A825--A850},
  doi = {10.1137/22M1537333},
  url = {https://doi.org/10.1137/22M1537333},
}

@article{ChenJinLyu2023,
  author = {Chen, Jingrun and Jin, Shi and Lyu, Liyao},
  title = {{A Deep Learning Based Discontinuous Galerkin Method for Hyperbolic Equations with Discontinuous Solutions and Random Uncertainties}},
  journal = {Journal of Computational Mathematics},
  year = {2023},
  volume = {41},
  number = {6},
  pages = {1281--1304},
  doi = {10.4208/jcm.2205-m2021-0277},
  url = {https://doi.org/10.4208/jcm.2205-m2021-0277},
}

@article{dgnet,
  author = {Nguyen, Hai Van and Chen, Jau-Uei and Bui-Thanh, Tan},
  title = {{A model-constrained discontinuous Galerkin Network (DGNet) for compressible Euler equations with out-of-distribution generalization}},
  journal = {Computer Methods in Applied Mechanics and Engineering},
  year = {2025},
  volume = {440},
  pages = {117912},
  doi = {10.1016/j.cma.2025.117912},
  url = {https://doi.org/10.1016/j.cma.2025.117912},
}

@article{KimKang2025,
  author = {Kim, Taeyoung and Kang, Myungjoo},
  title = {{Approximating Numerical Fluxes Using Fourier Neural Operators for Hyperbolic Conservation Laws}},
  journal = {Communications in Computational Physics},
  year = {2025},
  volume = {37},
  number = {2},
  pages = {420--456},
  doi = {10.4208/cicp.OA-2024-0123},
  url = {https://doi.org/10.4208/cicp.OA-2024-0123},
}

@article{LiuZhangGelb2026,
  author = {Liu, Lizuo and Zhang, Lu and Gelb, Anne},
  title = {{Neural entropy-stable conservative flux form neural networks for learning hyperbolic conservation laws}},
  journal = {Journal of Computational Physics},
  year = {2026},
  volume = {553},
  pages = {114719},
  doi = {10.1016/j.jcp.2026.114719},
  url = {https://doi.org/10.1016/j.jcp.2026.114719},
}

@article{LiuLiGelbLee2026,
  author = {Liu, Lizuo and Li, Tongtong and Gelb, Anne and Lee, Yoonsang},
  title = {{Entropy Stable Conservative Flux Form Neural Networks}},
  journal = {Journal of Scientific Computing},
  year = {2026},
  volume = {107},
  number = {1},
  pages = {3},
  doi = {10.1007/s10915-026-03210-1},
  url = {https://doi.org/10.1007/s10915-026-03210-1},
}

@article{Caldana2025,
  author = {Caldana, Matteo and Antonietti, Paola F. and Dede', Luca},
  title = {{Discovering artificial viscosity models for discontinuous Galerkin approximation of conservation laws using physics-informed machine learning}},
  journal = {Journal of Computational Physics},
  year = {2025},
  volume = {520},
  pages = {113476},
  doi = {10.1016/j.jcp.2024.113476},
  url = {https://doi.org/10.1016/j.jcp.2024.113476},
}

@inproceedings{fno,
  author = {Li, Zongyi and Kovachki, Nikola and Azizzadenesheli, Kamyar and Liu, Burigede and Bhattacharya, Kaushik and Stuart, Andrew and Anandkumar, Anima},
  title = {{Fourier Neural Operator for Parametric Partial Differential Equations}},
  booktitle = {International Conference on Learning Representations},
  year = {2021},
  url = {https://openreview.net/forum?id=c8P9NQVtmnO},
}

@article{GottliebShuTadmor2001,
  author = {Gottlieb, Sigal and Shu, Chi-Wang and Tadmor, Eitan},
  title = {{Strong Stability-Preserving High-Order Time Discretization Methods}},
  journal = {SIAM Review},
  year = {2001},
  volume = {43},
  number = {1},
  pages = {89--112},
  doi = {10.1137/S003614450036757X},
  url = {https://doi.org/10.1137/S003614450036757X},
}

@article{HuAdamsShu2013,
  author = {Hu, Xiangyu Y. and Adams, Nikolaus A. and Shu, Chi-Wang},
  title = {{Positivity-preserving method for high-order conservative schemes solving compressible Euler equations}},
  journal = {Journal of Computational Physics},
  year = {2013},
  volume = {242},
  pages = {169--180},
  doi = {10.1016/j.jcp.2013.01.024},
  url = {https://doi.org/10.1016/j.jcp.2013.01.024},
}

@article{Tadmor2003,
  author = {Tadmor, Eitan},
  title = {{Entropy stability theory for difference approximations of nonlinear conservation laws and related time-dependent problems}},
  journal = {Acta Numerica},
  year = {2003},
  volume = {12},
  pages = {451--512},
  doi = {10.1017/S0962492902000156},
  url = {https://doi.org/10.1017/S0962492902000156},
}

@article{KurganovTadmor2002,
  author = {Kurganov, Alexander and Tadmor, Eitan},
  title = {{Solution of two-dimensional Riemann problems for gas dynamics without Riemann problem solvers}},
  journal = {Numerical Methods for Partial Differential Equations},
  year = {2002},
  volume = {18},
  number = {5},
  pages = {584--608},
  doi = {10.1002/num.10025},
  url = {https://doi.org/10.1002/num.10025},
}

@inproceedings{KingmaBa2015,
  author = {Kingma, Diederik P. and Ba, Jimmy Lei},
  title = {{Adam: A Method for Stochastic Optimization}},
  booktitle = {International Conference on Learning Representations},
  year = {2015},
  url = {https://arxiv.org/abs/1412.6980},
}

@article{Farouki2012,
  author = {Farouki, Rida T.},
  title = {{The Bernstein polynomial basis: A centennial retrospective}},
  journal = {Computer Aided Geometric Design},
  year = {2012},
  volume = {29},
  number = {6},
  pages = {379--419},
  doi = {10.1016/j.cagd.2012.03.001},
  url = {https://doi.org/10.1016/j.cagd.2012.03.001},
}

@misc{NISTDLMF,
  author = {{National Institute of Standards and Technology}},
  title = {{NIST Digital Library of Mathematical Functions}},
  year = {2026},
  howpublished = {\url{https://dlmf.nist.gov/} (accessed 1 December 2026)},
  note = {Version 1.2.8, released September 15, 2026; Mathematical Introduction and Sections 18.2, 18.3, and 18.6},
}

@book{Toro2009,
  author = {Toro, Eleuterio F.},
  title = {{Riemann Solvers and Numerical Methods for Fluid Dynamics: A Practical Introduction}},
  edition = {3},
  publisher = {Springer},
  address = {Berlin, Heidelberg},
  year = {2009},
  doi = {10.1007/b79761},
  url = {https://doi.org/10.1007/b79761},
}

@CONTROL{aipControl,
  title = {1},
  pages = {1},
}

@article{woodward1984,
  author = {Woodward, Paul and Colella, Phillip},
  title = {{The numerical simulation of two-dimensional fluid flow with strong shocks}},
  journal = {Journal of Computational Physics},
  year = {1984},
  volume = {54},
  number = {1},
  pages = {115--173},
  doi = {10.1016/0021-9991(84)90142-6},
  url = {https://doi.org/10.1016/0021-9991(84)90142-6},
}

@article{CaoHuangLiWu2026,
  author = {Cao, Huihui and Huang, Yunqing and Li, Zhuoyun and Wu, Kailiang},
  title = {{COS(DG): A convex oscillation-suppressing framework for high-order discontinuous Galerkin methods}},
  journal = {Journal of Computational Physics},
  year = {2026},
  volume = {554},
  pages = {114755},
  doi = {10.1016/j.jcp.2026.114755},
  url = {https://doi.org/10.1016/j.jcp.2026.114755},
}

@article{ZhaoEtAl2026,
  author = {Zhao, Zhihui and Zhao, Ming and Hao, Shixi and Ding, Qiushi and Chen, Jiahuan and Liu, Zhengxian},
  title = {{A subcell entropy-constrained limiter for entropy stable discontinuous Galerkin methods}},
  journal = {Journal of Computational Physics},
  year = {2026},
  volume = {563},
  pages = {115113},
  doi = {10.1016/j.jcp.2026.115113},
  url = {https://doi.org/10.1016/j.jcp.2026.115113},
}

@article{DiPietroDroniou2017,
  author = {Di Pietro, Daniele A. and Droniou, J{\'e}r{\^o}me},
  title = {{A Hybrid High-Order method for Leray--Lions elliptic equations on general meshes}},
  journal = {Mathematics of Computation},
  year = {2017},
  volume = {86},
  number = {307},
  pages = {2159--2191},
  doi = {10.1090/mcom/3180},
  url = {https://doi.org/10.1090/mcom/3180},
}

@article{LiuEtAl2024PINNWE,
  author = {Liu, Li and Liu, Shengping and Xie, Hui and Xiong, Fansheng and Yu, Tengchao and Xiao, Mengjuan and Liu, Lufeng and Yong, Heng},
  title = {{Discontinuity Computing Using Physics-Informed Neural Networks}},
  journal = {Journal of Scientific Computing},
  year = {2024},
  volume = {98},
  number = {1},
  pages = {22},
  doi = {10.1007/s10915-023-02412-1},
  url = {https://doi.org/10.1007/s10915-023-02412-1},
}

\end{document}